\documentclass[11pt,reqno]{amsart}
\usepackage[a4paper,margin=28mm]{geometry}
\usepackage{amsmath,amssymb,amsthm,mathtools,mathrsfs}
\usepackage[T1]{fontenc}
\usepackage{lmodern,microtype}
\usepackage{tikz}
\usepackage[colorlinks=true,linkcolor=blue,citecolor=blue,urlcolor=blue]{hyperref}
\allowdisplaybreaks[2]
\numberwithin{equation}{section}
\newtheorem{theorem}{Theorem}[section]
\newtheorem{lemma}[theorem]{Lemma}
\newtheorem{proposition}[theorem]{Proposition}
\newtheorem{corollary}[theorem]{Corollary}
\theoremstyle{definition}
\newtheorem{definition}[theorem]{Definition}
\theoremstyle{remark}
\newtheorem{remark}[theorem]{Remark}
\newcommand{\Torus}{\mathbb T^3}
\newcommand{\Rop}{\mathcal R}
\newcommand{\Qop}{\mathcal Q}
\newcommand{\E}{\mathbb E}
\newcommand{\av}[1]{\langle #1\rangle}
\newcommand{\dv}{\operatorname{div}}
\newcommand{\curl}{\operatorname{curl}}
\newcommand{\tr}{\operatorname{tr}}
\newcommand{\LL}{\mathcal L}
\newcommand{\ess}{\operatorname*{ess\,sup}}
\newcommand{\LF}{\mathcal{LF}}

\newcommand{\one}{\mathbf 1}

\title[Global uniqueness and regularity for Hoff-type data]{Uniqueness and regularity of global renormalized weak solutions to the three-dimensional compressible Navier--Stokes equations for Hoff-type initial data}

\author{Guangyi Hong}
\address{School of Mathematics,
South China University of Technology\\
Guangzhou 510641, P. R. China}
\email{magyhong@scut.edu.cn}

\author{Hongyun Peng}
\address{School of Mathematics and Statistics,
Guangdong University of Technology\\
Guangzhou 510006, P. R. China}
\email{hypengmath@gdut.edu.cn}

\author{Changjiang Zhu}
\address{School of Mathematics,
South China University of Technology\\
Guangzhou 510641, P. R. China}
\email{machjzhu@scut.edu.cn}

\thanks{Corresponding author: Changjiang Zhu.}

\date{}

\begin{document}
\begin{abstract}
The Lions--Feireisl theory provides a natural finite-energy framework for global weak solutions to the compressible Navier--Stokes equations, but uniqueness in this class remains a longstanding open problem in general. Previous studies of uniqueness in the finite-energy class have relied mainly on the weak--strong uniqueness principle, which establishes uniqueness by constructing a sufficiently regular strong solution and proving that every finite-energy weak solution with the same initial data coincides with it. Since this approach requires highly regular initial data, the class of initial data for which uniqueness can be established remains rather limited. In this paper, we extend this class by establishing global uniqueness for the three-dimensional isentropic equations in $\mathbb R^3$ with  Hoff-type initial data. We first construct a global Hoff-type weak solution and then show that every finite-energy weak solution with the same initial density and momentum coincides with it. Consequently, the unique finite-energy weak solution enjoys Hoff-type regularity, including a uniform density bound and time-weighted estimates for the velocity gradient and material derivative, and satisfies the energy equality. The key ingredient is a new comparison method that transports a weighted pressure measure along coupled mass trajectories and exploits pressure monotonicity and conditional variance to avoid differentiating the density of the Hoff-type solution. To the best of our knowledge, this is the first weak--weak uniqueness framework for Lions--Feireisl finite-energy weak solutions that accommodates rough initial data with density discontinuities and vacuum.
\end{abstract}

\maketitle

\section{Introduction}

In this paper, we consider the isentropic compressible Navier--Stokes
equations in three-dimensional space:
\begin{equation}\label{eq:model}
\left\{
\begin{aligned}
 &\rho_t+\operatorname{div}(\rho u)=0,\\
 &(\rho u)_t+\operatorname{div}(\rho u\otimes u)+\nabla p(\rho)
     =\mathcal L u,
\end{aligned}
\right.
\end{equation}
where $\rho\geq0$ and $u\in\mathbb R^3$ denote the density and
velocity, respectively. The pressure satisfies the isentropic law
$p(\rho)=a\rho^\gamma$ with $a>0$ and $\gamma>1$. The Lam\'e
operator is defined by
\[
 \mathcal L u=\mu\Delta u+(\mu+\lambda)\nabla\operatorname{div}u,
\]
where the viscosity coefficients satisfy
\begin{equation}\label{eq:physical-viscosity}
 \mu>0,\qquad 2\mu+3\lambda\geq0.
\end{equation}
We set $\nu=2\mu+\lambda$ throughout. The system is supplemented by
the initial and far-field conditions
\begin{equation}\label{eq:initial-farfield}
\begin{aligned}
 (\rho,\rho u)|_{t=0}&=(\rho_0,m_0),\\
 (\rho,u)&\longrightarrow(\rho_\infty,0)
       \quad\text{as }|x|\to\infty,
\end{aligned}
\end{equation}
where $\rho_\infty\geq0$ is fixed. The far-field condition is
understood in the energy spaces specified below, not as a pointwise
requirement on weak solutions. The initial density may be
discontinuous and may vanish. We write $d=(\rho_0,m_0)$ for the
prescribed initial data.

The global theory of finite-energy weak solutions rests on the
renormalized formulation of the continuity equation and the mechanical
energy inequality. The transport theory of DiPerna and
Lions~\cite{DiPernaLions1989} provides a basic framework for continuity
equations with low-regularity velocities. Lions~\cite{Lions} established
global existence in three dimensions for $\gamma\geq\frac95$.
Feireisl, Novotn\'y and Petzeltov\'a~\cite{Feireisl} lowered this
restriction to $\gamma>\frac32$. Their compactness argument combines
density truncations, the effective viscous flux, and control of the
oscillation defect; see also~\cite{FeireislCompact2001,FeireislBook2004}.
For lower pressure exponents, Jiang and Zhang~\cite{JiangZhang2001}
obtained global existence under spherical symmetry. Bresch and
Jabin~\cite{BreschJabin2018} developed quantitative compactness estimates
for nonmonotone pressure laws and a range of anisotropic viscous stresses.

Further progress has been made for general data and other geometries.
Yu~\cite{YuIsothermal2026} treated the two-dimensional isothermal
equations on bounded domains. In our recent work~\cite{HongPengZhu2026},
periodic optimal transport was used to construct test fields and derive
an improved pressure integrability estimate, giving global finite-energy
weak solutions on the three-dimensional torus for $\gamma>\frac43$.
Liu and Zhang~\cite{LiuZhang2026} used fractional negative-Sobolev
estimates for the momentum to obtain global weak solutions in
three-dimensional space for $\gamma>\frac98$ under finite-mass and
finite-energy assumptions. The large-time behavior of weak solutions
has also been studied, beginning with Feireisl and
Petzeltov\'a~\cite{FeireislPetzeltova1999}; see also
Song and Xiong~\cite{SongXiong2026}. These results concern different
data classes and asymptotic regimes. Existence and compactness alone do
not determine whether two finite-energy weak solutions with the same
initial density and momentum have the same evolution.

Classical weak--strong uniqueness answers this question for data
that generate a sufficiently regular solution. Germain~\cite{Germain}
developed comparison estimates with additional conditions on the weak
solutions. Feireisl, Jin and Novotn\'y~\cite[Theorem~2.1 and
Section~4]{FJN} established the relative energy inequality for the
entire finite-energy class in their setting; Feireisl and
Novotn\'y~\cite{FN} treated comparisons near or at vacuum. Constructing
a strong solution and identifying every finite-energy weak solution
with it gives both uniqueness and the regularity of the weak solution.
The scope of this principle is determined by the data and lifespan of
the reference solution. Our aim is to extend this scope to rough
initial data that generate Hoff-type weak solutions instead of
classical strong solutions.

Hoff's theory provides such reference solutions with discontinuous
densities. His small-energy constructions for isothermal and polytropic
flow~\cite{Hoff95,HoffPoly95} exploit the effective viscous flux and
time-weighted material derivatives. The Lagrangian structure and
uniqueness within classes of intermediate regularity were further
studied in~\cite{Hoff2002,HoffHalf2005,HoffKyoto06,Hoff,HoffSantos2008}.
Huang, Li and Xin~\cite{HLX2012} established global classical solutions
with small energy, large oscillations and vacuum, including vacuum
far field. Related constructions address external potential forces
\cite{CheungSuen2016}, vacuum at infinity~\cite{LiXin2019}, anisotropic
stresses~\cite{BreschBurtea2023}, nearly isothermal large data
\cite{HongHouPengZhu2024}, periodic domains~\cite{ZhangPeriodic2025}
and the two-dimensional half-plane~\cite{WangZhong2026}. Other uniqueness results exploit the Lagrangian or directional
regularity of rough solutions: see Danchin, Fanelli and Paicu
\cite{DFP2020}, Liao and Zodji~\cite{LZ2025}, and the bounded-density
comparison theories of Danchin and Mucha~\cite{DM} and Pescatore
and Violini~\cite{PV2026}. The issue here is to compare one Hoff-type
solution with an arbitrary finite-energy weak solution, rather than
to restrict both solutions to a more regular class.

Our main result establishes global
uniqueness and Hoff-type regularity for small-energy data with bounded
nonnegative initial density and a fractional velocity lift of the
initial momentum. It covers every fixed nonnegative far-field density.
The construction of a global reference solution and its identification
with every finite-energy weak solution with the same data give the
regularity of the entire class.

The difficulty is twofold. First, the reference density may be discontinuous, so the gradient of its enthalpy need not define an admissible weak test. Second, the convective flux and high-density pressure of the competing solution have only $L^1$ spatial control, whereas the gradient of a comparison velocity need not be bounded. To overcome the first difficulty, we transport a weighted pressure measure along coupled mass trajectories and exploit pressure monotonicity and conditional variance in place of differentiating the reference density. To overcome the second, we construct a correction of the comparison velocity that preserves the reference material force and derive a mixed momentum equation. This equation allows the temporal and convective derivatives of the pressure potential to be controlled jointly, rather than separately, at the natural energy level. Combined with viscous dissipation and time-weighted material estimates, these structures yield an Osgood inequality, providing the mechanism that extends weak--strong uniqueness to weak--weak uniqueness.

\subsection{Main result}\label{sec:model}
All spatial integrals are over $\mathbb R^3$ unless specified
otherwise. We write $L^pL^q$ for
$L^p(0,T;L^q(\mathbb R^3))$. For $0<s\leq1$, the homogeneous
space $\dot H^s$ is the completion of $C_c^\infty(\mathbb R^3)$
in the homogeneous Sobolev norm, with its $L^{6/(3-2s)}$
representative. Throughout the paper, $C$ denotes a positive
constant that may change from line to line.

For the fixed far-field density $\rho_\infty\geq0$, set
\[
 H_{\rho_\infty}(y)=\frac{a}{\gamma-1}
 \left(y^\gamma-\rho_\infty^\gamma
       -\gamma\rho_\infty^{\gamma-1}(y-\rho_\infty)\right),
 \qquad p_\infty=a\rho_\infty^\gamma.
\]
In particular, $H_0(y)=ay^\gamma/(\gamma-1)$. The energy of a
state $(\rho,m)$ and the initial energy are defined by
\begin{equation}\label{eq:R10-initial-energy}
 \mathcal E_{\rho_\infty}(\rho,m)
  =\int\left(\frac{|m|^2}{2\rho}+H_{\rho_\infty}(\rho)\right)\,dx,
 \qquad E_0=\mathcal E_{\rho_\infty}(\rho_0,m_0).
\end{equation}
The kinetic energy density is zero at $(\rho,m)=(0,0)$ and
infinite at $(0,m)$ with $m\ne0$. No $L^1$ condition is imposed
on $\rho_0-\rho_\infty$; in particular, finite total mass is not
required at vacuum far field.

We also set
\[
\begin{aligned}
 T(w)&=\mu\nabla w+(\nu-\mu)(\dv w)I,\\
 \mathfrak b(w,z)&=\int T(w):\nabla z\,dx,
 \qquad D(w)=\mathfrak b(w,w).
\end{aligned}
\]
Here $\LL w=\dv T(w)$ and the curl--div identity gives
\[
 D(w)=\mu\|\curl w\|_2^2+\nu\|\dv w\|_2^2
 \geq\min\{\mu,\nu\}\|\nabla w\|_2^2.
\]
The role of this integrated coercivity, as distinct from that of
\eqref{eq:physical-viscosity}, is explained in
Remark~\ref{rem:R9-local}.

\begin{definition}[Lions--Feireisl finite-energy weak solutions]
\label{def:LF}
For initial data $d=(\rho_0,m_0)$ with finite energy $E_0$,
let $\LF_T^{\rho_\infty}(d)$ be the class of pairs $(\varrho,v)$ satisfying the
following conditions:
\begin{enumerate}
\item The energy bounds
\[
 \varrho\geq0,\qquad
 H_{\rho_\infty}(\varrho),\ \varrho|v|^2\in L^\infty L^1,
 \qquad v\in L^2\dot H^1.
\]
\item The continuity and momentum equations: for all smooth
compactly supported scalar and vector test functions $\phi$ and
$\psi$ on $[0,T)\times\mathbb R^3$,
\begin{align*}
 &\int_0^T\!\int
   (\varrho\partial_t\phi+\varrho v\cdot\nabla\phi)\,dx\,dt
   +\int\rho_0\phi(0)\,dx=0,\\
 &\int_0^T\!\int
   \bigl(\varrho v\cdot\partial_t\psi
       +\varrho v\otimes v:\nabla\psi
       +(p(\varrho)-p_\infty)\dv\psi\bigr)\,dx\,dt\\
 &\qquad-\int_0^T\mathfrak b(v,\psi)\,dt
   +\int m_0\cdot\psi(0)\,dx=0.
\end{align*}
\item The renormalized continuity equation: for every
$b\in C^1([0,\infty))$ with compactly supported derivative,
\[
 \partial_t b(\varrho)+\dv(b(\varrho)v)
 +\bigl(\varrho b'(\varrho)-b(\varrho)\bigr)\dv v=0,
\]
in the weak sense, including the initial value $b(\rho_0)$.
\item The energy inequality: with
$\mathcal E_{\rho_\infty}(t)=\mathcal E_{\rho_\infty}(\varrho(t),\varrho v(t))$,
\begin{equation}\label{eq:anchored}
 \mathcal E_{\rho_\infty}(t)+\int_0^tD(v)\,ds\leq E_0
 \quad\hbox{for almost every }t\in(0,T).
\end{equation}
\end{enumerate}
We write $\LF_\infty^{\rho_\infty}(d)$ for the class satisfying these conditions
on every finite time interval.
\end{definition}

This is the renormalized finite-energy formulation; see
\cite{Feireisl,Lions}, \cite[p.~84, (1.5)]{FeireislCompact2001}
for renormalization, and \cite[Definition~2.1, (2.8)]{FJN}
for the energy inequality. The constant pressure contributes zero
to every compactly supported momentum test. The energy inequality
is required only from time zero, and no upper bound on $\varrho$
is imposed. At vacuum far field, the energy bounds give
\[
 \varrho\in L^\infty L^\gamma,\qquad
 \varrho v\in L^\infty L^{2\gamma/(\gamma+1)}.
\]
At positive far field, the relative energy controls the quadratic
density perturbation on bounded density ranges and the $\gamma$-th
power on high-density ranges. Splitting the momentum into its
bounded-density and high-density parts and using the kinetic
energy gives
\[
\begin{aligned}
 \varrho-\rho_\infty&\in L^\infty(L^2+L^\gamma),\\
 \varrho v&\in L^\infty(L^2+L^{2\gamma/(\gamma+1)}).
\end{aligned}
\]
These spaces express the far-field condition without pointwise
assumptions at infinity. Definition~\ref{def:LF} specifies a
solution class for every $\gamma>1$; it does not assert existence
for arbitrary finite-energy data at each such exponent. For the
Hoff-type data of Theorem~\ref{th:initial}, existence is part of
the result.

\begin{definition}[Hoff-type weak solution]\label{def:fractional}
Fix $\frac12<\beta\leq1$. Suppose $0\leq\rho_0\leq R_0$ and
$m_0=\rho_0u_0$ for some $u_0\in\dot H^\beta(\mathbb R^3)$.
A finite-energy weak solution $(r,U)\in\LF_T^{\rho_\infty}(d)$
belongs to $\mathcal{H}^{\rho_\infty}_{\beta,T}(d)$ if $r$ is bounded
and its material derivative on the whole space,
\[
 A=\partial_tU+U\cdot\nabla U,
\]
satisfies
\[
 A\in L^2_{\rm loc}((0,T);\dot H^1),\qquad
 rA=\LL U-\nabla p(r)
\]
in distributions, together with the following estimate, where
$\sigma(t)=\min\{1,t\}$:
\begin{equation}\label{ff:budget}
\begin{aligned}
 &\ess_{0<t<T}\left(
       \sigma^{1-\beta}\|\nabla U\|_2^2
       +\sigma^{2-\beta}\|\sqrt r A\|_2^2\right)\\
 &+\int_0^T\left(
       \sigma^{1-\beta}\|\sqrt r A\|_2^2
       +\sigma^{2-\beta}\|\nabla A\|_2^2\right)\,dt
 <\infty.
\end{aligned}
\end{equation}
The global class
$\mathcal{H}^{\rho_\infty}_{\beta,\infty}(d)$ consists of solutions
satisfying these conditions on every finite interval and having a
uniform density bound on $(0,\infty)\times\mathbb R^3$.
\end{definition}

For the positive far-field comparison, we normalize to
$\rho_\infty=1$ by dividing density and momentum by the
prescribed positive far-field density, keeping the
velocity fixed, and replacing
\[
 (a,\mu,\nu)\quad\text{by}\quad
 \left(a\rho_\infty^{\gamma-1},
       \frac{\mu}{\rho_\infty},\frac{\nu}{\rho_\infty}\right).
\]
Both the energy and the integrated dissipation are divided by
$\rho_\infty$. In these normalized variables we abbreviate
$H=H_1$, $\mathcal E=\mathcal E_1$, $p_\infty=a$,
$\LF_T(d)=\LF_T^1(d)$, and
$\mathcal{H}_{\beta,T}(d)=\mathcal{H}_{\beta,T}^1(d)$, with the analogous
notation for the global classes. For the data in Definition~\ref{def:fractional}, finite energy
then implies $u_0\in H^\beta$ (see Remark~\ref{ff:positive-initial-space}).
Moreover, Lemma~\ref{lem:weighted-mean} gives
\[
 \|A\|_{H^1}^2\leq C\bigl(\|\sqrt r A\|_2^2+\|\nabla A\|_2^2\bigr).
\]
Consequently, for every finite $T$, the homogeneous estimate
\eqref{ff:budget} is equivalent to the nonhomogeneous estimate
used in the positive far-field comparison:
\begin{equation}\label{eq:fractional-budget}
\begin{aligned}
 &\ess_{0<t<T}
   \left(t^{1-\beta}\|\nabla U\|_2^2
        +t^{2-\beta}\|\sqrt r A\|_2^2\right)\\
 &+\int_0^T\left(t^{1-\beta}\|\sqrt r A\|_2^2
                 +t^{2-\beta}\|A\|_{H^1}^2\right)\,dt
 <\infty.
\end{aligned}
\end{equation}
The reverse implication is immediate since $\sigma(t)\leq t$.
The estimates are adapted from the classical Hoff theory
\cite{Hoff95,HoffPoly95,Hoff2002} and the fractional time weights
of \cite[Lemma~3.2, (3.20)--(3.21)]{HLX2012}. The construction
also gives $A\in L^2_{\rm loc}W^{1,6}$ and
\begin{equation}\label{eq:enhanced}
 \int_0^t\sqrt{s}\,\|A(s)\|_\infty\,ds
 \leq C_Tt^{(2\beta-1)/4},\qquad 0<t\leq\min\{1,T\}.
\end{equation}
The comparison first uses these additional estimates. At positive
far field, Proposition~\ref{prop:frac-identify} further shows that
they hold for every solution in the Hoff-type class.

\begin{theorem}[Global uniqueness and regularity]\label{th:initial}\label{th:nonnegative}
Let $a>0$, $\gamma>1$, $\rho_\infty\geq0$, and assume
$\mu>0$, $2\mu+3\lambda\geq0$. Fix $\frac12<\beta\leq1$
and positive constants $R_0,M$. Suppose
that the initial data satisfy
\begin{equation}\label{eq:main-data}
 0\leq\rho_0\leq R_0,\qquad m_0=\rho_0u_0,\qquad
 u_0\in\dot H^\beta(\mathbb R^3),\quad
 \|u_0\|_{\dot H^\beta}\leq M.
\end{equation}
There exists $\varepsilon_*>0$, depending only on these fixed
parameters and bounds, such that if $E_0\leq\varepsilon_*$,
where $E_0$ is defined by \eqref{eq:R10-initial-energy}, then
\eqref{eq:model}--\eqref{eq:initial-farfield} admits a unique
global finite-energy weak solution $(r,U)$. More precisely,
for every finite $T>0$,
\[
 \LF_T^{\rho_\infty}(d)
 =\mathcal{H}^{\rho_\infty}_{\beta,T}(d)
 =\{(r,U)|_{(0,T)}\}.
\]
The unique solution has uniformly bounded density on
$(0,\infty)\times\mathbb R^3$, satisfies the energy equality
from time zero, and satisfies the global estimate
\[
\begin{aligned}
 &\ess_{t>0}\left(
       \sigma^{1-\beta}\|\nabla U\|_2^2
       +\sigma^{2-\beta}\|\sqrt r A\|_2^2\right)\\
 &+\int_0^\infty\left(
       \sigma^{1-\beta}\|\sqrt r A\|_2^2
       +\sigma^{2-\beta}\|\nabla A\|_2^2\right)\,dt
 <\infty.
\end{aligned}
\]
\end{theorem}

\begin{remark}[The role of the assumptions]\label{rem:R9-local}
Small initial energy is used to construct a global Hoff-type
reference solution, not in the comparison. For positive far field,
Theorem~\ref{th:R2-direct} identifies every finite-energy weak solution
with any reference in $\mathcal{H}_{\beta,T}(d)$; at vacuum far field,
Theorem~\ref{ff:vacuum-comparison} gives the comparison under the
stated homogeneous and additional material estimates. The local
construction in Proposition~\ref{piA:supply} thus also gives local
uniqueness at positive far field without energy smallness.

The physical viscosity condition \eqref{eq:physical-viscosity}
enters the unified construction through~\cite[Theorem~1.1]{HLX2012}.
Both comparison theorems require only $\mu>0$ and
$\nu=2\mu+\lambda>0$, which suffice for ellipticity and integrated
viscous coercivity. Proposition~\ref{piA:supply} also gives a direct
positive far-field construction in this wider viscosity range,
with the Hoff and additional material estimates on each finite
interval. For the unified construction the small-energy threshold
may depend on the fixed far-field density. The initial regularity in \eqref{eq:main-data} supplies the reference
estimates, and $\beta>1/2$ gives integrability of the initial-time
coefficients in the comparison. The other solution is required to
belong only to the natural finite-energy class.

\end{remark}

\begin{remark}[Periodic domain]\label{rem:periodic}
The corresponding global uniqueness and regularity result holds
on the unit torus $\Torus$ under \eqref{eq:physical-viscosity}.
Normalize the initial mass to one
and, by a Galilean change of coordinates, the total momentum to
zero. For bounded nonnegative initial density, an $H^\beta$
velocity lift with $\frac12<\beta\leq1$, and sufficiently small
relative energy about $(1,0)$, every periodic finite-energy weak
solution with the same initial density and momentum coincides with
the global Hoff-type solution. It inherits the density bound,
time-weighted regularity and energy equality from time zero.
The periodic proof, including the pressure-mean terms and the
constant velocity mode, is given in
Section~\ref{sec:periodic-adaptation}.
\end{remark}

The comparison also yields stability for fixed initial density
and convergent initial kinetic coordinates in $L^2$; see
Theorem~\ref{prop:Sbeta-fixed}. At positive far field, for an
$H^1$ lift, the initial velocity on vacuum is characterized by
minimization of viscous dissipation among lifts of the same
momentum; see Proposition~\ref{lem:initial-velocity-trace}.

\subsection{Proof strategy}\label{sec:architecture}

The existence and uniqueness arguments play distinct roles in our approach. The class $\mathcal{LF}^{\rho_\infty}_T(d)$ is defined by the weak equations, renormalized continuity equation, finite-energy bounds and energy inequality, independently of any particular construction procedure. To establish nonemptiness of this class for the initial data considered here, we construct a global Hoff-type weak solution $(r,U)$ and verify, through the approximation and limiting arguments, that it satisfies all requirements of Definition~\ref{def:LF}. Thus,
\[
(r,U)\in\mathcal H^{\rho_\infty}_{\beta,T}(d)
\subset\mathcal{LF}^{\rho_\infty}_T(d).
\]

Once this reference solution has been constructed, the uniqueness argument concerns the entire class $\mathcal{LF}^{\rho_\infty}_T(d)$. We take an arbitrary competing solution $(\varrho,v)$ in this class and use only its defining finite-energy properties, without imposing any additional regularity or specifying how it is constructed. We prove that $(\varrho,v)=(r,U)$. Consequently, any construction procedure that produces a finite-energy weak solution with the same initial data must yield this same solution. In particular, the Hoff-type regularity of the reference solution becomes an intrinsic property of the unique finite-energy weak solution, rather than an additional assumption on the competing solution.

The construction combines Hoff's framework for global weak solutions with discontinuous initial density, based on the effective viscous flux and time-weighted material-derivative estimates~\cite{Hoff95,HoffPoly95}, with the global small-energy theory of Huang, Li and Xin~\cite{HLX2012}. The latter provides the smooth global approximations, while the rough-density compactness argument and the additional material estimates needed to pass to the limit are established in Appendix~\ref{sec:farfield}.. The comparison is the central part of the argument. Its three main steps are as follows.

\medskip
\noindent\emph{Pressure comparison along mass trajectories.}
The decomposition $U=W+\nu^{-1}\Rop(P-p_\infty)$, where
$P=p(r)$ and $\Rop=\nabla\Delta^{-1}$, gives $\LL W=rA$.
We therefore separate the material force, which has suitable
regularity, from the possibly discontinuous pressure. To compare
the latter, we construct a measure $\eta$ coupling the mass
trajectories of the two solutions:
\[
 X(0)=Y(0),\qquad X_\#\eta=\varrho\,dx,\qquad
 Y_\#\eta=r\,dx.
\]
A saturated logarithmic coordinate gives the density evolution
along these paths. Writing $S=\varrho(X)$, $R=r(Y)$, we use a
nonincreasing weight $\theta$, initially one, to define the pressure
mark $b=\theta R^{\gamma-1}$ and the transported pressure
$q=a\varrho\E[b\mid X]$. Here $\E$ denotes integration against
$\eta$, and the conditional average is with respect to the $X$-marginal.
The marked density $\varrho_{\rm w}=\varrho\E[\theta\mid X]$ and
$q$ are bounded. The complementary density
$\varrho_{\rm c}=\varrho-\varrho_{\rm w}$ and its momentum are retained.

With $z=v-\widetilde U$ and
\[
 \widetilde U=W+\nu^{-1}\Rop(q-p_\infty),
 \qquad \LL\widetilde U=rA+\nabla q,
\]
the lost weight $\ell=\E(1-\theta)$ is controlled by
$t\int_0^tD(z)\,ds$. The quadratic and cubic displacements
$\delta_j=(\E[\theta|X-Y|^j])^{1/j}$, $j=2,3$, control the
low frequencies of the pressure correction and the inertial
difference, respectively. This yields a comparison without spatial
derivatives of the reference density.

The pressure mark leads to the nonnegative relative pressure
\[
 H_c=\frac{a}{\gamma-1}
       \E\left[y-b-b\log\frac{y}{b}\right],
 \qquad y=\min(S,K)^{\gamma-1},
\]
where $K$ is chosen above the active pressure range. Monotonicity
of the pressure and the conditional variance of the mark give
$\mathcal P_c=a\E[(y-b)(q(X)-p(R))]\geq-C\ell$.
A finite pressure complement $B_{\rho_\infty}$ satisfies
\[
 H_c+B_{\rho_\infty}+\frac1{\gamma-1}\int\pi_E\,dx
 =\int H_{\rho_\infty}(\varrho)\,dx,
 \qquad \pi_E=p(\varrho)-a\varrho\min(\varrho,K)^{\gamma-1}.
\]
At positive far field the background contribution is removed before
integration, while at vacuum far field finiteness follows from a
dynamic estimate of the relative logarithm. Differentiating this
complement supplies the signed pressure contribution to the
comparison.

\medskip
\noindent\emph{The mixed momentum equation and weak testing.}
The full high-density pressure $\Pi=p(\varrho)\one_{\{\varrho>K\}}$
and the complementary momentum have only natural energy bounds.
Subtracting $\varrho_{\rm w}\widetilde U$ from the actual momentum
gives
\[
 M'=\varrho_{\rm c}v+\varrho_{\rm w}z,
 \qquad
 \partial_tM'+\dv(M'\otimes v)+\nabla\Pi=\dv S_m+B_m.
\]
The stress $S_m$ is controlled in $L^2$ and the force $B_m$ in
$L^1L^2$. For smoothings $V_j$ of $V=\nu^{-1}\Rop(q-p_\infty)$,
the crucial pairing is
\[
 \int_\tau^t\!\int\varrho_{\rm c}v\cdot
              (\partial_s+v\cdot\nabla)V_j.
\]
Rather than estimating the two derivatives separately, we use the
mixed equation and a space--time Lipschitz truncation after time
reparametrization. The bounded part of the test controls the full
pressure tail, and the remainder is estimated by the difference
energy and dissipation, including its endpoint contributions.
The resulting joint estimate has an Osgood modulus. The weighted
kinetic tests at vacuum infinity recover this pairing in homogeneous
spaces.

\medskip
\noindent\emph{Closure at the natural energy level.}
Set
\[
 E_c=\frac12\int\varrho|z|^2\,dx+H_c+
             \frac1{\gamma-1}\int\pi_E\,dx,
 \qquad Y_\beta(t)=\frac{\delta_2(t)^2+\delta_3(t)^2}{t^{2-\beta}}.
\]
The comparison combines $E_c$, $Y_\beta$ and the integrated
viscous dissipation in $Z_\tau$ (defined in
\eqref{r3:eq:comparison-quantity}). The pressure cancellation,
joint weak estimate and material time weights yield
\[
 Z_\tau(t)\leq Cb_\tau+C\int_\tau^t
     k_\beta(s)\Psi(Z_\tau(s))\,ds,
 \qquad \Psi(y)=y\log(e+1/y),\quad k_\beta\in L^1(0,T'),
\]
for $T'<T$, with $\Psi(0)=0$. The initial quantity $b_\tau$
includes the energy slack at $\tau$, since the energy inequality
is given from time zero. The initial energy traces and the path
and pressure estimates give $b_\tau\to0$. The most singular
normalized displacement coefficient is $t^{-2(2-\beta)/3}$,
which is integrable for $\beta>1/2$. Osgood's inequality
\cite{Bihari1956} then gives equality of the two solutions, and
all reference estimates transfer to the unique finite-energy solution.

Section~\ref{sec:single} proves the main theorem from the construction
and comparison results and records the preliminary estimates.
Sections~\ref{sec:graph} and~\ref{sec:frac-ledger} develop the pressure
comparison and prove uniqueness. Appendix~\ref{sec:fractional} gives
the direct construction at positive far field, also used for the
additional results in Appendix~\ref{app:R3applications}.
Appendix~\ref{r3:stability} treats stability with fixed initial
density; Appendix~\ref{sec:farfield} proves the unified construction
and the homogeneous comparison at vacuum far field.

\section{Preliminaries and main estimates}\label{sec:single}

We first prove the main theorem using the construction and comparison
results, then collect the reference estimates. In Sections
\ref{sec:single}--\ref{sec:frac-ledger}, except when proving the
main theorem, the positive far-field density is normalized to one.

\subsection{Construction and comparison}

Appendix~\ref{sec:fractional} constructs the reference solution
by the Hoff method of time-weighted estimates and velocity
decomposition, with interpolation for the initial $H^\beta$
regularity; see~\cite{Hoff95,HoffPoly95,Hoff2002,HLX2012}.
The estimates are uniform with respect to the positive lower
density bounds in the approximation.

\begin{proposition}[Small-energy construction]\label{piA:supply}
Fix $a,\mu,\nu>0$, $\gamma>1$, $\frac12<\beta\leq1$, and
bounds $R_0,M$. Suppose
\[
 0\leq\rho_0\leq R_0,\qquad
 m_0=\rho_0u_0,\qquad \|u_0\|_{H^\beta}\leq M.
\]
For sufficiently small initial relative energy, depending only
on these parameters and bounds, there exists
$(r,U)\in\mathcal{H}_{\beta,\infty}(d)$ satisfying the energy equality
from time zero. Its material derivative belongs to
$L^2_{\rm loc}((0,\infty);W^{1,6})$ and
satisfies~\eqref{eq:enhanced}, as well as the dyadic estimates
in~\eqref{r3:cons-dyad}. The density has one upper bound on the
whole half-line, and the estimates \eqref{eq:fractional-budget}
hold on every finite time interval.

Without the smallness assumption, an initial energy bound
$\mathcal E(d)\leq E_*<\infty$ gives a solution on a common
interval $(0,T_*)$, with the corresponding estimates and energy
equality. The lifespan depends only on $E_*$ and the same
physical and initial norm bounds.
\end{proposition}

Once these reference estimates are available, the comparison
uses no smallness of the initial energy.

\begin{proposition}[Weak--weak uniqueness]
\label{prop:R3-direct-enhanced}
Assume $\mu>0$ and $\nu=2\mu+\lambda>0$.
Let $(r,U)\in\mathcal{H}_{\beta,T}(d)$ satisfy
$A\in L^2_{\rm loc}((0,T);W^{1,6})$ and~\eqref{eq:enhanced}.
For the same physical parameters, every
$(\varrho,v)\in\LF_T(d)$ satisfies
\[
 \varrho=r,\qquad v=U
 \quad\hbox{a.e. in }(0,T)\times\mathbb R^3.
\]
The velocity equality holds on the whole space, including the
vacuum region.
\end{proposition}

\begin{proof}[Proof of Theorem~\ref{th:initial}]
By Theorem~\ref{ff:construction}, for sufficiently small $E_0$
there is a global finite-energy weak solution $(r,U)$ with the
prescribed data and a uniform density bound. It satisfies the
homogeneous time-weighted estimate \eqref{ff:budget}, the higher material estimates
of Lemma~\ref{ff:material}, and the energy equality from time zero.
In particular, it belongs to $\mathcal{H}^{\rho_\infty}_{\beta,\infty}(d)$.

Fix a finite $T>0$ and a solution
$(\varrho,v)\in\LF_T^{\rho_\infty}(d)$. If $\rho_\infty>0$,
normalize the density as in Section~\ref{sec:model}. The initial
velocity estimate in Remark~\ref{ff:positive-initial-space} and
the weighted estimate in Lemma~\ref{lem:weighted-mean} imply that
$u_0\in H^\beta$ and that the reference solution satisfies
\eqref{eq:fractional-budget}. Its additional material estimates
permit application of Proposition~\ref{prop:R3-direct-enhanced}.
Reversing the normalization yields $(\varrho,v)=(r,U)$ on
$(0,T)\times\mathbb R^3$. If $\rho_\infty=0$, the hypotheses of
Theorem~\ref{ff:vacuum-comparison} are supplied by the same
construction and Lemma~\ref{ff:material}, so the same equality
holds directly in the homogeneous spaces.

Since $T$ and the competing weak solution were arbitrary, the
asserted equality of the solution classes follows. The density
bound, all stated material estimates and the energy equality are
properties of the common solution, which proves the regularity
assertion as well.
\end{proof}

The direct construction in Proposition
\ref{piA:supply} also proves the positive far-field assertion of
Remark~\ref{rem:R9-local} under $\mu,\nu>0$. Indeed, normalize
the far-field density, recover a bound for the initial $H^\beta$
velocity from its homogeneous norm and the energy as in Remark
\ref{ff:positive-initial-space}, and fix an upper bound for the
normalized initial energy before choosing the smallness threshold.
Proposition~\ref{piA:supply} gives the global reference solution
with the additional material estimates, and Proposition
\ref{prop:R3-direct-enhanced} identifies every finite-energy weak
solution with it on each finite interval. The same argument on the
common local interval of Proposition~\ref{piA:supply} does not
require small energy.

The rest of the main text proves
Proposition~\ref{prop:R3-direct-enhanced}.
The preliminary estimates below provide the reference coefficients
and the initial traces needed to close that comparison.

\subsection{Energy traces and velocity estimates}

At positive far field, finite relative energy controls the size
of the low-density region. This gives the following replacement
for the weighted mean estimate on a periodic domain.

\begin{lemma}[Velocity estimate at positive far field]
\label{lem:weighted-mean}
Suppose $\rho\geq0$, $\int H(\rho)\,dx\leq E_*$,
$w\in\dot H^1$, and $\sqrt\rho\,w\in L^2$. Then
\begin{equation}\label{eq:mean-estimate}
 \|w\|_2^2\leq
 2\|\sqrt\rho\,w\|_2^2
 +C E_*^{2/3}\|\nabla w\|_2^2.
\end{equation}
The constant depends only on the fixed pressure parameters.
\end{lemma}

\begin{proof}
Since $H$ is strictly convex with its minimum at one,
$|\{\rho<1/2\}|\leq E_*/H(1/2)$. Splitting the square integral
of $w$ at this density gives
\[
 \|w\|_2^2\leq2\|\sqrt\rho w\|_2^2
       +|\{\rho<1/2\}|^{2/3}\|w\|_6^2.
\]
The homogeneous Sobolev inequality proves~\eqref{eq:mean-estimate}.
\end{proof}

In particular, the energy inequality gives $v\in L^2H^1$ for
every finite-energy weak solution on a finite interval. Applying
the same estimate to $A$ shows that its weighted $H^1$ bound
follows from the gradient bound and the mass-weighted
acceleration bound. 

For finite-energy data, define the energy coordinates
\[
 k_d=\frac{m_0}{\sqrt{\rho_0}},\qquad
 e(\rho)=\operatorname{sgn}(\rho-1)\sqrt{H(\rho)},
\]
where $k_d=0$ on vacuum and $\operatorname{sgn}(0)=0$.
Thus $\mathcal E(d)=\frac12\|k_d\|_2^2+\|e(\rho_0)\|_2^2$.

\begin{lemma}[Initial energy traces]\label{lem:preparation}\label{ff:LF-initial-trace}
Let $(\varrho,v)\in\LF_T^{\rho_\infty}(d)$, and write
$e_{\rho_\infty}(y)=\operatorname{sgn}(y-\rho_\infty)\sqrt{H_{\rho_\infty}(y)}$.
At admissible times $t\downarrow0$,
\[
 \sqrt{\varrho(t)}v(t)\longrightarrow k_d,\qquad
 e_{\rho_\infty}(\varrho(t))\longrightarrow
                   e_{\rho_\infty}(\rho_0)\quad\text{in }L^2.
\]
In particular, the total energy tends to $E_0$ and
$\int_0^tD(v)\,ds\to0$. If $\rho_\infty=0$, one also has
$\varrho(t)\to\rho_0$ in $L^\gamma$. The conclusions hold as well
along joint sequences of admissible times $t_i\downarrow0$ for
solutions with the same initial density and initial kinetic
coordinates $k_{0i}\to k_d$ in $L^2$.
\end{lemma}

\begin{proof}
The initialized weak equations yield the distributional traces of
$(\varrho,\varrho v)$; on each compact test their increments are
$O(t)$ and $O(t+\sqrt t)$, uniformly for bounded initial energies.
These are the usual finite-energy traces (cf.\
\cite[Definition~2.1]{FJN}). Here is the convexity argument that
also gives the stated joint-sequence version for all $\gamma>1$.

For any sequence of slices $(\rho_n,m_n)\to(s,m)$ in distributions
with $\limsup_n\mathcal E_{\rho_\infty}(\rho_n,m_n)\leq
\mathcal E_{\rho_\infty}(s,m)$, the two energy terms are separately
lower semicontinuous. For the kinetic term use
\[
 \int\frac{|m|^2}{s}\,dx=\sup_{\phi\in C_c^\infty}
       \int(2m\cdot\phi-s|\phi|^2)\,dx,
\]
by density in $L^2(s\,dx)$. For the internal energy, local
$L^\gamma$ bounds and convexity give lower semicontinuity, followed
by spatial exhaustion. Equality of the total energy forces equality
for each term. In particular Jensen's inequality for the density
Young measure is an equality, so strict convexity of $H_{\rho_\infty}$
gives convergence in measure locally. Along subsequences converging
a.e., equality of the full integrals gives
$H_{\rho_\infty}(\rho_n)\to H_{\rho_\infty}(s)$ in $L^1$ by
Scheff\'e's lemma. Thus the signed square-root coordinates converge
in $L^2$; at vacuum far field this also gives strong $L^\gamma$
convergence of the densities. Local uniform integrability gives
$\sqrt{\rho_n}\to\sqrt s$ in $L^2_{\rm loc}$.

Every weak $L^2$ cluster point $k'$ of $m_n/\sqrt{\rho_n}$ satisfies
$\sqrt s\,k'=m$. Convergence of the kinetic norms excludes an extra
component on $\{s=0\}$ and gives strong $L^2$ convergence. The
subsequence criterion completes this argument for the full sequence.
Apply it at the initial slices using~\eqref{eq:anchored}. For joint
sequences the same distributional traces and convergence of the
initial kinetic coordinates give the required energy upper bound.
Finally $\int_0^{t_i}D(v_i)\,ds$ is bounded by the drop of energy,
which tends to zero (and likewise for a single solution).
\end{proof}

For each admissible time $\tau$, write
\begin{equation}\label{eq:slack}
 B^{\rm slack}(\tau)
 =\mathcal E(d)-\mathcal E(\tau)
   -\int_0^\tau D(v)\,ds\geq0.
\end{equation}
The energy inequality from time zero implies only
\[
 \mathcal E(t)+\int_\tau^tD(v)\,ds
 \leq\mathcal E(\tau)+B^{\rm slack}(\tau).
\]
The comparison on $[\tau,t]$ must retain this remainder.
Lemma~\ref{lem:preparation} gives
$B^{\rm slack}(\tau)\to0$ as $\tau\downarrow0$ through the
admissible slices.

For the reference solution, define the homogeneous potential
and gradient projection
\[
 \Rop=\nabla\Delta^{-1},\qquad \Qop=\Rop\dv,
\]
with their Sobolev representatives. Set
\[
\begin{gathered}
 P=p(r),\qquad W=U-\frac1\nu\Rop(P-a),\\
 G=\nu\dv U-(P-a),\qquad
 g=\|\sqrt r A\|_2,\qquad h=\|\nabla A\|_2.
\end{gathered}
\]
Then $\LL W=rA$ and $G=\nu\dv W$.

\begin{lemma}[Reference velocity and energy traces]
\label{lem:fractional-ref}
Let $(r,U)\in\mathcal{H}_{\beta,T}(d)$. On each fixed finite
interval, the elliptic estimates are
\begin{equation}\label{eq:frac-elliptic}
\begin{aligned}
 \|\nabla W\|_6&\leq Cg,\\
 \|\nabla^2W\|_6+\|\nabla G\|_6&\leq Ch,\\
 \|\nabla W\|_\infty&\leq C\sqrt{gh}.
\end{aligned}
\end{equation}
With
\[
 L_0=1+\|\nabla W\|_\infty+\|G\|_\infty
          +\|\dv U\|_\infty,
\]
the following bounds hold for $0<t\leq\min\{1,T\}$:
\begin{align}
 \|U(t)\|_\infty^2
 &\leq C(1+t^{\beta-\frac32}),
 &\|\nabla U(t)\|_6&\leq C(1+g(t)),
 \label{eq:frac-Uinf}\\
 \int_0^tL_0(s)\,ds
 &\leq C\bigl(t+t^{\frac{2\beta-1}{4}}\bigr),
 \label{eq:frac-L0}\\
 \int_0^t s g(s)h(s)\,ds
 &\leq Ct^{\beta-\frac12},
 &\int_0^t\|U(s)\|_{H^1}^2\,ds&\leq Ct^\beta.
 \label{eq:frac-gh}
\end{align}
The velocity generates a unique flow with bounded compression
in both time directions. The perturbation $r-1$ is continuous
in $L^2$, the energy equality holds from time zero, and both
energy coordinates are continuous in $L^2$ up to the endpoints
of each finite interval on which the estimates are finite.
\end{lemma}

\begin{proof}
The bounded density and energy give $P-a\in L^\infty(L^2\cap L^\infty)$.
The Lam\'e equation $\LL W=rA$, homogeneous Sobolev inequality and
Calder\'on--Zygmund estimates~\cite{Stein1970} yield
$\|\nabla W\|_6\lesssim g$, $\|\nabla^2W\|_6+\|\nabla G\|_6\lesssim h$
and $\|\nabla W\|_\infty\lesssim\sqrt{gh}$; use
$\|rA\|_2\lesssim g$, $\|rA\|_6\lesssim h$.
Also, splitting the Newton kernel at unit radius gives
$\|\Rop f\|_\infty\lesssim\|f\|_2+\|f\|_\infty$.
By homogeneous interpolation,
\[
 \|W\|_\infty^2\lesssim\|\nabla W\|_2\|\nabla^2W\|_2
 \lesssim(1+\|\nabla U\|_2)g.
\]
Together with the pressure multiplier bound and
\eqref{eq:fractional-budget}, this proves~\eqref{eq:frac-Uinf}.
Since $L_0\lesssim1+\sqrt{gh}$, the weighted H\"older estimate
\[
 \int_0^t\sqrt{gh}\,ds\leq
 C\left(\int_0^t s^{\beta-3/2}\,ds\right)^{1/2}
 \left(\int_0^t s^{1-\beta}g^2\,ds\right)^{1/4}
 \left(\int_0^t s^{2-\beta}h^2\,ds\right)^{1/4}
\]
gives~\eqref{eq:frac-L0}. Cauchy--Schwarz with the same weights
and~\eqref{eq:mean-estimate} give~\eqref{eq:frac-gh}.

The usual Hoff velocity decomposition gives an integrable spatial
log-Lipschitz modulus (cf.\ \cite{HoffSantos2008}): for $d=|x-y|\leq1/4$,
\[
 |U(x)-U(y)|\leq C\bigl(\sqrt{gh}\,d+d\log(e+1/d)\bigr).
\]
Indeed, the kernel of $\Rop$ has size $|x|^{-2}$ and its derivative
size $|x|^{-3}$; splitting the difference at $2d$ and at one gives
the logarithmic estimate for $P-a\in L^2\cap L^\infty$. Osgood's
criterion, $U\in L^1L^\infty$ and $\dv U\in L^1L^\infty$ give the
unique complete flow and bounded compression in both time directions,
by spatial mollification and passage of the Jacobian bounds.

The bounded-density renormalization theorem~\cite{DiPernaLions1989}
gives
\[
 \frac{d}{dt}\|r-1\|_2^2=-\int(r^2-1)\dv U\,dx.
\]
The source and flux are integrable, by $r-1\in L^\infty L^2$,
$\nabla U\in L^2L^2$ and $U\in L^1L^\infty$. This identity holds
at the weak density traces: extend the trace constantly and the
velocity by zero beyond a specified endpoint and apply renormalization
across the join. Weak continuity and continuity of the norm then
give $r-1\in C_tL^2$.

On a compact positive-time interval, $U\in L^\infty(H^1\cap L^\infty)$
and $U_t=A-U\cdot\nabla U\in L^2L^2$. The standard kinetic-energy test
uses a common mollification of $U$ in momentum and of its square in
continuity. The pairings are justified by $rU\in L^\infty L^2$,
$rU\otimes U\in L^2L^2$, $U_t,\nabla U,P-a\in L^2L^2$ and bounded
$r,U$. The spatial cutoff errors vanish since the kinetic and internal
energy fluxes, $|U||\nabla U|$ and $|P-a||U|$ are integrable. Adding
the renormalized internal-energy equation with
$rH'(r)-H(r)=P-a$ gives the energy equality between positive
endpoints. Lemma~\ref{lem:preparation} extends it to zero.
The $L^2$ continuity of $U$ on positive intervals, bounded density
and strong density continuity give continuity of $\sqrt rU$;
continuity of $e(r)$ follows from its Lipschitz dependence on $r$
on the bounded range. At zero use the same initial trace lemma.
\end{proof}

\section{Mass trajectories and relative pressure}\label{sec:graph}

For the main comparison, let $(r,U)\in\mathcal{H}_{\beta,T}(d)$ and
$(\varrho,v)\in\LF_T(d)$ have the same initial density and momentum.
We retain the normalization of the far-field density and the notation
of Section~\ref{sec:single}:
\[
 \begin{gathered}
 P=ar^\gamma,\qquad G=\nu\dv U-(P-a),\\
 A=\partial_tU+U\cdot\nabla U,\qquad
 \Rop=\nabla\Delta^{-1}.
 \end{gathered}
\]
All estimates are made on a fixed finite time interval, and all spatial
integrals are over $\mathbb R^3$. The reference density is bounded,
whereas the competing solution is subject only to the natural
finite-energy conditions. The trajectory and pressure constructions
use only the common initial density; they also apply in the stability
argument when the initial momenta differ.

We first construct a common measure on the mass trajectories of the
two solutions. The positive far-field density makes this measure
$\sigma$-finite. A decreasing weight then defines a bounded transported
pressure. Two displacement estimates control its potential and the
inertial difference. Finally, a finite pressure complement provides
the pressure identity needed in the relative energy estimate.

\subsection{Mass trajectories}

The classical superposition principle represents a solution of a
continuity equation by a measure on its integral curves; see, for
example, Ambrosio and Trevisan~\cite{AT}. Here the mass is locally
finite and the total quadratic action is finite. We record the
corresponding construction, including the control at spatial infinity.

\begin{proposition}[Superposition with finite total action]\label{r3:paths}
Let $\mu_t$ be a nonnegative locally finite measure on $\mathbb R^n$
satisfying the continuity equation with Borel velocity $b$ and a
prescribed initial measure. Suppose that
\[
 \sup_{x,t}\mu_t(B_1(x))<\infty,
 \qquad
 A_0=\int_0^T\!\int |b|^2\,d\mu_t\,dt<\infty.
\]
Take the vaguely continuous representative of $\mu$. There is a
locally finite measure $\eta$ on $C([0,T];\mathbb R^n)$ such that
\[
 (e_t)_\#\eta=\mu_t
 \qquad\text{for every }t\in[0,T].
\]
The measure is concentrated on absolutely continuous integral curves
of $b$, and
\[
 \int\!\int_0^T |\dot X(t)|^2\,dt\,d\eta=A_0.
\]
Here $e_t$ denotes evaluation at time $t$.
\end{proposition}

\begin{proof}
\medskip
\noindent\emph{Step 1: Time representatives and smooth approximation.}
For $\phi\in C_c^\infty$, the continuity equation gives
\[
 \frac{d}{dt}\int\phi\,d\mu_t
 =\int b\cdot\nabla\phi\,d\mu_t.
\]
The right-hand side is integrable by the local mass bound and the
quadratic action. A countable dense family of tests on each ball
therefore determines a vaguely continuous representative, including
the prescribed initial value and the terminal trace. The local mass
bounds pass to these representatives by approximation from below.

Extend $\mu$ constantly beyond the two endpoints, and extend its flux
$b\mu$ by zero. Convolve both measures in space and time with a
nonnegative smooth mollifier $J_\epsilon$ of unit integral, supported
in the ball of radius $\epsilon$. Set
\[
 m_\epsilon=J_\epsilon*\mu+\epsilon,
 \qquad
 B_\epsilon=J_\epsilon*(b\mu),
 \qquad
 b_\epsilon=\frac{B_\epsilon}{m_\epsilon}.
\]
The space--time measure used in the convolution is
$d\mu_s(y)\,ds$. The denominator has a positive lower bound.
For fixed $\epsilon$, the local mass bound and Cauchy--Schwarz applied
to the flux give uniform spatial bounds for these convolutions and
their derivatives. Thus $b_\epsilon$ is smooth, bounded and
Lipschitz in space, and generates a complete flow. Testing the
continuity equation with compactly supported functions transported by
this flow identifies the push-forward of $m_\epsilon(0)\,dx$ with
$m_\epsilon(t)\,dx$. The supports of these tests remain bounded on
bounded time intervals.

Let $\eta_\epsilon$ be the resulting path measure. Pointwise
Cauchy--Schwarz gives
\[
 \frac{|B_\epsilon|^2}{m_\epsilon}
 \le J_\epsilon*(|b|^2\mu),
\]
so the total quadratic action of $\eta_\epsilon$ on $[0,T]$ is at
most $A_0$.

\medskip
\noindent\emph{Step 2: Compactness of the path measures.}
Choose a countable, locally finite, continuous partition of unity
$\{h_i\}$ with compact supports in the initial phase space.
Each family $(h_i\circ e_0)\eta_\epsilon$ has uniformly bounded mass.
The mass of paths with action greater than $N$ is at most $A_0/N$.
For paths starting in a fixed compact set, an action bound by $N$
gives a bounded range and the modulus
\[
 |X(t)-X(s)|\le\sqrt{N|t-s|}.
\]
These sets of paths are compact by Arzel\'a--Ascoli and lower
semicontinuity of the action. The latter follows by expressing the
action as the supremum of partition sums of squared increments
divided by the corresponding time steps.

Tightness and diagonal extraction give weak limits $\eta_i$ for
the finite measures $(h_i\circ e_0)\eta_\epsilon$. Define
$\eta=\sum_i\eta_i$. Each $\eta_i$ is supported on paths starting in
$\operatorname{supp}h_i$, so $\eta$ is finite on the set of paths
whose initial positions lie in a fixed compact set. Lower
semicontinuity, first summed over finite families, gives
\[
 \int\!\int_0^T|\dot X|^2\,dt\,d\eta\le A_0.
\]
In particular, $\eta$ is concentrated on paths with finite action.

To identify the marginal at time $t$, take a test supported in $B_L$.
If a contributing path starts outside $B_R$, where $R>L$, then
its action is at least $(R-L)^2/T$. Consequently,
\[
 \eta\bigl(\{|X(0)|>R,\ X(t)\in B_L\}\bigr)
 \le\frac{TA_0}{(R-L)^2},
\]
and the same estimate holds for $\eta_\epsilon$.
Only finitely many partition elements meet $B_R$, and their
evaluation pairings converge by weak convergence of the path measures.
Letting $R\to\infty$ recovers the limit of
$m_\epsilon(t)\,dx$, which is $\mu_t$ by vague continuity and the
uniform local mass bound. Thus $(e_t)_\#\eta=\mu_t$ for every
$t\in[0,T]$, including both endpoints.

\medskip
\noindent\emph{Step 3: Identification of the path velocity.}
Let $f$ be a compactly supported continuous space--time vector field,
extended continuously across the endpoints. In the quotient defining
$b_\epsilon$, regard the added constant background as having zero
velocity. Jensen's inequality bounds
\[
 \int_0^T\!\int|b_\epsilon-f|^2m_\epsilon\,dx\,dt
\]
by the corresponding convolution average of
$|b(s,y)-f(t,x)|^2$, together with $\epsilon\int|f|^2$.
In the square root of this bound, replacing $f(t,x)$ by $f(s,y)$
introduces at most the modulus of continuity of $f$ at scale
$\epsilon$, multiplied by the square root of the mass of a fixed
compact cylinder. The endpoint strips outside $[0,T]$ contribute
$o(1)$, since the extended flux is zero there. Hence
\[
 \limsup_{\epsilon\downarrow0}
 \int_0^T\!\int|b_\epsilon-f|^2m_\epsilon\,dx\,dt
 \le\|b-f\|_{L^2(d\mu_t\,dt)}^2.
\]

For fixed rational $s<t$, the squared residual
\[
 \left|X(t)-X(s)-\int_s^t f(u,X(u))\,du\right|^2
\]
is a continuous nonnegative function on path space.
Lower semicontinuity for each partition element, summation over
finite families, and the integral equation for $b_\epsilon$ bound
its integral against $\eta$ by
$(t-s)\|b-f\|_{L^2(d\mu_t\,dt)}^2$.
Approximate $b$ by such fields $f$ in this norm, using regularity
of the locally finite space--time measure. The marginal identities
already proved give convergence of the path integrals in $L^2(d\eta)$
by Cauchy--Schwarz. The identities at rational times, continuity of
the paths, and
\[
 \int_0^T|b(t,X(t))|^2\,dt<\infty
 \qquad\text{for }\eta\text{-almost every path}
\]
then give the integral equation on every subinterval. Integrating
the squared speed proves the asserted equality of actions.
\end{proof}

The logarithmic density formally satisfies
$\frac{d}{dt}\log\varrho(t,X)=-\dv v(t,X)$.
The natural energy bounds do not control
$\int\varrho|\dv v|^2$. We therefore saturate the logarithm at high
densities before applying Proposition~\ref{r3:paths}.

\begin{corollary}[Coupled mass trajectories]\label{lem:actual-log-graph}
For two solutions with the regularity specified above and the same
initial density, there is a $\sigma$-finite coupling of their saturated logarithmic
graph measures with equal initial positions. Its spatial marginals
are the vaguely continuous mass traces at every time; its logarithmic
graph marginals are the actual density graphs on a common set of
full time measure and at the prescribed initial time.
\end{corollary}

\begin{proof}
Choose a smooth nondecreasing function $j$ with $0\le j'\le1$,
equal to the identity below $\log K_{\rm sat}$ and constant above
$\log(2K_{\rm sat})$. For
$\varphi\in C_c^\infty(\mathbb R)$, set
\[
 \mathfrak b_\varphi(s)=s\varphi(j(\log s)),
 \qquad\mathfrak b_\varphi(0)=0.
\]
This function is linear for large $s$. Subtract that linear part
when applying the renormalized continuity equation, and restore it
using the mass equation. Multiplication by compact spatial tests
gives the continuity equation for the graph measure
\[
 d\mu_t=\varrho(t,x)\,dx\,
       \delta_{j(\log\varrho(t,x))}(dL),
 \qquad
 b_{\rm graph}=
 \bigl(v,-j'(\log\varrho)\dv v\bigr).
\]
The identity holds first for product tests and then, by $C^1$
approximation on compact sets, for arbitrary compact tests. Its
initial measure is the corresponding graph of $\rho_0$.

The relative energy controls the mass of $\{\varrho>2\}$, while
the density on the complementary region is at most two. Every unit
ball in the full phase space therefore has uniformly bounded mass.
The kinetic energy gives finite action for the first component of
$b_{\rm graph}$. For the second component,
\[
 \int_0^T\!\int
 \varrho|j'(\log\varrho)\dv v|^2\,dx\,dt
 \le2K_{\rm sat}
       \int_0^T\!\int|\dv v|^2\,dx\,dt<\infty.
\]
Proposition~\ref{r3:paths} consequently gives a measure on curves
$(X,L)$ with the graph marginal for almost every time and its vague
representative at every time. These curves satisfy
\[
 X'=v(t,X),\qquad
 L'=-j'(\log\varrho(t,X))\dv v(t,X)
\]
almost everywhere. Applying the same construction to $(r,U)$ gives
$(Y,L_R)$. If $K_{\rm sat}>\|r\|_\infty$, the reference graph identity gives
\[
 R(t)=e^{L_R(t)}=r(t,Y(t))>0
 \quad\hbox{for }dt\,d\eta\hbox{-almost every }(t,\hbox{path}).
\]
For almost every reference path, $L_R$ is absolutely continuous;
its almost everywhere upper bound therefore extends to every time.
Thus $R=e^{L_R}$ is a positive, bounded, absolutely continuous path
coordinate on $[0,T]$, and
\[
 R'=-R\dv U(t,Y)
 \quad\hbox{for almost every time along almost every path}.
\]
Vacuum has zero mass and does not require a value of the logarithm.

Disintegrate both path measures over the initial position. One may
first multiply them by the same strictly positive, integrable
function of the initial position relative to $\rho_0\,dx$,
normalize, and take regular conditional probabilities on the Polish
path spaces. Integrating the product of these conditional
probabilities against $\rho_0\,dx$ gives a measure, again denoted
by $\eta$, such that
\[
 X(0)=Y(0)\quad\eta\text{-a.e.},\qquad
 (X(t))_\#\eta=\varrho_t\,dx,
 \qquad (Y(t))_\#\eta=r_t\,dx,
 \qquad 0\le t\le T.
\]
We use $\E f=\int f\,d\eta$ only for integrable or nonnegative
functions. Conditional averages given $X$ refer to probability
kernels over the locally finite $X$-marginal.

For a bounded spatial set $B$, the graph mass with $L<-N$ is at
most $|B|e^{-N}$, and the upper logarithmic coordinate is bounded
by saturation. Compact cutoffs in $L$ therefore recover the vaguely
continuous spatial traces upon projection. The marginal identities
above use these traces at every time.

Fix a common full-measure set $\mathcal G\subset(0,T)$ on which
both phase-space marginals are the actual density graphs, using a
countable determining family of compact tests. At $t=0$ use their
prescribed initial graphs. For each fixed $t\in\mathcal G$ we may
therefore write $S=\varrho(t,X)$ and $R=r(t,Y)$
$\eta$-almost everywhere. The absolutely continuous path coordinates
and transport weights are defined throughout $[0,T]$; density graph
identities in time integrals hold $dt\,d\eta$-almost everywhere.
All subsequent comparison endpoints are selected from the
intersection of $\mathcal G$ with the common full-measure set of
energy and scalar Lebesgue times. This choice is fixed before taking
any endpoint or regularization limit.
\end{proof}

\subsection{Mass coupling and transport weights}

Choose thresholds
\[
 K_{\rm in}>2\max\{1,\|r\|_\infty,\|\rho_0\|_\infty\},
 \qquad M_0>2K_{\rm in},
\]
and set
\[
 \begin{gathered}
 \Lambda(t)=\frac{\|G^-(t)\|_\infty+a}{\nu},\qquad
 M(t)=M_0\exp\!\left(\int_0^t\Lambda(s)\,ds\right),\\
 M_*=M(T),\qquad K_{\rm sat}>2M_*,\qquad K>2M_*.
 \end{gathered}
\]
The logarithmic saturation is chosen with this value of
$K_{\rm sat}$. On each path define
\[
 \begin{aligned}
 H_{\rm rec}(t)
   &=\max_{0\le s\le t}(L(s)-\log M(s))_+,\\
 \theta(t)&=\left(1-\frac{H_{\rm rec}(t)}{\log2}\right)_+^2,
 \qquad b=\theta R^{\gamma-1}.
 \end{aligned}
\]
The running maximum $H_{\rm rec}$ is absolutely continuous. It
increases only when $L-\log M$ attains that maximum, and
$H_{\rm rec}'\le(L'-\Lambda)_+$. On $\{\theta>0\}$ the logarithm
has not reached the saturation range, so
\[
 S=e^L\le2M_*,\qquad L'=-\dv v(t,X).
\]

The weighted and complementary densities, and the transported
pressure, are defined by
\[
 \begin{aligned}
 \varrho_{\rm w}&=\varrho\E[\theta\mid X],
 &r_{\rm w}&=r\E[\theta\mid Y],\\
 \varrho_{\rm c}&=\varrho-\varrho_{\rm w},
 &r_{\rm c}&=r-r_{\rm w},\\
 q&=a\varrho\E[b\mid X],
 &\ell&=\E(1-\theta).
 \end{aligned}
\]
Equivalently, $q\,dx=X_\#(ab\eta)$. The restriction of the
$X$-marginal to $\{\theta>0\}$ has density at most $2M_*$, and
the $Y$-marginal has density at most $\|r\|_\infty$. Hence $q$
is bounded and $q^2\le C\varrho$. Both complementary densities
have total mass $\ell$. This decomposition retains all mass and
momentum in the original equations.

\begin{lemma}[Weighted transport and mass loss]\label{lem:matched-sources}
The potential $c=\nu^{-1}\Rop(q-P)$ is well defined and satisfies
$\nabla c\in L^\infty(0,T;L^2)$. Set
\[
 \widetilde U=U+c,\qquad
 z=v-\widetilde U,\qquad
 \Delta(t)=\int_0^tD(z(s))\,ds.
\]
Then
\[
 \ell(t)\le Ct\Delta(t).
\]
The weighted densities and pressure satisfy
\[
 \begin{aligned}
 (\varrho_{\rm w})_t+\dv(\varrho_{\rm w}v)&=-k,\\
 (\varrho_{\rm c})_t+\dv(\varrho_{\rm c}v)&=k,\\
 q_t+\dv(qv)&=-(\gamma-1)F_U-\kappa,
 \end{aligned}
\]
where
\[
 \begin{aligned}
 k&=\varrho\E[-\theta'\mid X],\\
 \kappa&=a\varrho\E[R^{\gamma-1}(-\theta')\mid X],\\
 F_U&=a\varrho\E[b\dv U(Y)\mid X],
 \end{aligned}
 \qquad 0\le k,\kappa\le C|\dv z|.
\]
The initial values of $q$ and $\varrho_{\rm w}$ are
$p(\rho_0)$ and $\rho_0$, respectively.
\end{lemma}

\begin{proof}
\medskip
\noindent\emph{Step 1: Finiteness of the complementary mass.}
Before the first time at which $L=\log M$, the density along the
path remains below $M_*$. Since $\Lambda\ge0$, reaching this
threshold requires
\[
 \int_0^{t_{\rm hit}}|\dv v(s,X(s))|\,ds
 \ge\log\frac{M_0}{K_{\rm in}}.
\]
Square this bound, apply Cauchy--Schwarz in time, and integrate
over the paths reaching the threshold by $t$. The marginal before
the first hitting time is bounded by $M_*$. The measure of these
paths is consequently at most
$Ct\int_0^t\|\dv v\|_2^2\,ds$. Since only these paths can lose
weight, $\ell(t)$ is finite. This step uses the original velocity
and precedes the definition of the correction field.

\medskip
\noindent\emph{Step 2: Definition of the pressure correction.}
On $\{\varrho\le2M_*\}$,
$\varrho_{\rm w}-1=(\varrho-1)-\varrho_{\rm c}$ belongs to
$L^2$, by the relative energy and
\[
 \int_{\{\varrho\le2M_*\}}\varrho_{\rm c}^2\,dx
 \le2M_*\ell.
\]
On the complementary region $\varrho_{\rm w}=0$, and its volume
is bounded by the energy. Subtracting $a\varrho_{\rm w}$ from
$q$ and using conditional Cauchy--Schwarz gives
\[
 \begin{aligned}
 \|q-a\varrho_{\rm w}\|_2^2
 &\le C\E[\theta|R^{\gamma-1}-1|^2]\\
 &\le C\int r|r^{\gamma-1}-1|^2\,dx
 \le C\int H(r)\,dx.
 \end{aligned}
\]
The last inequality follows by expansion at one and the upper
bound for $r$. Thus $q-a$ and $P-a$ are uniformly bounded in
$L^2\cap L^\infty$. Their Newton potentials have gradients in
$L^2$ and representatives in $L^6$. Splitting the Newton kernel
into its near and far parts also gives bounded representatives.
This defines $z$ and proves $\Delta(T)<\infty$, without yet using
an inhomogeneous $L^2$ bound for $c$.

\medskip
\noindent\emph{Step 3: Difference estimate and transport identities.}
The corrected divergence satisfies
\[
 \nu\dv\widetilde U=G+q-a\ge-\nu\Lambda.
\]
Before the first hitting time, and wherever the weight decreases,
$L'-\Lambda\le-\dv z(X)$. Let $H_t$ be the set of paths that
reach the threshold by $t$. Minkowski's inequality, applied before
the first hit, gives
\[
 \begin{aligned}
 \log\frac{M_0}{K_{\rm in}}\,\eta(H_t)^{1/2}
 &\le\int_0^t
   \|\one_{\{u<t_{\rm hit}\}}\dv z(u,X(u))\|_{L^2(d\eta)}\,du\\
 &\le C\int_0^t\sqrt{D(z(u))}\,du.
 \end{aligned}
\]
Since $\ell(t)\le\eta(H_t)$, this proves
\[
 \sqrt{\ell(t)}\le C\int_0^t\sqrt{D(z(u))}\,du,
\]
and Cauchy--Schwarz yields $\ell(t)\le Ct\Delta(t)$.
The stronger square-root estimate will also be used for the
terminal kinetic energy.

The derivative of the weight satisfies
$-\theta'\le C(\dv z)^-(X)$ on $\{\theta>0\}$ and vanishes
elsewhere. For compact space--time tests $\phi$, differentiate
$\theta\phi(t,X)$ and $ab\phi(t,X)$, using
\[
 b'=R^{\gamma-1}\theta'-(\gamma-1)b\dv U(Y).
\]
The bounded marginal on the support of the changing weight gives
the source estimates, transport identities, and initial values.
The local integrals are justified by the kinetic action and the
bounded weighted marginal densities. Subtraction from the original
mass equation gives the equation for $\varrho_{\rm c}$.
\end{proof}

\subsection{Inertial estimates and displacement}\label{sec:displacement}

We use both quadratic and cubic displacements. The first controls
the low frequencies of the pressure correction in $L^2$; the second
controls the inertial force in $\dot H^{-1}$. Put
\[
 d=|X-Y|,\qquad
 \delta_j=\bigl(\E[\theta d^j]\bigr)^{1/j},
 \qquad j=2,3.
\]
These quantities are finite without a moment assumption on either
spatial marginal. Indeed, monotonicity of $\theta$ and initial
matching imply
\[
 \theta(t)^{1/j}d(t)
 \le\int_0^t\theta(s)^{1/j}
       |v(s,X(s))-U(s,Y(s))|\,ds.
\]
For $j=2$, the norm of the integrand in $L^2(d\eta)$ is controlled
by the two kinetic energies. For $j=3$, interpolate the weighted
$L^2$ and $L^6$ norms. The latter is bounded by
$C(\|\nabla v\|_2+\|\nabla U\|_2)$, by the marginal bounds
and homogeneous Sobolev embedding. Minkowski's inequality and
H\"older's inequality in time yield
\[
 \begin{aligned}
 \delta_2(t)&\le Ct,\\
 \delta_3(t)&\le Ct^{3/4}
 \left(\int_0^t
   (\|\nabla v(s)\|_2^2+\|\nabla U(s)\|_2^2)\,ds
 \right)^{1/4}.
 \end{aligned}
\]
The same pathwise upper bound, evaluated at $T$, belongs to
$L^j(d\eta)$. Dominated convergence therefore gives continuity
of $\delta_j$.

On a subinterval $[s,t]$, apply the path increment inequality to
$d\wedge N$, multiply by $\theta(t)^{1/j}$, and use monotonicity
of the weight in the initial term and the integral. Minkowski's
inequality followed by monotone convergence gives
\[
 \delta_j(t)-\delta_j(s)\le\int_s^t f_j(u)\,du,
 \qquad
 f_j=\bigl(\E[\theta|v(X)-U(Y)|^j]\bigr)^{1/j}.
\]
Thus $\delta_j\in BV$, $d\delta_j\le f_j\,dt$, and its
singular derivative is nonpositive.

\begin{lemma}[Weighted potentials]\label{lem:R3-pushforward}
Let $a_*$ be a bounded measurable spatial function, and define
\[
 Q_*\,dx=X_\#(\theta a_*(Y)\eta),\qquad P_*=ra_*.
\]
For signed functions the push-forward is understood locally. Set
\[
 \chi_2=\delta_2+\ell^{5/6},\qquad
 \chi_3=\delta_3+\ell^{2/3}.
\]
The homogeneous potential satisfies
\[
 \begin{aligned}
 \|\Rop(Q_*-P_*)\|_j
   &\le C\|a_*\|_\infty\chi_j,
   &&j=2,3,\\
 \|\Rop(Q_*-P_*)\|_\infty
   &\le C\|a_*\|_\infty(1+\chi_2).
 \end{aligned}
\]
In particular, $c\in L^\infty(0,T;L^2)$ and
$z\in L^2(0,T;H^1)$.
\end{lemma}

\begin{proof}
For $\phi\in C_c^\infty$, the marginal identities give
\[
 \int(Q_*-P_*)\phi\,dx
 =\E[\theta a_*(Y)(\phi(X)-\phi(Y))]
       -\int r_{\rm c}a_*\phi\,dx.
\]
The two-point Sobolev inequality
\[
 |\phi(x)-\phi(y)|
 \le C|x-y|
 \bigl(\mathcal M|\nabla\phi|(x)+
       \mathcal M|\nabla\phi|(y)\bigr)
\]
follows from telescoping ball averages and Poincar\'e's inequality;
see~\cite[Lemmas~A.2--A.3]{CrippaDeLellis2008}. The exceptional
null sets have zero weighted marginals. H\"older's inequality
with exponents $j,j'$ and the maximal-function estimate
\cite{Stein1970} bound the path term by
\[
 C\|a_*\|_\infty\delta_j\|\nabla\phi\|_{j'}.
\]
Since $0\le r_{\rm c}\le C$ and $\int r_{\rm c}\,dx=\ell$,
the complementary term is bounded by
\[
 C\|a_*\|_\infty\ell^{5/6}\|\phi\|_6
 \quad\text{if }j=2,
 \qquad
 C\|a_*\|_\infty\ell^{2/3}\|\phi\|_3
 \quad\text{if }j=3.
\]
Homogeneous Sobolev embedding controls these test norms by
$C\|\nabla\phi\|_{j'}$. Extend the resulting functional to
$\dot W^{1,j'}$ by density, and use $\phi=\Rop^*\psi$ with
\[
 \|\nabla\phi\|_{j'}\le C\|\psi\|_{j'}.
\]
Duality proves the $L^j$ estimates. The $L^2$ and $L^3$
representatives coincide: their Fourier transforms agree away
from zero, and their difference belongs to $L^2+L^3$, so it cannot
be a nonzero polynomial.

For the supremum estimate, let $J$ be a smooth radial mollifier
of unit integral supported in the unit ball. If $K_N$ is the
gradient of the Newton kernel, then $K_N-J*K_N$ vanishes outside
that ball by harmonicity and is integrable inside it.
Writing $g=\Rop(Q_*-P_*)$, this gives an integrable kernel for
$g-J*g$. More explicitly,
$H=\Delta^{-1}(\delta_0-J)$ is compactly supported by the
mean-value property, and in distributions
\[
 g-J*g=H*\Delta g=\nabla H*(Q_*-P_*).
\]
Both $Q_*$ and $P_*$ are bounded by $C\|a_*\|_\infty$, while
\[
 \|J*g\|_\infty\le\|J\|_2\|g\|_2.
\]
This proves the supremum bound. Taking $a_*=ar^{\gamma-1}$
and using the finite-energy $L^2(0,T;H^1)$ velocity estimates
gives the assertions for $c$ and $z$.
\end{proof}

\begin{lemma}[Inertial difference]\label{prop:frac-inertia}
With $g=\|\sqrt r A\|_2$ and $h=\|\nabla A\|_2$, the force
$F=(r-\varrho_{\rm w})A$ satisfies
\[
 \|F\|_{\dot H^{-1}}^2
 \le C(\delta_3^2h^2+\ell gh),
 \qquad
 \|\Rop F\|_2\le C\|F\|_{\dot H^{-1}}.
\]
\end{lemma}

\begin{proof}
Decompose the force as
\[
 (r-\varrho_{\rm w})A
 =(r_{\rm w}-\varrho_{\rm w})A+r_{\rm c}A.
\]
For a compactly supported smooth vector field $\phi$, the first
term is tested through the difference of $(A\cdot\phi)(Y)$ and
$(A\cdot\phi)(X)$. The two-point estimate with $j=3$ gives
\[
 \begin{aligned}
 \left|\int(r_{\rm w}-\varrho_{\rm w})A\cdot\phi\,dx\right|
 &\le C\delta_3\|\nabla(A\cdot\phi)\|_{3/2}\\
 &\le C\delta_3h\|\nabla\phi\|_2,
 \end{aligned}
\]
by homogeneous Sobolev embedding for both factors.
For the complementary term, Cauchy--Schwarz yields
\[
 \left|\int r_{\rm c}A\cdot\phi\,dx\right|
 \le g\|r_{\rm c}\|_{3/2}^{1/2}\|\phi\|_6
 \le Cg\ell^{1/3}\|\nabla\phi\|_2.
\]
H\"older's inequality also bounds this pairing by
$C\ell^{2/3}h\|\nabla\phi\|_2$. The square of the smaller
bound is at most their product, giving $C\ell gh$ in the
squared dual norm. Combining the two parts proves the first
estimate. The potential estimate follows componentwise by
homogeneous duality.
\end{proof}

\begin{lemma}[Normalized displacements]\label{prop:frac-displacement}
Set
\[
 \begin{gathered}
 K_z=\int\varrho|z|^2\,dx,
 \qquad
 Y_\beta(t)=\frac{\delta_2(t)^2+\delta_3(t)^2}{t^{2-\beta}},\\
 W=U-\nu^{-1}\Rop(P-a),\\
 L_0=1+\|\nabla W\|_\infty+\|G\|_\infty+\|\dv U\|_\infty.
 \end{gathered}
\]
Let $Z$ be bounded and nondecreasing, and control
$K_z,Y_\beta,\Delta$ on $[\tau,t]$. For every $\varepsilon>0$,
\[
 \begin{aligned}
 Y_\beta(t)\le{}&Y_\beta(\tau)
       +\varepsilon\int_\tau^tD(z(u))\,du\\
 &+C_\varepsilon\int_\tau^t k_X(u)\Psi(Z(u))\,du,
 \end{aligned}
\]
where
\[
 \begin{aligned}
 k_X(u)={}&1+L_0(u)+|\log u|
       +u^{-(2-\beta)/2}+u^{-2(2-\beta)/3}\\
       &+u^{\beta-1/3}+u^{\beta-2/3},
 \end{aligned}
\]
and $\Psi(y)=y\log(e+1/y)$ for $y>0$, with $\Psi(0)=0$.
Moreover, $Y_\beta(0+)=0$ for $\beta>1/2$.
\end{lemma}

\begin{proof}
Split the relative speed as
\[
 v(X)-U(Y)=z(X)+c(X)+U(X)-U(Y).
\]
The weighted $L^2$ norm of $z(X)$ is at most $\sqrt{K_z}$.
Interpolation with the homogeneous $L^6$ estimate bounds its
weighted $L^3$ norm by $CK_z^{1/4}D(z)^{1/4}$.
Lemma~\ref{lem:R3-pushforward} bounds the correction term by
$C\chi_j$. The contribution of $W(X)-W(Y)$ is at most
$\|\nabla W\|_\infty\delta_j$.

For $V_r=\nu^{-1}\Rop(P-a)$, first consider
$\{d\le\delta_j\}$. The two-point Sobolev estimate gives
\[
 \E\bigl[\theta|V_r(X)-V_r(Y)|^j
                \one_{\{d\le\delta_j\}}\bigr]
 \le C\delta_j^j\|\nabla V_r\|_j^j,
\]
where $\|\nabla V_r\|_j\le C$ follows from
$P-a\in L^2\cap L^\infty$. On $d>\delta_j$, the global
log-Lipschitz estimate gives
\[
 |V_r(X)-V_r(Y)|
 \le Cd\log(e+C/\delta_j).
\]
This also covers distances larger than one, by boundedness of
$V_r$. Neither estimate requires the set
$\{d\le\delta_j\}$ to have finite path measure.

Define $\Phi(s)=s\log(e+C/s)$ for $s>0$, with $\Phi(0)=0$.
The preceding estimates yield
\[
 \begin{gathered}
 d\delta_j
 \le C\bigl(f_{z,j}+L_0\delta_j+
                \Phi(\delta_j)+\ell^{b_j}\bigr)\,dt,\\
 b_2=\frac56,\qquad b_3=\frac23.
 \end{gathered}
\]
where $f_{z,2}=\sqrt{K_z}$ and
$f_{z,3}=K_z^{1/4}D(z)^{1/4}$, up to a fixed constant.

Apply the BV chain rule to $Y_j=\delta_j^2/t^{2-\beta}$.
Its singular part is nonpositive, and the term
$-(2-\beta)Y_j/t$ may be discarded. For $j=2$, the velocity
term is bounded by
\[
 Ct^{-(2-\beta)/2}(Y_2+K_z).
\]
For $j=3$, Young's inequality gives
\[
 \varepsilon D(z)
 +C_\varepsilon t^{-2(2-\beta)/3}Y_3^{2/3}K_z^{1/3}.
\]
Substituting $\delta_j=t^{(2-\beta)/2}\sqrt{Y_j}$ bounds the
logarithmic terms by $C\Psi(Y_j)+C|\log t|Y_j$.
Finally, Lemma~\ref{lem:matched-sources} gives
\[
 \ell^{2b_j}t^{-(2-\beta)}
 \le Ct^{2b_j-2+\beta}Z^{2b_j}.
\]
Since $Z$ is bounded and $2b_j>1$, this is at most the
corresponding time coefficient multiplied by $CZ$. Adding the
two inequalities proves the stated estimate.

The absolute displacement bounds established above give
\[
 Y_2(t)\le Ct^\beta,
 \qquad
 Y_3(t)\le Ct^{\beta-1/2}
 \left(\int_0^t
   (\|\nabla v\|_2^2+\|\nabla U\|_2^2)\,du
 \right)^{1/2}.
\]
Thus $Y_\beta(t)\to0$ as $t\downarrow0$. All the time
coefficients in the estimate are integrable at zero when
$\beta>1/2$.
\end{proof}

\subsection{Relative pressure}\label{sec:entropy}

The pressure comparison must use finite quantities despite the
nonzero pressure at infinity. We retain the nonnegative pressure
discrepancy on the mass paths and renormalize its complement before
taking a time derivative.

Choose a bounded smooth function $j_0$ such that
$j_0(1)=1$, $j_0'(1)=\gamma-1$, and $j_0'$ is supported in a
compact subinterval of $(0,K_{\rm sat})$. Set
\[
 y=y_X=\min(S,K)^{\gamma-1},
 \qquad p_c(s)=as\min(s,K)^{\gamma-1},
\]
and define
\[
 \begin{gathered}
 F_c=\frac{a}{\gamma-1}
       \left(y-b-b\log\frac yb\right),
 \qquad H_c=\E F_c,\\
 \pi_E=p(\varrho)-p_c(\varrho),
 \qquad
 \Pi=p(\varrho)\one_{\{\varrho>K\}}.
 \end{gathered}
\]
Logarithmic products with factor $b=0$ are set to zero. The
quantity $\pi_E$ is the internal energy remainder, up to the
factor $1/(\gamma-1)$; $\Pi$ is the full pressure on the
high-density region. They will play different roles in the
energy and momentum equations.

For the pressure complement, introduce
\[
 \begin{aligned}
 T(S,b)&=b\left(1+\log\frac{S^{\gamma-1}}b\right)-j_0(S),\\
 F_0(s)&=sj_0(s)-\gamma s+\gamma-1,
 \end{aligned}
\]
and set
\[
 \widehat B=\frac{a}{\gamma-1}
       \left(\E T(S,b)+\int F_0(\varrho)\,dx\right).
\]
Both integrands have their constant and linear parts removed at
the far-field state. Thus this definition does not subtract two
infinite pressure integrals.

\begin{proposition}[Relative pressure complement]\label{lem:relative-pressure}
The preceding integrals are absolutely convergent, with bounds
depending on the two energy bounds, the fixed thresholds, and
$\ell$. The pressure complement has an absolutely continuous
representative satisfying
\[
 \begin{gathered}
 \widehat B(0)=\int H(\rho_0)\,dx,\\
 H_c+\widehat B+\frac{1}{\gamma-1}\int\pi_E\,dx
 =\int H(\varrho)\,dx.
 \end{gathered}
\]
For almost every time,
\[
 \begin{aligned}
 \widehat B'={}&-\int(q-a)\dv v\,dx\\
 &-a\E\left[b\log\frac{S^{\gamma-1}}b\,\dv U(Y)\right]-J,\\
 J={}&\frac{a}{\gamma-1}
       \E\left[R^{\gamma-1}(-\theta')
                     \log\frac{S^{\gamma-1}}b\right].
 \end{aligned}
\]
The integrand defining $J$ is set to zero off
$\{-\theta'>0\}$. Moreover,
\[
 0\le J\le C\sqrt{H_cD(z)},
 \qquad
 \|k\|_1+\|\kappa\|_1\le C\sqrt{H_cD(z)}.
\]
\end{proposition}

\begin{proof}
\medskip
\noindent\emph{Step 1: Integrability and the energy decomposition.}
At $S=b=1$, the function $T$ and its first derivatives vanish.
The same quadratic estimate holds for $F_c$. Near
$S=R=\theta=1$, Taylor's formula therefore gives
\[
 |T(S,b)|+F_c
 \le C\bigl((S-1)^2+(R-1)^2+(1-\theta)\bigr).
\]
The weighted integrals of these terms are controlled by the two
relative energies and $\ell$. Away from this neighborhood, the
union of
\[
 \{|S-1|>c\},\qquad
 \{|R-1|>c\},\qquad
 \{1-\theta>c\}
\]
has finite path measure. On the first two sets, relative energy
controls the integral of the corresponding density; on the last,
use $\ell$. Both $b$ and $y$ are bounded. The only remaining
potentially unbounded term is $b\log S$ at small $S$, since
$b=0$ above $2M_*$. For $k=1,2$,
\[
 \int_{\{0<\varrho<1/2\}}
           \varrho|\log\varrho|^k\,dx<\infty:
\]
the volume of this set is controlled by the relative energy, and
the scalar integrand is bounded. Also $b\log b$ remains bounded
at zero. This proves integrability of $T$ and $F_c$.

The same decomposition yields
\[
 \begin{aligned}
 &\left\|b\log\frac{S^{\gamma-1}}b\right\|_{L^2(d\eta)}^2
 +\|Sj_0'(S)-(\gamma-1)b\|_{L^2(d\eta)}^2\\
 &\qquad\le C\left(
       \int H(\varrho)\,dx
       +\int H(r)\,dx+\ell\right).
 \end{aligned}
\]
Both expressions inside the norms vanish at equilibrium and are
bounded there by the first-order deviations. Since
$F_0(1)=F_0'(1)=0$ and $F_0$ grows at most linearly,
\[
 |F_0(s)|\le CH(s).
\]

To prove the energy identity, add the path integrands before
integrating. On $b>0$, $y=S^{\gamma-1}$ and the logarithms
cancel. On $b=0$, their sum is again
$a(y-j_0(S))/(\gamma-1)$. The $X$-marginal and the Eulerian
term $F_0(\varrho)$ give the centered truncated internal energy;
adding $\pi_E/(\gamma-1)$ recovers $H(\varrho)$.
At time zero, $S=R=\rho_0(X(0))$ and $\theta=1$, so
$F_c=\pi_E=0$.

\medskip
\noindent\emph{Step 2: Differentiation along the mass paths.}
The function $j_0(S)$ is absolutely continuous along a path.
In the unsaturated range it equals $j_0(e^L)$, and it is constant
beyond the support of $j_0'$. On $b>0$, we also have $S=e^L$.
The factor $\theta\log\theta$ is absolutely continuous through
extinction because
$x\mapsto(x_+)^2\log((x_+)^2)$ is locally Lipschitz and has
derivative zero at zero. The function $R$ is positive and
absolutely continuous on each compact path interval.
The chain and product rules consequently give
\[
 \begin{aligned}
 \partial_tT={}&
   [Sj_0'(S)-(\gamma-1)b]\dv v(X)\\
 &-(\gamma-1)b\log\frac{S^{\gamma-1}}b\,\dv U(Y)\\
 &+R^{\gamma-1}\theta'\log\frac{S^{\gamma-1}}b.
 \end{aligned}
\]
The coefficient in the first line vanishes above a fixed density
threshold. Its pairing is integrable by the $L^2(d\eta)$ bound
from Step~1 and the bounded $X$-marginal on that density range.
The second coefficient pairs in $L^2(d\eta)$ with
$\dv U(Y)$, because the reference marginal density is bounded.
These bounds remain integrable in time down to zero.

Where $-\theta'>0$, we have
\[
 M_0\le S\le2M_*,\qquad
 \frac{b}{S^{\gamma-1}}
 \le\left(\frac{\|r\|_\infty}{M_0}\right)^{\gamma-1}<1.
\]
Thus $F_c\ge c>0$ on this set, and the logarithm in $J$ is
nonnegative. The square cutoff defining $\theta$ satisfies
\[
 (1+|\log\theta|)
       |\partial_{H_{\rm rec}}\theta|\le C.
\]
Since $R^{\gamma-1}|\log R|$ is bounded on the reference
density range, the integrands associated with $k,\kappa,J$
are bounded in absolute value by
$C\one_{\{-\theta'>0\}}|\dv z(X)|$.
Cauchy--Schwarz, the bound
$\eta\{-\theta'>0\}\le CH_c$, and the bounded $X$-marginal
on $\{\theta>0\}$ prove the three source estimates.
The full path derivative is therefore absolutely integrable.
Integration of the absolutely continuous path representatives,
with their initial values, justifies differentiation of
$\E T$ from time zero.

\medskip
\noindent\emph{Step 3: Renormalization and cancellation.}
The renormalized equation for $F_0(\varrho)$ has source
\[
 -\bigl(\varrho^2j_0'(\varrho)-(\gamma-1)\bigr)\dv v.
\]
For compact tests, subtract the high-density linear part of
$F_0$, restore it with the continuity equation, and account
for its constant part through
$\dv(cv)=c\dv v$. The source coefficient lies in $L^2$:
it vanishes at one, is locally Lipschitz there, and is bounded
on the complementary density range.

To pass to a constant spatial test, split the flux according to
$\varrho\le K$ and $\varrho>K$. On the first region,
$F_0(\varrho)\in L^1\cap L^2$; interpolation to $L^{6/5}$
and Sobolev embedding make its product with $v$ integrable.
On the second region the flux is bounded in $L^1$ by
\[
 C\left(\int_{\{\varrho>K\}}\varrho\,dx\right)^{1/2}
  \left(\int\varrho|v|^2\,dx\right)^{1/2}.
\]
Spatial cutoffs with gradients of order $N^{-1}$ therefore
produce vanishing flux errors, including for time tests that
meet the initial time. This proves absolute continuity of
$\int F_0(\varrho)\,dx$ with its prescribed initial trace.

In the path derivative, retain the coefficient
$Sj_0'(S)-(\gamma-1)b$ as a single expression. Its push-forward
under $X$ is
\[
 \varrho^2j_0'(\varrho)-\frac{\gamma-1}{a}q.
\]
This belongs to $L^2$ by the bounded marginal on the support
of the path coefficient and its $L^2(d\eta)$ estimate.
Subtracting the Eulerian coefficient
$\varrho^2j_0'(\varrho)-(\gamma-1)$ in the same $L^2$
pairing, and multiplying by $a/(\gamma-1)$, leaves
$-(q-a)\dv v$. This proves the pressure evolution identity
and completes the identification of the initial value.
\end{proof}

\begin{lemma}[Relative pressure and the pressure tail]\label{piG:tails}
The pressure tail and the pressure difference satisfy
\[
 \int\Pi\,dx
 \le\int\pi_E\,dx+(\gamma-1)H_c,
 \qquad
 \|p(\varrho)-\Pi-q\|_2^2\le CH_c.
\]
The signed pressure production satisfies
\[
 \mathcal P_c
 :=a\E[(y-b)(q(X)-p(R))]\ge-C\ell.
\]
\end{lemma}

\begin{proof}
On $S>K$, all pressure weights vanish, $q(X)=0$, and
$F_c=aK^{\gamma-1}/(\gamma-1)$. Thus $(\gamma-1)H_c$
controls
$aK^{\gamma-1}\int_{\{\varrho>K\}}\varrho\,dx$, which is
the difference between the two integrated pressure tails.
On $S\le K$, conditional Jensen gives
\[
 \int_{\{\varrho\le K\}}|p(\varrho)-q|^2\,dx
 \le a^2K\E|y-b|^2.
\]
Scalar convexity yields
\[
 (y-b)^2\le2\max(y,b)\frac{\gamma-1}{a}F_c.
\]
The pressure difference vanishes on $\{\varrho>K\}$, which
proves the first two estimates.

Set $Q=b^{1/(\gamma-1)}$. Conditioning on $X$ gives
\[
 \begin{aligned}
 \frac1a\E[(y-b)(q(X)-aQ^\gamma)]
 ={}&\E[b(y-b)(S-Q)]\\
 &+\E[S\operatorname{Var}(b\mid X)].
 \end{aligned}
\]
Indeed, $q(X)=aS\E[b\mid X]$ and $Q^\gamma=bQ$.
Perform this calculation under the conditional probability at
each $X$ before integrating. Both terms on the right are
nonnegative, since $y=S^{\gamma-1}$ wherever $b>0$.

The pairing on the left is integrable. We have
$y-b\in L^2(d\eta)$ by the preceding convexity bound.
On $S\le K$, the square integrability of $q(X)-a$ follows
from $q-a\in L^2$ and the bounded marginal; on $S>K$, use
the finite high-density mass and boundedness of $q$.
Also $p(R)-a\in L^2(d\eta)$ by the bounded reference density
and its relative energy, while
\[
 |p(R)-aQ^\gamma|\le C(1-\theta).
\]
The conditional identity may therefore be integrated.
Since $y$ and $b$ are bounded, replacing $aQ^\gamma$ by
$p(R)$ contributes at most $C\E(1-\theta)=C\ell$.
\end{proof}

\subsection{Pressure source estimates}

The source estimates also control the low frequencies in the
evolution of the comparison potential. Interpolation between
the $L^1$ and $L^2$ bounds for $\kappa$, followed by the
homogeneous potential estimate, gives
\[
 \begin{aligned}
 \|\Rop\kappa\|_2
 &\le C\|\kappa\|_{6/5}
 \le CH_c^{1/3}\sqrt{D(z)},\\
 \|\Rop\kappa\|_6
 &\le C\sqrt{D(z)}.
 \end{aligned}
\]
For $F_U$, apply Lemma~\ref{lem:R3-pushforward} with the
bounded function $ar^{\gamma-1}\dv U$. Splitting
\[
 P\dv U=(P-a)\dv U+a\dv U
\]
and using $\Qop=\Rop\dv$ yield
\[
 \begin{aligned}
 \|\Rop F_U\|_2
 \le{}&C\chi_2\|\dv U\|_\infty\\
 &+C\|P-a\|_3\|\dv U\|_2
       +a\|\Qop U\|_2.
 \end{aligned}
\]
The middle product belongs to $L^{6/5}$, and $\Qop$ is
bounded on $L^2$. Conditional Cauchy--Schwarz and the two
bounded weighted marginals also give
\[
 \|F_U\|_2\le C\|\dv U\|_2.
\]
These estimates use the same homogeneous normalization as the
preceding potential bounds. They supply the time regularity
needed to identify the pressure-potential representatives in
the weak momentum tests of Section~\ref{sec:frac-ledger}.

\section{Weak--weak uniqueness}\label{sec:frac-ledger}

We now combine the pressure and displacement estimates with the weak
momentum equation. Throughout this section the two solutions have the
same physical parameters and the normalized far-field density is one.
We write $a=p(1)$ and denote the weighted and complementary densities
by $\varrho_{\rm w}$ and $\varrho_{\rm c}$.
The main difficulty is the pairing of the complementary momentum with
the material derivative of the transported pressure potential. Although
the pressure mark is bounded, the gradient of its potential need not be
bounded. We estimate the time and convective derivatives together,
using the equation for the mixed momentum.

Recall the decomposition
\[
\begin{aligned}
 P&=p(r), &
 V_r&=\frac1\nu\Rop(P-a), &
 V&=\frac1\nu\Rop(q-a),\\
 W&=U-V_r, &
 c&=V-V_r, &
 \widetilde U&=W+V,\qquad z=v-\widetilde U.
\end{aligned}
\]
Here $\Rop=\nabla\Delta^{-1}$ and $\Qop=\Rop\dv$ are the
homogeneous potential and gradient projection. Their representatives are
fixed by the Sobolev spaces established in Section~\ref{sec:graph}.
In particular, the difference $c$ belongs to $L^2$, even though $V$
and $V_r$ need not belong to $L^2$ separately. We write
\[
\begin{gathered}
 D_v=\partial_s+v\cdot\nabla,\qquad
 D=D(z),\qquad \Delta(t)=\int_0^tD(z(s))\,ds,\\
 K_z=\int\varrho|z|^2\,dx,\qquad
 g=\|\sqrt r A\|_2,\qquad h=\|\nabla A\|_2,\\
 L_0=1+\|\nabla W\|_\infty+\|G\|_\infty+\|\dv U\|_\infty.
\end{gathered}
\]
The pressure energy and the normalized displacement are
\[
 E_c=\frac{K_z}{2}+H_c+\frac1{\gamma-1}\int\pi_E\,dx,
 \qquad
 Y_\beta(t)=\frac{\delta_2(t)^2+\delta_3(t)^2}{t^{2-\beta}}.
\]
For $0<\tau<t\le T'<T$, define
\begin{equation}\label{r3:eq:comparison-quantity}
\begin{aligned}
 Z(t)={}&\Delta(t)+E_c(\tau)+Y_\beta(\tau)\\
       &+\ess_{\tau<s<t}\bigl(E_c(s)+Y_\beta(s)\bigr).
\end{aligned}
\end{equation}
At the left endpoint we set
$Z(\tau)=\Delta(\tau)+E_c(\tau)+Y_\beta(\tau)$.
We use left Lebesgue times for the scalar comparison quantities, so
that the essential supremum also controls the terminal slices.
For fixed $\tau$, $Z$ is nondecreasing; its upper bound will be denoted
by $C_*$. Lemma~\ref{r3:anchor} establishes a bound independent of
$\tau$ when the initial density is common. The initial trace argument
uses the preceding transport estimates and does not depend on the
comparison inequality proved below.

\subsection{Time representatives}

Before testing on a closed time interval, we fix representatives of
the pressure potential and the mixed momentum. On the whole space,
continuity of the potential requires a separate estimate at low
frequencies.

\begin{lemma}[Time continuity of the comparison fields]\label{lem:q-endpoints}
The field $q-a$ has a continuous $H^{-1}$ representative with initial
value $p(\rho_0)-a$, and $V$ is continuous in the uniform spatial norm
up to time zero. On every compact positive-time interval $I$, $W$ is
continuous in the uniform norm, while $U$ and $\widetilde U$ are
continuous in both the uniform and $L^2$ norms. The mixed momentum
\[
 M'=\varrho v-\varrho_{\rm w}\widetilde U
\]
has a distributionally continuous representative on $I$.
\end{lemma}

\begin{proof}
\medskip
\noindent\emph{Step 1: The pressure potential.}
The weighted pressure equation reads
\[
 q_t=-\dv(qv)-(\gamma-1)F_U-\kappa.
\]
The kinetic energy gives
$\|qv\|_2^2\le C\int\varrho|v|^2\,dx$.
Conditional Jensen's inequality, the bounded weighted marginals and
the reference density bound yield
\[
 \|F_U\|_2\le C\|\dv U\|_2,
 \qquad
 \|F_U\|_\infty\le C\|\dv U\|_\infty.
\]
Indeed, the square of the conditional factor defining $F_U$ is bounded
by its conditional second moment times the conditional weight, and
$\varrho\E[\theta\mid X]=\varrho_{\rm w}\le C$.
Together with $\|\kappa\|_2\le C\sqrt D$, these estimates imply
absolute continuity of $q-a$ in $H^{-1}$, with the initial value
specified by the weighted transport equation.

To control the homogeneous potential in $L^2$, decompose
\[
 \Rop F_U
 =\Rop(F_U-P\dv U)
  +\Rop((P-a)\dv U)+a\Qop U.
\]
With $\chi_2=\delta_2+\ell^{5/6}$, Lemma~\ref{lem:R3-pushforward}
and the $L^{6/5}$--$L^2$ potential estimate give
\[
\begin{aligned}
 \|\Rop(F_U-P\dv U)\|_2
 &\le C\|\dv U\|_\infty\chi_2,\\
 \|\Rop((P-a)\dv U)\|_2
 &\le C\|P-a\|_3\|\dv U\|_2,\\
 \|\Qop U\|_2&\le C\|U\|_2.
\end{aligned}
\]
The source term satisfies
\[
\begin{aligned}
 \|\Rop\kappa\|_2
 &\le C\|\kappa\|_1^{2/3}\|\kappa\|_2^{1/3}
 \le C H_c^{1/3}\sqrt D,\\
 \|\Rop\kappa\|_6&\le C\|\kappa\|_2.
\end{aligned}
\]
Consequently,
\[
 V_t\in L^1(0,T';L^2)\cap L^2(I;L^2).
\]
For the second assertion, the local bounds on $g$ and $h$ also give
$\|\dv U\|_\infty\in L^2(I)$.

These estimates identify $V$ as an absolutely continuous function with
values in the affine space $V(0)+L^2$. More precisely, applying $\Rop$
to the transport equation first gives this identity away from frequency
zero. The resulting primitive, including its initial value, belongs
on each slice to $L^6+L^2$, which contains no nonzero polynomial.
The identity therefore holds on all frequencies.
The uniform $L^2\cap L^\infty$ bound for $q-a$ passes to every time
slice by weak compactness. Hence, for each fixed $p>3$,
$\|\nabla V\|_p$ is uniformly bounded. Put $\alpha=1-3/p$.
Averaging $f=V(t)-V(s)$ on balls of radius $R$ gives
\[
 \|f\|_\infty
 \le CR^{-3/2}\|f\|_2+CR^\alpha\|\nabla f\|_p.
\]
First choose $R$ small and then let $|t-s|$ tend to zero.
This proves continuity in the uniform norm, including at time zero.

\medskip
\noindent\emph{Step 2: The velocity fields and momentum.}
Apply the same argument to $P$, for which $\kappa=0$ and
$F_U=P\dv U$. On $I$, the low-density estimate bounds $A$ in
$L^2(I;L^2)$ by the local bounds for $\sqrt r A$ and $\nabla A$.
Thus
\[
 U_t=A-U\cdot\nabla U\in L^2(I;L^2),
 \qquad W_t,\widetilde U_t\in L^2(I;L^2).
\]
The bounds for $\nabla W$, $\nabla U$ and $\nabla\widetilde U$ in
$L^\infty(I;L^6)$ give uniform spatial continuity by the preceding
averaging argument. Moreover,
$U\in L^\infty(I;L^2)$ and $\|c\|_2\le C\chi_2$, which identify
the asserted $L^2$ representatives of $U$ and $\widetilde U$.

The continuity equations for $\varrho$ and $\varrho_{\rm w}$, and
the total momentum equation, give distributionally continuous
representatives against compact spatial tests. Local weak compactness
and the uniform convergence of $\widetilde U$ identify the endpoint
values of $\varrho_{\rm w}\widetilde U$ and hence of $M'$.
Choose a countable dense family of compact smooth tests, and intersect
the corresponding full-measure sets with the times at which the
initial-time energy inequality, the marginal identities and the scalar
Lebesgue properties hold. Include the left Lebesgue times of the two
$L^2$ energy variables. This fixes the representatives and comparison
times independently of the interval and the mollification scales.
\end{proof}

\subsection{Mixed momentum}

We retain the full pressure
\[
 \Pi=p(\varrho)\one_{\{\varrho>K\}}
\]
on the high-density region. By Lemma~\ref{piG:tails}, the remaining
pressure difference $p(\varrho)-q-\Pi$ belongs to $L^2$ and can be
included in the stress. Multiplying the weighted continuity equation
by $\widetilde U$ and subtracting the product identity from total
momentum then gives an equation for
$M'=\varrho_{\rm c}v+\varrho_{\rm w}z$.

\begin{lemma}[Mixed momentum estimates]\label{lem:R2-prefix}
Put $\chi_3=\delta_3+\ell^{2/3}$. On $I=[\tau,t]$ the mixed momentum
satisfies
\begin{equation}\label{r3:eq:mixed-momentum}
\begin{gathered}
 M'=\varrho_{\rm c}v+\varrho_{\rm w}z,\\
 \partial_s M'+\dv(M'\otimes v)+\nabla\Pi
 =\dv S_m+B_m,
\end{gathered}
\end{equation}
where
\begin{equation}\label{r3:eq:mixed-bounds}
 \|S_m\|_{L^2(I\times\mathbb R^3)}
 +\|B_m\|_{L^1(I;L^2)}
 \le C\sqrt{Z(t)}.
\end{equation}
\end{lemma}

\begin{proof}
\medskip
\noindent\emph{Step 1: Comparison bounds.}
Write $w=Z(t)$. The transport and displacement estimates give, for
$s\in I$,
\[
 \ell(s)\le CsZ(s),\qquad
 \delta_j(s)^2\le s^{2-\beta}Z(s),\qquad
 \chi_2^2+\chi_3^2\le C_{T',C_*}sZ(s).
\]
The pressure mark vanishes on $\{\varrho>K\}$. The pressure-tail
estimate and the bound for the complementary mass therefore yield,
for every $1<\gamma_*\le\gamma$,
\[
 \int\bigl(\varrho_{\rm c}+\varrho_{\rm c}^{\gamma_*}+\Pi\bigr)
 \,dx\le CZ(s).
\]
Since $\|\widetilde U(s)\|_\infty^2
\le C(1+s^{\beta-3/2})$ and $\beta>1/2$,
\[
\begin{aligned}
 \int\varrho_{\rm c}|v|^2\,dx
 &\le2K_z+2\ell\|\widetilde U\|_\infty^2\le CZ(s),\\
 \int\varrho_{\rm c}|v|\,dx
 &\le C\sqrt{s}\,Z(s).
\end{aligned}
\]
The bounded weighted density, the low-density estimate and viscous
coercivity also give
\[
 \|\varrho_{\rm w}z\|_2\le C\sqrt{K_z},
 \qquad
 \|z\|_{L^2(I;H^1)}\le C_{T'}\sqrt w.
\]
Set $b_*=2\gamma_*/(\gamma_*-1)$ and let $b_*'$ be its conjugate
exponent. Weighted Cauchy--Schwarz and H\"older's inequality imply
\[
 \|\varrho_{\rm c}v\|_{b_*'}
 \le\|\sqrt{\varrho_{\rm c}}v\|_2
       \|\sqrt{\varrho_{\rm c}}\|_{2\gamma_*}
 \le CZ(s)^{1-1/b_*}
 \le Cw^{1-1/b_*}.
\]
Thus the complementary momentum belongs to
$L^\infty(I;L^1\cap L^{b_*'})$, while the weighted part belongs to
$L^\infty(I;L^2)$. The flux is in $L^1(I\times\mathbb R^3)$:
its complementary part is controlled by the kinetic estimate above,
and its weighted part satisfies
\[
 \int\varrho_{\rm w}|z||v|\,dx
 \le\left(\int\varrho_{\rm w}|z|^2\,dx\right)^{1/2}
      \left(\int\varrho_{\rm w}|v|^2\,dx\right)^{1/2}.
\]

\medskip
\noindent\emph{Step 2: The mixed momentum equation.}
Test the weighted continuity equation with a compact test multiplied
by a spatial mollification of $\widetilde U$, and then mollify in
time. Remove the time mollification first. The bounds
\[
 \widetilde U_t\in L^2(I;L^2),\qquad
 \nabla\widetilde U\in L^2(I;L^3),\qquad
 \varrho_{\rm w}v\in L^2(I;L^6),\qquad k\in L^2,
\]
together with the boundedness of $\varrho_{\rm w}$, justify removal
of the spatial mollification. The resulting product identity is
\[
 \partial_s(\varrho_{\rm w}\widetilde U)
 +\dv(\varrho_{\rm w}\widetilde U\otimes v)
 =\varrho_{\rm w}D_v\widetilde U-k\widetilde U.
\]
Subtract this identity from the total momentum equation and use
$\LL\widetilde U=rA+\nabla q$. With
$F=(r-\varrho_{\rm w})A$, we obtain
\[
\begin{aligned}
 S_m&=T(z)-(p(\varrho)-q-\Pi)I_3+\Rop F,\\
 B_m&=-\varrho_{\rm w}(D_v\widetilde U-A)+k\widetilde U.
\end{aligned}
\]
Here $T(z)=\mu\nabla z+(\nu-\mu)(\dv z)I_3$, and $\Rop F$
is defined componentwise, so that $\dv\Rop F=F$.
Lemma~\ref{prop:frac-inertia} and homogeneous duality give
\[
 \|\Rop F\|_2^2
 \le C\bigl(\delta_3^2h^2+\ell gh\bigr).
\]
Consequently, its time integral is bounded by
$Cw\int_0^{T'}(s^{2-\beta}h^2+sgh)\,ds$.
The pressure stress has $L^2$ norm at most $C\sqrt{H_c}$.

\medskip
\noindent\emph{Step 3: The material derivative of the comparison velocity.}
Put $f=q-P$ and $g_f=\Rop f=\nu c$. Subtracting the two pressure
transport equations yields
\[
\begin{aligned}
 \nu D_vc
 &=N+z\cdot\nabla g_f-\Qop(qz)-\Rop\kappa,\\
 N&=\widetilde U\cdot\nabla g_f-\Qop(f\widetilde U)-\Qop(Pc)\\
  &\quad-(\gamma-1)\Rop(F_U-P\dv U).
\end{aligned}
\]
The first two terms of $N$ can be written as
\[
 \Qop\bigl[(g_f\cdot\nabla)\widetilde U
             -g_f\dv\widetilde U\bigr]
 -(I-\Qop)\bigl[(\nabla\widetilde U)^{\mathsf T}g_f\bigr].
\]
Indeed, $\dv g_f=f$ and
\[
 \widetilde U\cdot\nabla g_f
 =\nabla(\widetilde U\cdot g_f)
   -(\nabla\widetilde U)^{\mathsf T}g_f.
\]
Taking the divergence identifies the gradient projection, while
applying $I-\Qop$ identifies the complementary projection.
Smooth approximation in spaces of finite exponent extends the
identity to the fields considered here.

In these products use $\nabla W\in L^\infty$ with
$\|g_f\|_2\le C\chi_2$, and $\nabla V\in L^6$ with
$\|g_f\|_3\le C\chi_3$. Split $Pc=ac+(P-a)c$; the first term
belongs to $L^2$, and the second is controlled by the product
of its $L^6$ and $L^3$ factors. The remaining potential is bounded
by $C\|\dv U\|_\infty\chi_2$, using
Lemma~\ref{lem:R3-pushforward}. It follows that
\[
 \|N\|_2\le CL_0(\chi_2+\chi_3).
\]
Expanding the material derivative gives
\begin{equation}\label{r3:eq:comparison-acceleration}
\begin{aligned}
 D_v\widetilde U-A
 ={}&z\cdot\nabla W+c\cdot\nabla U\\
 &+\frac1\nu\bigl(
       N+z\cdot\nabla\Rop(q-a)-\Qop(qz)-\Rop\kappa
       \bigr).
\end{aligned}
\end{equation}
The two terms involving $q$ satisfy
\[
 \|z\cdot\nabla\Rop(q-a)-\Qop(qz)\|_2
 \le C\bigl(\|z\|_6+\sqrt{K_z}\bigr),
\]
because $q^2\le C\varrho$. This estimate retains the contribution
of the constant pressure in $\Qop(qz)$.
The splitting $\nabla U=\nabla W+\nabla V_r$ gives
\[
 \|c\cdot\nabla U\|_2\le CL_0(\chi_2+\chi_3).
\]
For $z\cdot\nabla W$ retain the mass weight and use
$\|\varrho_{\rm w}z\|_2\le C\sqrt{K_z}$.
The uniform bound for $H_c$ absorbs its factor in the estimate of
$\Rop\kappa$. Altogether,
\[
 \|\varrho_{\rm w}(D_v\widetilde U-A)\|_2
 \le C\bigl((1+L_0)\sqrt{K_z}
              +L_0(\chi_2+\chi_3)+\sqrt D\bigr).
\]

\medskip
\noindent\emph{Step 4: Stress and source estimates.}
Integrate the preceding inequality, using $K_z\le Cw$,
$\chi_2^2+\chi_3^2\le Csw$, $\int_I D\le w$ and
$L_0\in L^1(0,T')$. The remaining source satisfies
\[
 \|k\widetilde U\|_{L^1(I;L^2)}
 \le C\|\widetilde U\|_{L^2(I;L^\infty)}\sqrt w.
\]
Together with the pressure and inertial stress estimates in Step~2,
this proves~\eqref{r3:eq:mixed-bounds}. The construction has used only
the weighted continuity equation and the actual total momentum
equation; no separate momentum equation for either mass component
has been assumed.
\end{proof}
\subsection{Weak testing}

The mixed momentum equation is the equation that permits testing the
transported pressure potential. Its weighted and complementary parts
will be separated only after that equation has been tested. We first
record the closed-interval testing principle, including the endpoint
convention needed for the truncation argument.

\begin{lemma}[Weak tests on closed intervals]\label{r3:closed-test}
Let $I=[\tau,t]$. Suppose that $m$ belongs locally to
$L^\infty(I;L^1)$, is continuous from $I$ into distributions, and
has locally integrable representatives of its distributional traces
at $\tau$ and $t$. Assume that
\[
 \partial_s m+\dv F+\nabla\Pi=\dv S+B
\]
in the open time strip, where $F,\Pi,S,B$ are locally integrable
up to both endpoints. Let $\phi$ be continuous on
$I\times\mathbb R^3$, with support contained in $I\times K$ for
a fixed compact spatial set $K$. Suppose that its weak derivatives
satisfy
\[
 \|\nabla\phi\|_\infty<\infty,
 \qquad
 |\partial_s\phi(s,x)|\le a_\phi(s),
 \qquad a_\phi\in L^1(I).
\]
Then
\begin{equation}\label{r3:eq:closed-test}
\begin{aligned}
 \int_I\!\int(m\cdot\partial_s\phi+F:\nabla\phi)\,dx\,ds
 ={}&\left[\int m\cdot\phi\,dx\right]_\tau^t\\
 &-\int_I\!\int\Pi\dv\phi\,dx\,ds\\
 &+\int_I\!\int S:\nabla\phi\,dx\,ds
   -\int_I\!\int B\cdot\phi\,dx\,ds.
\end{aligned}
\end{equation}
For the scalar equation $\partial_s m+\dv F=k$, the corresponding
identity has the source contribution $-\int_I\!\int k\phi\,dx\,ds$.
\end{lemma}

\begin{proof}
Pairing the equation with a fixed smooth compact spatial test gives
an absolutely continuous scalar function of time. Its endpoint
values agree with the prescribed distributional traces. Time cutoffs
therefore give~\eqref{r3:eq:closed-test} for smooth fields without
requiring those fields to vanish at the endpoints.

For the stated $\phi$, first mollify in space. Extend the resulting
field constantly beyond each time endpoint and then mollify in time.
At a fixed spatial scale, the time mollifications converge in
$W^{1,1}(I;C^k)$ for every fixed $k$ on the enlarged compact support;
their spatial derivatives converge uniformly. The local
$L^\infty(I;L^1)$ bound for $m$ and the local integrability of the
other coefficients thus remove the time mollification. Next remove
the spatial mollification. The fields converge uniformly, their
spatial derivatives converge almost everywhere with a common bound,
and their time derivatives converge almost everywhere with the
majorant $a_\phi(s)$. Dominated convergence applies to each interior
pairing. Uniform convergence on the fixed compact support also
passes the endpoint products to the limit. The scalar identity has
the same proof.
\end{proof}

The next lemma gives the joint estimate for the time and convective
derivatives. We state its inputs explicitly: in particular, the
mixed momentum equation, the complementary pressure bound and the
endpoint momentum bounds are part of the statement. They have
already been obtained in Lemmas~\ref{lem:q-endpoints}
and~\ref{lem:R2-prefix}. The truncation is related to the method
of~\cite[Section~3]{DieningRuzickaWolf2010}; the time variable used
here is chosen to handle the three different components of the
pressure-potential derivative.

\begin{lemma}[Joint material derivative estimate]\label{prop:R2-joint-abstract}
Fix $T_0,C_0,C_*>0$ and $b_*>2$, and let $b_*'$ be the conjugate
exponent of $b_*$. Let $I=[\tau,t]\subset(0,T_0]$, and let $Z$ be
nonnegative and nondecreasing, with $Z\le C_*$. Put $w=Z(t)$.
Assume the following bounds, all with the same fixed constant $C_0$.

\begin{enumerate}
\item The densities $\varrho_{\rm c},\varrho_{\rm w}$ are
nonnegative, $0\le\varrho_{\rm w}\le C_0$, and
$v=\widetilde U+z$. There are nonnegative functions $K_z,D$ such
that, for almost every $s\in I$,
\[
\begin{gathered}
 \int\varrho_{\rm w}|z|^2\,dx\le K_z(s)\le C_0Z(s),
 \qquad \|z(s)\|_6^2\le C_0D(s),
 \qquad \int_I D(s)\,ds\le w,\\
 \int\varrho_{\rm c}(|v|+|v|^2)\,dx\le C_0Z(s),
 \qquad
 \|\varrho_{\rm c}v(s)\|_{b_*'}
       \le C_0Z(s)^{1-1/b_*}.
\end{gathered}
\]
The bound for $\varrho_{\rm w}$, the weighted kinetic bound and
the complementary momentum bounds also hold for the representatives
chosen at $\tau$ and $t$.

\item The mixed momentum
$M'=\varrho_{\rm c}v+\varrho_{\rm w}z$ is continuous into
distributions, its endpoint traces are the stated representatives,
and $M'\otimes v\in L^1(I\times\mathbb R^3)$. It solves
\[
 \partial_sM'+\dv(M'\otimes v)+\nabla\Pi
 =\dv S_m+B_m,
\]
where
\[
\begin{gathered}
 \|\Pi(s)\|_1\le C_0Z(s),\\
 \|S_m\|_{L^2(I\times\mathbb R^3)}
 +\|B_m\|_{L^1(I;L^2)}\le C_0\sqrt w.
\end{gathered}
\]
There is a measurable $b_0\ge1$ satisfying
\[
 \int_I\bigl(b_0+\|\widetilde U\|_\infty^2\bigr)\,ds\le C_0.
\]

\item For each $j$, the field $V_j$ is continuous and bounded on
the closed strip, has a bounded spatial Lipschitz constant, and
has a weak time derivative with
$|\partial_sV_j(s,x)|\le a_j(s)$ for some $a_j\in L^1(I)$.
These last two bounds may depend on $j$. Uniformly in $j$,
\[
 \|V_j\|_{L^\infty(I;L^6\cap L^\infty)}
       +\|\dv V_j\|_{L^\infty(I\times\mathbb R^3)}\le C_0.
\]
Moreover, $\partial_sV_j=F_{1,j}+F_{2,j}+F_{3,j}$, with
\[
\begin{aligned}
 \|\nabla V_j(s)\|_p+\|F_{1,j}(s)/b_0(s)\|_p
       &\le C_0p, &&p\ge6,\\
 \|F_{2,j}(s)\|_2^2&\le C_0K_z(s),&
 \|F_{3,j}(s)\|_6&\le C_0\sqrt{D(s)}.
\end{aligned}
\]
The bounds for $V_j$ and $\nabla V_j$ also hold at both endpoints.
\end{enumerate}

Set $\Psi(y)=y\log(e+1/y)$ for $y>0$ and $\Psi(0)=0$.
For every $\varepsilon>0$,
\begin{equation}\label{r3:eq:joint-estimate}
\begin{aligned}
 &\left|\int_I\!\int\varrho_{\rm c}v\cdot D_vV_j\,dx\,ds\right|\\
 &\qquad\le\varepsilon w
   +C_\varepsilon\int_I
       \bigl(1+b_0+\|\widetilde U\|_\infty^2\bigr)
       \Psi(Z(s))\,ds.
\end{aligned}
\end{equation}
The constant $C_\varepsilon$ depends only on
$\varepsilon,T_0,C_0,C_*,b_*$. In particular, it is independent
of $j,\tau,t$ and of the two $j$-dependent derivative bounds.
\end{lemma}

\begin{proof}
If $w=0$, the complementary momentum is zero and the conclusion is
immediate. Suppose $w>0$ and suppress $j$ on the three derivative
components. All constants denoted by $C$ below depend only on the
fixed parameters of the lemma.

\medskip
\noindent\emph{Step 1: Change of time variable and extension.}
Define
\[
\begin{gathered}
 A_*(s)=1+b_0(s)+w^{-1/4}\sqrt{D(s)},
 \qquad \xi(s)=\int_\tau^s A_*(u)\,du,\\
 J_0=\int_I Z(s)\,ds,
 \qquad
 J_b=\int_I\bigl(1+b_0+\|\widetilde U\|_\infty^2\bigr)Z(s)\,ds.
\end{gathered}
\]
Writing $\ell_\xi=\xi(t)$, we have
\[
 \ell_\xi\le T_0+C_0+\sqrt{T_0}\,w^{1/4}\le C.
\]
The map $\xi$ is strictly increasing and absolutely continuous,
and its inverse is Lipschitz. Consequently,
\[
 d\xi=A_*\,ds,\qquad ds\le d\xi,
 \qquad \partial_\xi V_j=\frac{\partial_sV_j}{A_*}.
\]
The spatial gradient and $F_1/A_*$ satisfy bounds $Cp$ in spatial
$L^p$, for every $p\ge6$. The remaining components satisfy
\[
\begin{aligned}
 \int_0^{\ell_\xi}\|F_2/A_*\|_2^2\,d\xi
     &=\int_I\frac{\|F_2\|_2^2}{A_*}\,ds\le CJ_0,\\
 \|F_3/A_*\|_6&\le Cw^{1/4},\\
 \int_0^{\ell_\xi}\|F_3/A_*\|_6^6\,d\xi&\le Cw^{3/2}.
\end{aligned}
\]

Extend $V_j$ by its endpoint values to the adjacent $\xi$-intervals
of length one, and cut it smoothly to zero over one further unit
at each end. Denote the resulting continuous field on
$\mathbb R_\xi\times\mathbb R_x^3$ by $\widehat V_j$. The endpoint
$L^6\cap L^\infty$ bounds control the added time derivatives,
and the endpoint gradient bounds control the spatial derivatives
on the extension strips. Thus, on the whole four-dimensional space,
\[
 \nabla_{\xi,x}\widehat V_j=G_{\rm e}+G_2+G_6,
\]
where, for every $p\ge6$,
\[
 \|G_{\rm e}\|_p\le Cp,
 \qquad \|G_2\|_2^2\le CJ_0,
 \qquad \|G_6\|_6^6\le Cw^{3/2}.
\]
Here $G_2,G_6$ are extended by zero, and all added derivatives
are included in $G_{\rm e}$. The uniform bound for $\ell_\xi$
is what makes these full-space constants independent of the
original endpoints.

\medskip
\noindent\emph{Step 2: The exceptional set.}
Chebyshev's inequality with $p$ proportional to a sufficiently
large level $L$ gives exponential tails for $G_{\rm e}$.
Integration of those tails also bounds its first and second moments
above level $L$ by $Ce^{-cL}$, with a possibly smaller $c>0$.
Let $\mathcal M$ be the Hardy--Littlewood maximal operator on
$\mathbb R^4$ and set
\[
 E_L=\{\mathcal M(|\nabla_{\xi,x}\widehat V_j|)>L\}.
\]
Split $G_{\rm e}$ at a fixed small multiple of $L$. Its bounded
part cannot contribute to this level set; the maximal weak
$(1,1)$ estimate controls its remaining part by the exponential
tail. Jensen's inequality followed by the same maximal estimate
applies to $|G_2|^2$ and $|G_6|^6$. Therefore
\[
 |E_L|\le C\bigl(e^{-cL}+L^{-2}J_0+L^{-6}w^{3/2}\bigr).
\]
For the gradient square integral on $E_L$, split $G_{\rm e}$
and $G_6$ at level $L$. Their bounded parts contribute
$CL^2|E_L|$, their remaining parts contribute
$Ce^{-c'L}$ and $CL^{-4}w^{3/2}$, respectively, and the entire
$G_2$ contribution is at most $CJ_0$. It follows that
\[
 \int_{E_L}|\nabla_{\xi,x}\widehat V_j|^2\,dx\,d\xi
       +L^2|E_L|
 \le C\bigl(e^{-c'L}+J_0+L^{-4}w^{3/2}\bigr).
\]
For $0<\sigma<1$, choose
\[
 L=L_\sigma+C_1\log(e+1/w),\qquad H_*=J_0+\sigma w.
\]
First fix $C_1$ so that $c'C_1>1$. Then choose $L_\sigma\ge1$
large enough, in terms of $\sigma$ and the fixed parameters,
that both $e^{-c'L}$ and $L^{-4}w^{3/2}$ are at most
$\sigma w$ for all $0<w\le C_*$. We obtain
\begin{equation}\label{r3:eq:exceptional-set}
 \int_{E_L}|\nabla_{\xi,x}\widehat V_j|^2\,dx\,d\xi
       +L^2|E_L|\le CH_*.
\end{equation}
The constant $C$ in this bound is independent of $\sigma$ and $L$.

\medskip
\noindent\emph{Step 3: Truncation and the endpoint values of the remainder.}
At good Lebesgue points outside $E_L$, the two-point Sobolev
estimate, obtained by telescoping ball averages, gives
\[
 |\widehat V_j(P)-\widehat V_j(Q)|\le CL|P-Q|.
\]
Use the McShane extension formula~\cite{McShane1934} componentwise,
taking the infimum over these good points:
\[
 V_{g,\alpha}(P)=\inf_Q
       \bigl(\widehat V_{j,\alpha}(Q)+CL|P-Q|\bigr).
\]
Clip each component to a fixed interval containing the range of
$\widehat V_j$. The resulting $V_g$ remains globally Lipschitz
with constant $CL$, is uniformly bounded, and agrees with
$\widehat V_j$ almost everywhere outside $E_L$.

Put $V_b=\widehat V_j-V_g$. This bounded field is zero almost
everywhere off $E_L$. Locality of weak derivatives and
\eqref{r3:eq:exceptional-set} give
\[
\begin{aligned}
 \|V_b\|_{L^2(\mathbb R^4)}^2
       &\le C|E_L|\le CH_*L^{-2},\\
 \|\nabla_{\xi,x}V_b\|_{L^2(\mathbb R^4)}^2&\le CH_*.
\end{aligned}
\]
In particular,
$V_b\in H^1(\mathbb R_\xi;L^2(\mathbb R^3))$.
The Hilbert-space one-dimensional Sobolev estimate yields
\[
 \sup_{\xi\in\mathbb R}\|V_b(\xi)\|_2^2
 \le C\bigl(\|V_b\|_{L^2(\mathbb R^4)}^2
            +\|\partial_\xi V_b\|_{L^2(\mathbb R^4)}^2\bigr)
 \le CH_*.
\]
Its strong $L^2$-continuous representative agrees, at every time,
with the locally continuous field $\widehat V_j-V_g$: the two
agree almost everywhere in time, and both are continuous into
$L^2$ on every compact spatial set. On the original strip,
$\dv V_j$ is bounded and $\nabla V_g$ is bounded by $CL$.
Consequently,
\begin{equation}\label{r3:eq:bad-field}
\begin{gathered}
 \sup_{0\le\xi\le\ell_\xi}\|V_b(\xi)\|_2^2
 +\int_{\mathbb R^4}|\nabla_{\xi,x}V_b|^2\,dx\,d\xi
       \le CH_*,\\
 \|V_b\|_\infty\le C,
 \qquad
 \|\dv V_b\|_{L^\infty((0,\ell_\xi)\times\mathbb R^3)}
       \le C(1+L).
\end{gathered}
\end{equation}
These are actual endpoint bounds at $\xi=0,\ell_\xi$; they do
not require $V_j$ itself to belong to $L^2(\mathbb R^3)$.

\medskip
\noindent\emph{Step 4: The Lipschitz part.}
Return to the original time variable, retaining the notation
$V_g,V_b$ for composition with $\xi(s)$. Since
$|\partial_sV_g|\le CLA_*$ and $|\nabla V_g|\le CL$,
\[
\begin{aligned}
 \left|\int_I\!\int\varrho_{\rm c}v\cdot D_vV_g\,dx\,ds\right|
 &\le CLJ_b+CLw^{-1/4}\int_I Z\sqrt D\,ds\\
 &\le CLJ_b+CLw^{3/4}\sqrt{J_0}\\
 &\le CLJ_b+\eta w+C_\eta L^2w^{1/2}J_0.
\end{aligned}
\]
Here $\eta>0$ is arbitrary, and we used
$\int_I Z^2\le wJ_0$ and $\int_I D\le w$.
For each fixed $\sigma$, the factor $L^2w^{1/2}$ is bounded
uniformly on $0<w\le C_*$. Thus this part is at most
$\eta w+C_{\eta,\sigma}(1+L)J_b$.

\medskip
\noindent\emph{Step 5: Testing the mixed momentum equation.}
Let $\zeta_R(x)=\zeta(x/R)$, where $\zeta$ is smooth, equals one
on $B_1$, and vanishes outside $B_2$.
For fixed $j$, the field $\zeta_RV_b$ is an admissible test in
Lemma~\ref{r3:closed-test}: its spatial Lipschitz constant is finite,
and its time derivative is bounded by an integrable function
depending on $j$, since
\[
 |\partial_sV_b|\le a_j(s)+CLA_*(s).
\]
There is also the different, uniform bound
\[
 \int_I\|\partial_sV_b\|_2\,ds
 =\int_0^{\ell_\xi}\|\partial_\xi V_b\|_2\,d\xi
 \le C\sqrt{H_*}.
\]
The weighted momentum pairs with this $L^2$ bound, whereas the
complementary momentum pairs with the fixed-$j$ spatial
$L^\infty$ bound for the time derivative. Thus the time pairing
is integrable before any cutoff is removed.

The flux and pressure cutoff-gradient terms have absolute value
at most
\[
 \frac C R\|V_b\|_\infty
 \bigl(\|M'\otimes v\|_{L^1(I\times\mathbb R^3)}
            +\|\Pi\|_{L^1(I\times\mathbb R^3)}\bigr).
\]
The stress cutoff error is at most
\[
 \frac C R\|S_m\|_{L^2(I\times\mathbb R^3)}
              \|V_b\|_{L^2(I\times\mathbb R^3)}.
\]
All these errors tend to zero. The source pairs with
$V_b\in L^\infty(I;L^2)$, and the remaining interior products
have integrable majorants. At either endpoint, the weighted
momentum pairs in $L^2$, while the complementary momentum pairs
in $L^{b_*'}$--$L^{b_*}$. Letting $R\to\infty$ therefore gives
\[
\begin{aligned}
 \int_I\!\int M'\cdot D_vV_b\,dx\,ds
 ={}&\left[\int M'\cdot V_b\,dx\right]_\tau^t\\
 &-\int_I\!\int\Pi\dv V_b\,dx\,ds\\
 &+\int_I\!\int S_m:\nabla V_b\,dx\,ds
   -\int_I\!\int B_m\cdot V_b\,dx\,ds.
\end{aligned}
\]
Because $ds\le d\xi$, the stress and source terms, and the
weighted endpoint terms, are bounded by $C\sqrt{wH_*}$.
The pressure contribution is at most $C(1+L)J_0$.
For the complementary endpoint terms,
\[
 \|V_b\|_{b_*}
 \le\|V_b\|_\infty^{1-2/b_*}\|V_b\|_2^{2/b_*}
 \le CH_*^{1/b_*}.
\]
Their combined absolute value is therefore at most
$Cw^{1-1/b_*}H_*^{1/b_*}$.

\medskip
\noindent\emph{Step 6: Subtracting the weighted momentum.}
The preceding identity controls the full mixed momentum. To
recover its complementary part, estimate the weighted pairing
with $V_b$. For its time derivative, Cauchy--Schwarz in $\xi$
and the bound $\|\varrho_{\rm w}z\|_2^2\le CK_z$ give
\[
\begin{aligned}
 \left|\int_I\!\int\varrho_{\rm w}z\cdot\partial_sV_b\,dx\,ds\right|
 &\le C\sqrt{H_*}\left(\int_I K_zA_*\,ds\right)^{1/2}\\
 &\le C\sqrt{H_*}
          \bigl(J_b+w^{3/4}\sqrt{J_0}\bigr)^{1/2}.
\end{aligned}
\]
Indeed, the last term in $\int K_zA_*$ is bounded by
$Cw^{-1/4}(\int Z^2)^{1/2}(\int D)^{1/2}$.
The convective pairing containing $\widetilde U$ is bounded by
$C\sqrt{H_*J_b}$. In the remaining term, write
$\nabla V_b=\nabla V_j-\nabla V_g$. Its Lipschitz contribution
is at most $CLJ_0$. For the other contribution, H\"older's
inequality and the $p=6$ gradient bound yield
\[
\begin{aligned}
 \int\varrho_{\rm w}|z|^2|\nabla V_j|\,dx
 &\le CK_z^{3/4}\|z\|_6^{1/2}\|\nabla V_j\|_6\\
 &\le\alpha D+C_\alpha K_z.
\end{aligned}
\]
The first step uses the factors
$\varrho_{\rm w}^{3/4}|z|^{3/2}\in L^{4/3}$,
$|z|^{1/2}\in L^{12}$ and $\nabla V_j\in L^6$,
with the bounded remaining density factor. The second uses
$\|z\|_6^2\le C_0D$ and Young's inequality.
After time integration, this contribution is at most
$\alpha w+C_\alpha J_0$.

\medskip
\noindent\emph{Step 7: Absorbing the terminal error.}
All estimates involving $H_*$ have constants fixed before
$\sigma$ and $L_\sigma$ are chosen. For every $\eta>0$,
\[
\begin{aligned}
 \sqrt{wH_*}
     &\le(\eta+\sqrt\sigma)w+C_\eta J_0,\\
 w^{1-1/b_*}H_*^{1/b_*}
     &\le(\eta+\sigma^{1/b_*})w+C_\eta J_0,\\
 \sqrt{H_*}\bigl(J_b+w^{3/4}\sqrt{J_0}\bigr)^{1/2}
     &\le C(\eta+\sqrt\sigma)w+C_\eta J_b.
\end{aligned}
\]
For the last estimate, use
$w^{3/4}\sqrt{J_0}\le C_{C_*}(w+J_0)$, expand the product
with $H_*=J_0+\sigma w$, and apply Young's inequality to
$\sqrt{wJ_0}$ and $\sqrt{wJ_b}$; also $J_0\le J_b$.
The term $\sqrt{H_*J_b}$ is covered by the same bound.
Combining Steps~4--6 and taking $\alpha=\eta$ gives
\[
\begin{aligned}
 &\left|\int_I\!\int\varrho_{\rm c}v\cdot D_vV_j\,dx\,ds\right|\\
 &\qquad\le
 C\bigl(\eta+\sqrt\sigma+\sigma^{1/b_*}\bigr)w
       +C_{\eta,\sigma}(1+L)J_b.
\end{aligned}
\]
First choose $\eta$, then $\sigma$, so that the terminal
coefficient is at most $\varepsilon$; then fix $L_\sigma$
as in Step~2. Finally, monotonicity gives $Z(s)\le w$, and hence
\[
 (1+L)Z(s)\le C_\sigma Z(s)\log(e+1/Z(s))
             =C_\sigma\Psi(Z(s)),
\]
with both sides interpreted as zero when $Z(s)=0$.
This proves~\eqref{r3:eq:joint-estimate} with the claimed uniformity.
\end{proof}

The logarithmic truncation level produces the Osgood modulus.
The full-space $H^1$ estimate for the remainder supplies the endpoint
control that makes the terminal error absorbable. The estimate is
for the material-derivative pairing as a whole; the argument does
not require separate uniform estimates for its time and convective
parts. We now verify all inputs for the transported pressure
potential used in the comparison.

\begin{lemma}[The transported pressure potential]\label{piJ:joint}
Lemma~\ref{prop:R2-joint-abstract} applies to the spatial
mollifications $V_j$ of $\nu^{-1}\Rop(q-a)$ by nonnegative smooth
kernels of unit integral. Its constants are uniform in the
mollification scale and in the admissible comparison endpoints.
\end{lemma}

\begin{proof}
\medskip
\noindent\emph{Step 1: The momentum and coefficient hypotheses.}
Choose any $1<\gamma_*\le\gamma$ and set
$b_*=2\gamma_*/(\gamma_*-1)>2$. The comparison bounds in
Lemma~\ref{lem:R2-prefix} give the weighted kinetic and
complementary momentum bounds, including the $L^{b_*'}$ estimate,
and the pressure estimate $\|\Pi(s)\|_1\le CZ(s)$.
Viscous coercivity and the homogeneous Sobolev inequality give
$\|z(s)\|_6^2\le CD(s)$, and the definition of $Z$ gives
$\int_I D\le Z(t)$. The same lemma proves integrability of the
mixed flux and the required stress and source bounds.
Lemma~\ref{lem:q-endpoints} fixes the distributional momentum
traces and the common endpoint representatives. Thus the equation
and endpoint assumptions in the abstract lemma are consequences
of the preceding construction.

Take
\[
 b_0=1+\|\widetilde U\|_\infty+\|\widetilde U\|_2
       +\|\dv U\|_\infty+\|\nabla U\|_2.
\]
The reference estimates, $\|c\|_2\le C\chi_2$, and the absolute
displacement estimates imply
\[
 \int_0^{T'}\bigl(b_0+\|\widetilde U\|_\infty^2\bigr)\,ds<\infty.
\]
This supplies a fixed bound for every $I\subset(0,T']$.

\medskip
\noindent\emph{Step 2: Uniform potential and derivative bounds.}
Writing $[\,\cdot\,]_j$ for spatial mollification, the pressure
transport equation gives
\[
\begin{aligned}
 \nu\partial_sV_j
 ={}&-\bigl[\Qop(q\widetilde U)
                  +(\gamma-1)\Rop F_U\bigr]_j\\
    &-\bigl[\Qop(qz)\bigr]_j-\bigl[\Rop\kappa\bigr]_j.
\end{aligned}
\]
These three terms define $\nu F_{1,j}$, $\nu F_{2,j}$ and
$\nu F_{3,j}$, respectively. The weak $(1,1)$ estimate,
interpolation and duality give
\[
 \|\Qop\|_{L^p\to L^p}\le Cp,\qquad p\ge2;
\]
see~\cite[Chapters~II--III]{Stein1970}. Since $q$ is bounded,
interpolation between $L^2$ and $L^\infty$ gives
$\|q\widetilde U\|_p\le Cb_0$ for all $p\ge2$.
For the remaining potential, splitting the Newton kernel at
radius one and applying the homogeneous Sobolev inequality yield
\[
 \|\Rop F_U\|_\infty
       \le C\bigl(\|F_U\|_\infty+\|F_U\|_2\bigr),
 \qquad \|\Rop F_U\|_6\le C\|F_U\|_2.
\]
The bounds $\|F_U\|_\infty\le C\|\dv U\|_\infty$ and
$\|F_U\|_2\le C\|\nabla U\|_2$ therefore give
$\|F_{1,j}/b_0\|_p\le Cp$ for every $p\ge6$.

The same potential estimates applied to $q-a\in L^2\cap L^\infty$
give the uniform $L^6\cap L^\infty$ bound for $V_j$.
The order-zero multiplier $\nabla\Rop$ gives
$\|\nabla V_j\|_p\le Cp$, while
$\nu\dv V_j=(q-a)_j$ is uniformly bounded.
These estimates hold at the prescribed endpoints because
Lemma~\ref{lem:q-endpoints} supplies the $L^2\cap L^\infty$
bounds for $q-a$ there. Nonnegative unit-mass convolution
preserves every bound used here.

Finally, $q^2\le C\varrho$ and the killing-source estimate give
\[
 \|F_{2,j}\|_2^2
       \le C\|qz\|_2^2\le CK_z,
 \qquad
 \|F_{3,j}\|_6\le C\|\Rop\kappa\|_6\le C\sqrt D.
\]
For each fixed $j$, convolution gives a finite spatial Lipschitz
constant. Moreover, Lemma~\ref{lem:q-endpoints} gives
$V_t\in L^1(I;L^2)$ and the continuous representative of $V$.
If $J_j$ denotes the mollifying kernel, then
\[
 \|\partial_sV_j(s)\|_\infty
       \le\|J_j\|_2\|V_t(s)\|_2\in L^1(I).
\]
This verifies the fixed-$j$ testing regularity as well as all
uniform quantitative hypotheses. The abstract lemma applies
without any additional assumption on the competing weak solution.
\end{proof}

\begin{lemma}[The regular velocity component]\label{lem:R2-Wterminal}
Assume, in addition to the reference estimates already used, that
\[
 A\in L^2_{\rm loc}((0,T);W^{1,6}),
 \qquad \sqrt{s}\,\|A(s)\|_\infty\in L^1(0,T').
\]
Then
\[
 \int_I\!\int\varrho_{\rm c}v\cdot D_vW_j\,dx\,ds
 \longrightarrow
 \int_I\!\int\varrho_{\rm c}v\cdot D_vW\,dx\,ds,
\]
and the absolute value of the limit is bounded by
$C\int_I k_W(s)Z(s)\,ds$, where $k_W\in L^1(0,T')$.
Moreover, for every fixed $C_0$ and every $\varepsilon>0$,
\begin{equation}\label{r3:eq:terminal-kinetic}
\begin{aligned}
 C_0(1+t^{\beta-3/2})\ell(t)
 \le{}&\varepsilon\Delta(t)\\
 &+C_\varepsilon\left(
        \Delta(\tau)+\int_\tau^tZ(s)\,ds\right).
\end{aligned}
\end{equation}
\end{lemma}

\begin{proof}
\medskip
\noindent\emph{Step 1: Pairing with the regular velocity.}
Set $p'=P-a$. Its equation is
\[
 \partial_s p'=-\dv(p'U)-a\dv U-(\gamma-1)P\dv U.
\]
It follows, componentwise, that
\[
\begin{aligned}
 \nu D_UW_\alpha
 ={}&\nu A_\alpha-
       \sum_k[U_k,\partial_k\Rop_\alpha]p'\\
    &+\gamma a(\Qop U)_\alpha
       +(\gamma-1)\Rop_\alpha(p'\dv U).
\end{aligned}
\]
For $|x-y|<1/2$, the commutator kernel is bounded by
\[
 C|x-y|^{-3}|U(x)-U(y)|\|p'\|_\infty.
\]
The logarithmic modulus of $U$ makes this kernel integrable and
bounds its integral by $CL_0$. At larger distances the kernel
belongs to $L^2$, so Cauchy--Schwarz gives a bound
$C\|U\|_\infty\|p'\|_2$. Splitting the kernel of the last potential
gives the bound $C(\|\dv U\|_2+\|\dv U\|_\infty)$.
Also, $\Qop U=\Qop W+V_r$, and homogeneous interpolation yields
\[
 \|\Qop W\|_\infty^2
 \le C\|\nabla W\|_2\|\nabla^2W\|_2.
\]
Thus $\|\Qop U(s)\|_\infty^2\le C(1+s^{\beta-3/2})$ near zero,
by the same estimates as for $U$. Consequently,
\[
\begin{aligned}
 \|D_UW\|_\infty
 \le{}&\|A\|_\infty\\
 &+C\bigl(L_0+\|U\|_\infty
                +\|\Qop U\|_\infty+\|\nabla U\|_2\bigr).
\end{aligned}
\]
On $I$, the identity $W_s=D_UW-U\cdot\nabla W$ and
Lemma~\ref{lem:q-endpoints} give
\[
 W_s\in L^2(I;L^2\cap L^\infty).
\]
Its spatial mollifications therefore converge in $L^2(I;L^{b_*})$
for $2<b_*<\infty$. The estimate
$\nabla W\in L^2(I;W^{1,6})$ gives convergence of the mollified
gradients in $L^2(I;C_b)$.
Pair these convergences with the complementary momentum and its
$L^\infty(I;L^1)$ flux. This justifies passage to the limit.

Using $D_vW=D_UW+(v-U)\cdot\nabla W$, together with
\[
 \int\varrho_{\rm c}|v|\,dx\le C\sqrt{s}\,Z(s),
 \qquad
 \int\varrho_{\rm c}|v|^2\,dx\le CZ(s),
\]
we may take
\[
\begin{aligned}
 k_W(s)=C\bigl[{}
 &\sqrt{s}\bigl(\|A\|_\infty+L_0+\|U\|_\infty
              +\|\Qop U\|_\infty+\|\nabla U\|_2\bigr)\\
 &+(1+\sqrt{s}\|U\|_\infty)L_0\bigr].
\end{aligned}
\]
This coefficient is integrable: the additional material estimate
controls $\sqrt{s}\|A\|_\infty$, the quantity
$\sqrt{s}\|U\|_\infty$ is bounded on the fixed horizon, and the
remaining terms satisfy the reference time-weighted estimates.

\medskip
\noindent\emph{Step 2: The terminal kinetic term.}
Near zero, the estimate $\ell(t)\le Ct\Delta(t)$ gives
\[
 C_0(1+t^{\beta-3/2})\ell(t)
 \le C(t+t^{\beta-1/2})\Delta(t).
\]
Since $\beta>1/2$, choose $t_0>0$ so that the coefficient on the
right is at most $\varepsilon$ for $t\le t_0$.
For $t\ge t_0$, choose $0<b<t_0$ and split
$\sqrt{\ell(t)}\le C\int_0^t\sqrt D\,ds$ at $t-b$.
Cauchy--Schwarz gives
\[
 \ell(t)\le CT'\Delta(t-b)+Cb\Delta(t).
\]
The terminal coefficient is bounded on $[t_0,T']$, so a sufficiently
small $b$ absorbs its second term. Finally, monotonicity implies
\[
 \Delta(t-b)
 \le\frac1b\int_{t-b}^t\Delta(s)\,ds
 \le\Delta(\tau)+\frac1b\int_\tau^tZ(s)\,ds.
\]
This proves~\eqref{r3:eq:terminal-kinetic}.
\end{proof}

\subsection{Energy inequality and uniqueness}\label{sec:common-times}

We now combine the weak tests with the energy inequality of the
competing solution. Since that inequality is anchored at time zero,
we keep its defect at the left endpoint explicitly. The initial trace
argument will then show that this defect vanishes as the endpoint
approaches zero.

\begin{corollary}[Relative energy inequality]\label{piJ:interval}
At common times $0<\tau<t\le T'<T$, let
\[
\begin{aligned}
 B^{\rm slack}(\tau)
 &=\mathcal E(0)-\mathcal E(\tau)
      -\int_0^\tau D(v(s))\,ds,\\
 b_\tau
 &=B^{\rm slack}(\tau)+\Delta(\tau)+E_c(\tau)+Y_\beta(\tau),
\end{aligned}
\]
where $\mathcal E$ is the relative mechanical energy of the competing
solution. Under the reference and comparison estimates above, there
exist $c_1>0$ and $k_\beta\in L^1(0,T')$, independent of the
endpoints, such that, for every $\varepsilon>0$,
\begin{equation}\label{r3:eq:relative-inequality}
\begin{aligned}
 E_c(t)+c_1\bigl(\Delta(t)-\Delta(\tau)\bigr)
 \le{}&C_\varepsilon b_\tau+\varepsilon Z(t)\\
 &+C_\varepsilon\int_\tau^t
                 k_\beta(s)\Psi(Z(s))\,ds.
\end{aligned}
\end{equation}
Consequently,
\begin{equation}\label{r3:eq:osgood}
 Z(t)\le Cb_\tau+C\int_\tau^t k_\beta(s)\Psi(Z(s))\,ds.
\end{equation}
\end{corollary}

\begin{proof}
\medskip
\noindent\emph{Step 1: The weak tests on the whole space.}
Write $U_j^*=\widetilde U_j=W_j+V_j$, using a common spatial
mollifier. We test the momentum equation with $U_j^*$ and the
continuity equation with $|U_j^*|^2/2$ on $I=[\tau,t]$. Both tests
use the representatives fixed in Lemma~\ref{lem:q-endpoints}.
We first justify removing the spatial cutoff, since neither the total
mass nor the integral of $p(\varrho)$ is finite in general.

For fixed $j$, the endpoint estimates and spatial smoothing give
\[
\begin{aligned}
 U_j^*,\ \nabla U_j^*
     &\in L^\infty(I;L^2\cap L^\infty),\\
 \partial_sU_j^*
     &\in L^2(I;L^2\cap L^\infty).
\end{aligned}
\]
Apply Lemma~\ref{r3:closed-test} to the cutoff fields, removing
time smoothing while the spatial smoothing scale remains fixed.
On $\{\varrho\le K\}$, the kinetic energy bounds the momentum
in $L^\infty(I;L^2)$; on $\{\varrho>K\}$, the kinetic energy and
the finite tail mass bound it in
$L^\infty(I;L^1\cap L^{b_*'})$.
Moreover, $\varrho v\otimes v\in L^\infty(I;L^1)$.
These bounds give convergence of the momentum endpoint terms and
the pairings with the time derivative and the flux as $R\to\infty$.
The flux term containing the cutoff gradient is bounded by
\[
 \frac{C}{R}\|\varrho v\otimes v\|_{L^1(I\times\mathbb R^3)}
                  \|U_j^*\|_{L^\infty(I\times\mathbb R^3)}.
\]

For each compact test, the constant pressure $a$ integrates to zero.
The remaining pressure splits into a bounded-density part in
$L^\infty(I;L^2)$ and a high-density part in $L^\infty(I;L^1)$.
In the terms containing the cutoff gradient, these parts pair with
$R^{-1}U_j^*$ in $L^2$ and $L^\infty$, respectively.
The viscous stress pairs with $R^{-1}U_j^*$ in $L^2(I\times
\mathbb R^3)$.

In the continuity test, the bounded-density part of the time term
is controlled by
$|U_j^*||\partial_sU_j^*|\in L^1(I\times\mathbb R^3)$.
For the density tail, use its finite mass and the spatial supremum
bound. The square-field endpoints are integrable by the same split.
The mass flux term containing the cutoff gradient uses
$R^{-1}|U_j^*|^2$ in $L^2\cap L^\infty$; the other flux terms use
the fixed-scale bounds for $\nabla U_j^*$.
The same argument applies to the complementary continuity equation:
its source pairs with $|U_j^*|^2\in L^\infty(I;L^2)$.
Thus every cutoff error tends to zero.

\medskip
\noindent\emph{Step 2: The kinetic identity and the limit in the tests.}
Set
\[
 J_j=\int\left(\frac12\varrho|U_j^*|^2
                       -\varrho v\cdot U_j^*\right)dx,
 \qquad
 \mathfrak b(v,w)=\int T(v):\nabla w\,dx.
\]
The preceding tests give
\[
\begin{aligned}
 [J_j]_\tau^t
 ={}&-\int_I\!\!\int
       \varrho(v-U_j^*)\cdot D_vU_j^*\,dx\,ds\\
    &-\int_I\!\!\int
       (p(\varrho)-a)\dv U_j^*\,dx\,ds
      +\int_I\mathfrak b(v,U_j^*)\,ds.
\end{aligned}
\]
Separate the weighted and complementary parts in the first integral.
The complementary contribution is
\[
\begin{aligned}
 &-\int_I\!\!\int
       \varrho_{\rm c}v\cdot(D_vV_j+D_vW_j)\,dx\,ds\\
 &\qquad
   +\left[\frac12\int\varrho_{\rm c}|U_j^*|^2\,dx\right]_\tau^t
   -\frac12\int_I\!\!\int k|U_j^*|^2\,dx\,ds.
\end{aligned}
\]
The source term and the initial square have nonpositive signs.
The terminal square is bounded by
$C(1+t^{\beta-3/2})\ell(t)$.
We apply Lemma~\ref{piJ:joint} to the pairing with $D_vV_j$
before passing to the limit. Lemma~\ref{lem:R2-Wterminal} handles
the pairing with $D_vW_j$ and the terminal square.

Let $\widehat B$ be the finite pressure complement and define
\[
\begin{aligned}
 E_{c,j}
 &=\mathcal E+J_j-\widehat B\\
 &=\frac12\int\varrho|v-U_j^*|^2\,dx
       +H_c+\frac1{\gamma-1}\int\pi_E\,dx.
\end{aligned}
\]
The energy inequality from time zero implies
\[
\begin{aligned}
 E_{c,j}(t)-E_{c,j}(\tau)+\int_I D\,ds
 \le{}&B^{\rm slack}(\tau)+[J_j-\widehat B]_\tau^t\\
     &+\int_I\bigl(D-D(v)\bigr)\,ds.
\end{aligned}
\]
On the fixed interval $I$, the compactness of the time image in
$L^2\cap C_b$ and the uniform spatial continuity give
$U_j^*\to\widetilde U$ uniformly in time with values in these
spaces. The density and momentum splits used in Step~1 therefore
give convergence at both endpoints.

For the weighted momentum and flux, use
\[
 \varrho_{\rm w}v\in L^\infty(I;L^2),
 \qquad
 \varrho_{\rm w}v\otimes v\in L^2(I;L^{3/2}).
\]
They pair with the strong convergence of $\partial_sU_j^*$ in
$L^2(I;L^2)$ and of $\nabla U_j^*$ in $L^2(I;L^3)$.
Terms containing $\varrho_{\rm w}U_j^*$ converge by the same
estimates and the uniform convergence in space. The bounded-density
pressure and the viscous stress use strong gradient convergence in
$L^2(I;L^2)$. For the pressure tail, use almost everywhere
convergence of $\dv U_j^*$ and the bound
\[
 |\dv U_j^*|\le C(1+\|G\|_\infty)
\]
against its $L^\infty(I;L^1)$ norm. This completes passage to the
limit at fixed endpoints. In particular, no separate limit of the
two derivatives in the complementary pressure-potential pairing
is required.

\medskip
\noindent\emph{Step 3: The pressure--viscosity cancellation.}
The identity $\LL\widetilde U=rA+\nabla(q-a)$ gives
\[
\begin{aligned}
 D-D(v)+\mathfrak b(v,\widetilde U)
 &=-\mathfrak b(z,\widetilde U)\\
 &=\langle rA,z\rangle-\int(q-a)\dv z\,dx.
\end{aligned}
\]
This elliptic pairing extends from compact tests by homogeneous
duality for the pressure gradient and $L^2$ duality for $rA$ and
$z$ at each admissible time. After combining it with the weighted
kinetic term, the inertial part becomes
\[
 \langle(r-\varrho_{\rm w})A,z\rangle
 -\int\varrho_{\rm w}z\cdot(D_v\widetilde U-A)\,dx.
\]
The derivative of $-\widehat B$ contributes
$\int(q-a)\dv v\,dx$ to the pressure pairing. Thus the total
pressure contribution is
\[
\begin{aligned}
 -\int(p(\varrho)-q)\dv\widetilde U\,dx
 +a\int b\log\frac{y_X}{b}(\dv U)(Y)\,d\eta+J.
\end{aligned}
\]
Use
\[
\begin{gathered}
 p_c-q=a\varrho\E[y_X-b\mid X],\\
 \nu\dv\widetilde U=G+q-a,
 \qquad \nu\dv U=G+P-a,
\end{gathered}
\]
and set
\[
 \mathcal P_c
 =a\int(y_X-b)\bigl(q(X)-p(R)\bigr)\,d\eta.
\]
Then the pressure contribution is exactly
\[
\begin{aligned}
 &-\int\pi_E\dv\widetilde U\,dx-\frac1\nu\mathcal P_c+J\\
 &\quad-(\gamma-1)\int F_c(\dv U)(Y)\,d\eta\\
 &\quad-\frac a\nu\int
      (y_X-b)\bigl(G(X)-G(Y)\bigr)\,d\eta.
\end{aligned}
\]
All terms are relative quantities; no spatial mean enters the
calculation. The first four terms are bounded above by
\[
 C(1+L_0)\left(\int\pi_E\,dx+H_c\right)
       +C\ell+C\sqrt{H_cD}.
\]
For the remaining term, write
\[
 y_X-b=\theta(y_X-R^{\gamma-1})+(1-\theta)y_X.
\]
The conditional energy estimate gives
\[
 \int\theta|y_X-R^{\gamma-1}|^2\,d\eta\le C(H_c+\ell).
\]
The two-point maximal estimate and the bounded marked marginals
give
\[
 \int\theta|G(X)-G(Y)|^2\,d\eta
       \le C\delta_3^2\|\nabla G\|_6^2.
\]
Here H\"older's inequality with exponents $3/2$ and $3$ is applied
to the squared two-point estimate; see
\cite{CrippaDeLellis2008}. The unmarked part is bounded by
$CL_0\ell$. Since $\|\nabla G\|_6\le Ch$, the sum of the
pressure terms is bounded by
\[
 \alpha D+C_\alpha(1+L_0+s^{2-\beta}h^2)Z
\]
for every $\alpha>0$.

\medskip
\noindent\emph{Step 4: The inertial terms and the time coefficient.}
Homogeneous duality bounds the first inertial term by
\[
\begin{aligned}
 C\bigl(\delta_3h+\sqrt{\ell gh}\bigr)\sqrt D
 \le\alpha D+C_\alpha(s^{2-\beta}h^2+sgh)Z.
\end{aligned}
\]
In the second inertial term, keep the weighted density on
$z\cdot\nabla W$. This part is bounded by $CL_0K_z$.
Pair $\varrho_{\rm w}z$ in $L^2$ with the remaining terms of
the material identity~\eqref{r3:eq:comparison-acceleration} to obtain
\[
 C\sqrt{K_z}\bigl[L_0(\chi_2+\chi_3)+\sqrt{K_z}+\sqrt D\bigr].
\]
The second inertial term is therefore bounded by
$\alpha D+C_\alpha(1+L_0)Z$.
Choose $\alpha$ sufficiently small to retain a positive multiple
$c_1\int_I D\,ds$ on the left.
The joint material estimate, the regular-component estimate, and
the terminal-square estimate then give
\eqref{r3:eq:relative-inequality}.

A coefficient that also includes the displacement estimates is
\[
\begin{aligned}
 k_\beta(s)=C_{T'}\bigl[{}
 &1+L_0+b_0+\|\widetilde U\|_\infty^2+k_W\\
 &+s^{2-\beta}h^2+sgh+|\log s|\\
 &+s^{-(2-\beta)/2}+s^{-2(2-\beta)/3}\\
 &+s^{\beta-1/3}+s^{\beta-2/3}\bigr].
\end{aligned}
\]
The material terms are integrable by the reference time weights.
For the mixed product, use
\[
 sgh=s^{\beta-1/2}
       (s^{1-\beta}g^2)^{1/2}(s^{2-\beta}h^2)^{1/2}.
\]
The far-field $L^2$ terms in $b_0$ were estimated in
Lemma~\ref{piJ:joint}, and Lemma~\ref{lem:R2-Wterminal}
gives $k_W\in L^1(0,T')$. The most singular displacement
power has exponent $2(2-\beta)/3<1$, which is precisely the
restriction $\beta>1/2$. The other powers and the logarithm
are also integrable at zero.

These terms admit an integrable majorant independent of $\tau$
and $t$. Indeed, the absolute displacement and mass-loss estimates
bound $\|c\|_2$ on the fixed horizon, while the centered potential
bounds give
$\|\widetilde U\|_\infty\le\|U\|_\infty+C$.

\medskip
\noindent\emph{Step 5: Closing the scalar inequality.}
For fixed $\tau$, first apply~\eqref{r3:eq:relative-inequality}
at $t$ to control $\Delta(t)$, and then take the essential
supremum over the intermediate times to control $E_c$.
Add the normalized displacement inequality for
$\delta_2^2+\delta_3^2$, choosing its dissipative coefficient
to be at most $\varepsilon$ after addition. Monotonicity and
$\int_I D\,ds\le Z(t)$ give
\[
\begin{aligned}
 Z(t)\le{}&C_\varepsilon b_\tau
       +(2+c_1^{-1})\varepsilon Z(t)\\
       &+C_\varepsilon\int_\tau^t
                    k_\beta(s)\Psi(Z(s))\,ds.
\end{aligned}
\]
Choosing $(2+c_1^{-1})\varepsilon<1/2$ proves
\eqref{r3:eq:osgood}. The defect inherited from the competing
solution's energy inequality is exactly its slack at $\tau$,
which is already included in $b_\tau$.
\end{proof}

It remains to relate the comparison quantities to the common initial
data. This step uses the physical energy traces and the absolute
transport bounds; it does not use the scalar inequality just proved.

\begin{lemma}[Initial comparison defect]\label{r3:anchor}
If the two solutions have the same initial density and momentum, then
$b_\tau\to0$ as the admissible times $\tau$ decrease to zero.
More generally, keep the reference solution fixed, and consider
competing solutions with initial density $\rho_0$ and initial kinetic
coordinates $k_{0i}\to k_0$ in $L^2$. Then
$b_{i,\tau_i}\to0$ for every sequence of admissible times
$\tau_i\downarrow0$.
The absolute upper bounds for $Z$ and the integrable majorant for
$k_\beta$ on $(0,T')$ can be chosen uniformly in this family.
\end{lemma}

\begin{proof}
\medskip
\noindent\emph{Step 1: Dissipation, displacement, and the correction.}
The uncorrected hitting estimate in
Lemma~\ref{lem:matched-sources} and the common physical energy
bound give uniform $L^2\cap L^\infty$ bounds for $q-a$ and
$q-P$. In particular, $\|\nabla c\|_2\le C$, and hence
\[
 \Delta(s)\le C\left(\int_0^sD(v)\,dt+s+s^\beta\right),
 \qquad
 \ell(s)\le Cs\Delta(s).
\]
Lemma~\ref{lem:preparation} gives
\[
 \int_0^sD(v)\,dt\longrightarrow0,
 \qquad B^{\rm slack}(s)\longrightarrow0,
\]
also along the joint sequences in the statement.
The absolute displacement estimates of
Lemma~\ref{prop:frac-displacement} imply
\[
 Y_\beta(s)\le C(s^\beta+s^{\beta-1/2}).
\]
Consequently,
\[
 \|c(s)\|_2\le C(\delta_2+\ell^{5/6})\longrightarrow0
\]
uniformly at zero. Since $\nabla c$ is bounded in each fixed
$L^p$ with $p>3$, the ball interpolation used in
Lemma~\ref{lem:q-endpoints} also gives
$\|c(s)\|_\infty\to0$. Splitting the density at $\varrho=2$,
we obtain
\[
 \int\varrho|c|^2\,dx
 \le2\|c\|_2^2
       +\|c\|_\infty^2\int_{\{\varrho>2\}}\varrho\,dx
 \longrightarrow0.
\]

\medskip
\noindent\emph{Step 2: The kinetic comparison.}
Fix $\phi\in C_c^\infty(\mathbb R^3;\mathbb R^3)$.
Expand the square and use the distributional traces of the mass and
momentum, together with convergence of the kinetic energies, to get
\[
 \int\varrho(s)|v(s)-\phi|^2\,dx
   \longrightarrow\int\rho_0|u_0-\phi|^2\,dx.
\]
The same assertion holds for $(r,U)$ and along the joint sequences.
On the marked paths, decompose
\[
\begin{aligned}
 v(X)-U(X)
 ={}&\bigl(v(X)-\phi(X)\bigr)
      +\bigl(\phi(X)-\phi(Y)\bigr)\\
    &+\bigl(\phi(Y)-U(Y)\bigr)
      +\bigl(U(Y)-U(X)\bigr).
\end{aligned}
\]
The first and third squared differences are bounded by the two
weighted approximation errors above. The second is bounded by
$\|\nabla\phi\|_\infty^2\delta_2^2$.
For the last difference, the two-point Sobolev estimate, H\"older's
inequality on $\theta\,d\eta$, and the bounded marginals yield
\[
\begin{aligned}
 \E[\theta|U(X)-U(Y)|^2]
 &\le C\delta_3^2\|\nabla U\|_6^2\\
 &\le C(s^{3/2}+s^{\beta-1/2}).
\end{aligned}
\]
On the complement, we have
\[
\begin{aligned}
 \int\varrho_{\rm c}|v|^2\,dx
 &\le2\int\varrho|v-\phi|^2\,dx+2\ell\|\phi\|_\infty^2,\\
 \int\varrho_{\rm c}|U|^2\,dx
 &\le C(s+s^{\beta-1/2})\Delta(s).
\end{aligned}
\]
Approximate $u_0$ in $L^2(\rho_0\,dx)$ by such fields $\phi$.
Together with Step~1, this proves $K_z(s)\to0$.

\medskip
\noindent\emph{Step 3: The pressure comparison and uniformity.}
The two $L^2(d\eta)$ coefficients and the relative pressure bounds
in Proposition~\ref{lem:relative-pressure} are uniform in the
family, since both physical energies and $\ell$ are bounded.
The derivative formula for $\widehat B$ and
$|J|\le C\sqrt{H_cD}$ give
\[
\begin{aligned}
 |\widehat B(s)-\widehat B(0)|
 \le C\sqrt{s}\bigl({}
 &\|\nabla v\|_{L^2((0,s)\times\mathbb R^3)}\\
 &+\|\nabla U\|_{L^2((0,s)\times\mathbb R^3)}
   +\sqrt{\Delta(s)}\bigr).
\end{aligned}
\]
The trace of the relative internal energy and the common initial
value $\widehat B(0)=\int H(\rho_0)\,dx$ therefore imply
\[
 H_c(s)+\frac1{\gamma-1}\int\pi_E(s)\,dx\longrightarrow0.
\]
Together with Steps~1 and~2, this proves the asserted limit of
$b_\tau$, including the joint-sequence version.

The same estimates with a fixed $\phi$, or with the uniform kinetic
bound in its place, bound $K_z$, $Y_\beta$, and $\Delta$ on the
full horizon. Near zero, use
$\delta_3^2(1+g^2)$ and $\ell\|U\|_\infty^2$; away from zero,
use the bounded reference velocity. The pressure estimates bound
the remaining terms in $E_c$.
In the coefficient of Corollary~\ref{piJ:interval}, dependence on
the competing solutions occurs only through the bounds for
$\|\widetilde U\|_2$ and $\|\widetilde U\|_\infty$ relative
to $\|U\|_2$ and $\|U\|_\infty$. These follow uniformly from
$\|c\|_2\le C\chi_2$ and the centered kernel estimate.
This gives the common integrable majorant for $k_\beta$.
\end{proof}

\begin{proof}[Proof of Proposition~\ref{prop:R3-direct-enhanced}]
Fix $0<T'<T$. For each admissible $\tau$, write $Z_\tau$ for
the comparison quantity~\eqref{r3:eq:comparison-quantity}.
Corollary~\ref{piJ:interval} gives
\[
 Z_\tau(t)\le Cb_\tau+
       C\int_\tau^t k_\beta(s)\Psi(Z_\tau(s))\,ds.
\]
If $\epsilon>Cb_\tau$, compare $Z_\tau$ with the absolutely
continuous majorant
\[
 \epsilon+C\int_\tau^s k_\beta(\sigma)
                         \Psi(Z_\tau(\sigma))\,d\sigma.
\]
Monotonicity of $\Psi$ gives the Osgood--Bihari estimate
\cite{Bihari1956}
\[
 \int_\epsilon^{\max\{\epsilon,Z_\tau(t)\}}
                   \frac{dy}{\Psi(y)}
 \le C\int_0^{T'}k_\beta(s)\,ds.
\]
Since
\[
 \int_{0+}\frac{dy}{y\log(e+1/y)}=\infty,
\]
Lemma~\ref{r3:anchor}, with $\epsilon=Cb_\tau+\tau$, implies
$Z_\tau(t)\to0$ as $\tau\downarrow0$ for every common
interior time.

It follows that $\Delta=0$ and $\delta_2=\delta_3=0$;
the displacement identities hold first almost everywhere and then
at every time by continuity. Lemma~\ref{lem:matched-sources}
gives $\ell=0$. Thus $\theta=1$ and $X=Y$ for
$\eta$-almost every path on almost every time slice.
The two marginals coincide, so $\varrho=r$, and the push-forward
of $aR^{\gamma-1}$ gives $q=P$. Hence $c=0$ and
$D(v-U)=0$ for almost every time.
A constant distribution belonging to $L^6(\mathbb R^3)$ vanishes.
Therefore the velocities coincide almost everywhere on the whole
space, including the vacuum region. Letting $T'\uparrow T$
proves the proposition.
\end{proof}

\appendix

\section{Direct construction at positive far field}\label{sec:fractional}

We prove Proposition~\ref{piA:supply} by the effective viscous flux and
material-derivative method of Hoff~\cite{Hoff95,HoffPoly95,Hoff2002}, with
the fractional interpolation and initial time weights
of~\cite[Lemma~3.2]{HLX2012}. We first establish a common local interval
for smooth approximations, independently of their lower density bounds.
We then derive the additional material estimates used in the comparison,
continue the approximations under a small-energy assumption, and pass
to the limit with rough initial density.

Throughout this appendix the far-field density is normalized to one.
We write
\[
\begin{gathered}
 P=p(r),\qquad D_U=\partial_t+U\cdot\nabla,\qquad A=D_UU,\\
 g=\|\sqrt r A\|_2,\qquad h=\|\nabla A\|_2.
\end{gathered}
\]
Thus $h$ denotes the same gradient seminorm as in the comparison.
The full $H^1$ norm of $A$ will be recovered from $g$ and $h$
by the low-density estimate, without a positive lower density bound.
The dissipation is
\[
 D(w)=\mu\|\nabla w\|_2^2+(\nu-\mu)\|\dv w\|_2^2
 \ge m\|\nabla w\|_2^2,
 \qquad m=\min\{\mu,\nu\}>0.
\]
On a bounded density range, $H(r)$ is comparable to
$|r-1|^2$. Consequently, if $0\le r\le R$ and the initial relative
energy is at most $E_*$, then
\[
 \|P-a\|_p\le C_{p,R,E_*},\qquad 2\le p\le\infty.
\]
All estimates below concern the relative energy and its dissipation.

\subsection{Positive-density local theory}\label{sec:R5-positive}
Let $\phi_\epsilon$ be a nonnegative smooth spatial mollifier.
For $0<\epsilon<1$, set
\[
\begin{aligned}
 r_{0\epsilon}&=1+(1-\epsilon)\phi_\epsilon*(\rho_0-1),\\
 U_{0\epsilon}&=\phi_\epsilon*u_0.
\end{aligned}
\]
These data satisfy $\epsilon\le r_{0\epsilon}\le\max(R_0,1)$,
$r_{0\epsilon}-1\to\rho_0-1$ in $L^2$ and $U_{0\epsilon}\to u_0$ in
$H^\beta$. All spatial derivatives of either initial perturbation belong
to $L^2$ and to $L^p$ for $p\ge2$. On this bounded density range
$|H(x)-H(y)|\le C(|x-1|+|y-1|)|x-y|$, by the
boundedness of $|H'(s)/(s-1)|$. This gives convergence of
relative internal energies. The bounded densities converge in measure
and can be integrated against $|u_0|^2\in L^1$. Together with convergence
of the velocities this gives convergence of kinetic energies.

We first construct each positive smooth approximation. The Lagrangian
formulation follows~\cite{DanchinLagr2014}, but we give the linear and
product estimates in the inhomogeneous spaces used here. Constants in
this local construction may depend on the positive lower density and
on its spatial derivatives. The estimates in the following three
subsections have neither dependence.

\begin{lemma}[Positive-density continuation]\label{lem:R5-positive}
Fix $3<p<10/3$ and suppose that
\[
\begin{gathered}
 0<b\le r_0\le B,\qquad r_0-1\in W^{1,p}\cap H^1,\\
 u_0\in B^{2-2/p}_{p,p}\cap H^1.
\end{gathered}
\]
There is a local positive-density solution whose Lagrangian velocity
belongs to $E_2(0,\tau)\cap E_p(0,\tau)$, where
\[
 E_s(0,\tau)=W^{1,s}(0,\tau;L^s)\cap L^s(0,\tau;W^{2,s}).
\]
The density perturbation belongs to
$C([0,\tau];W^{1,p}\cap H^1)$, and the velocity has continuous traces
in $B^{2-2/p}_{p,p}\cap H^1$. Smooth data give a smooth solution.
The lifespan has a positive lower bound when $b^{-1}$, $B$ and the
displayed initial norms have fixed upper bounds. Consequently a
solution can be continued while these density bounds and trace norms
remain bounded.
\end{lemma}

\begin{proof}
\medskip
\noindent\emph{Step 1: The variable-coefficient linear problem.}
Write
\[
 X_s=(L^s,W^{2,s})_{1-1/s,s}=B^{2-2/s}_{s,s},
 \qquad X_2=H^1.
\]
Here and below all these spaces are inhomogeneous spaces on $\mathbb R^3$.
We prove that, for $s=2,p$ and $0<\tau\le\tau_0$,
\begin{equation}\label{r3:local-linear}
 \|w\|_{E_s(0,\tau)}+
 \|w\|_{C([0,\tau];X_s)}
 \le C\bigl(\|w_0\|_{X_s}+\|f\|_{L^s(0,\tau;L^s)}\bigr)
\end{equation}
for $r_0w_t-\LL w=f$, $w(0)=w_0$. The constants depend only on
$b^{-1},B,\|r_0-1\|_{W^{1,p}}$, $s$ and the viscosities.

For a positive constant $c_*$, the operator $c_*\LL$ is the sum of
the two heat operators $c_*\mu\Delta$ and $c_*\nu\Delta$ on the
solenoidal and gradient Helmholtz subspaces. The Helmholtz projections
are bounded on $L^s$ and commute with derivatives. Heat maximal
regularity and its real-interpolation trace theorem therefore give
\eqref{r3:local-linear} for constant $r_0$; see
\cite{KW2004,PS2016}. This argument uses precisely $\mu>0$ and $\nu>0$.

For clarity, the localization needed for the variable coefficient is
as follows. Set $c=1/r_0$. Morrey's inequality gives a uniform modulus
\[
 |c(x)-c(y)|\le C\|\nabla c\|_p|x-y|^{1-3/p}.
\]
Choose a fixed radius $\ell>0$ so that this oscillation on every ball
of radius $2\ell$ is smaller than the absorption constant in the
constant-coefficient estimate. Take a smooth partition with bounded
overlap, subordinate to those balls, and denote its cutoffs by
$\chi_k$ and the frozen values of $c$ by $c_k$. For $z_k=\chi_kw$,
\[
 (z_k)_t-c_k\LL z_k
 =\chi_kcf+\chi_k(c-c_k)\LL w-c_k[\LL,\chi_k]w.
\]
The commutator contains only first and zeroth derivatives of $w$.
Apply the constant-coefficient estimate and sum its $s$th powers.
Finite overlap, the small oscillation and
\[
 \|\nabla w\|_s
 \le\delta\|\nabla^2w\|_s+C_\delta\|w\|_s
\]
give, after choosing $\delta$ and absorbing the second derivatives,
\[
 \|w_t\|_{L^s_tL^s}+\|\nabla^2w\|_{L^s_tL^s}
 \le C\bigl(\|w_0\|_{X_s}+\|f\|_{L^s_tL^s}
                         +\|w\|_{L^s_tL^s}\bigr).
\]
The same localization of the initial traces is bounded by
$C_\ell\|w_0\|_{X_s}$: multiplication by the cutoffs is bounded on
$L^s$ and $W^{2,s}$, and hence on their real-interpolation space;
the $\ell^s$ sum is controlled by finite overlap at both endpoints.
Finally
\[
 \|w\|_{L^s_tL^s}
 \le\tau\|w_t\|_{L^s_tL^s}+\tau^{1/s}\|w_0\|_s
\]
absorbs the last unknown term for $\tau\le\tau_0$. The trace estimate
then follows from the trace theorem applied to $w$ after subtracting
the constant-coefficient solution with initial value $w_0$. This
subtraction gives a function with zero initial trace and avoids a
time-dependent constant in the trace inequality.

For existence, connect $c$ to a positive constant by
$c_\theta=(1-\theta)c_*+\theta c$, $0\le\theta\le1$.
The ellipticity, modulus of continuity and preceding estimates are
uniform in $\theta$. The maps
$w\mapsto(w_t-c_\theta\LL w,w(0))$ are continuous from $E_s$ to
$L^s_tL^s\times X_s$. Their a priori bound proves injectivity and
closedness of the set of invertible maps, while a Neumann-series
argument proves openness. Invertibility at $\theta=0$ yields
solvability at $\theta=1$.
The same argument runs on $E_2\cap E_p$, with the sum norm and
with data in the corresponding intersections: the heat solution at
$\theta=0$ is common to both spaces and both a priori estimates
hold throughout the continuation. Thus intersection data produce a
single solution satisfying both estimates.

\medskip
\noindent\emph{Step 2: Lagrangian construction.}
For a trial velocity $v\in E:=E_2\cap E_p$, with norm equal to the
sum of the two norms, define
\[
 X_v(t,y)=y+\int_0^t v(s,y)\,ds,
 \qquad F_v=\nabla_yX_v,\qquad J_v=\det F_v.
\]
Then
\[
 \|F_v-I\|_{C_tW^{1,s}}
 \le\tau^{1-1/s}\|v\|_{E_s},\qquad s=2,p.
\]
The same estimate holds for the difference of two flows.
On the ball $\|v\|_E\le N$, choose $\tau$ so that
$\|F_v-I\|_{C_tW^{1,p}}$ is small. Since $p>3$, the displacement
then has Lipschitz constant less than $1/2$. The contraction equation
$y=x-(X_v(y)-y)$ proves that $X_v$ is a global diffeomorphism.
Its Jacobian is bounded above and away from zero.

We spell out the product estimates used below. For a matrix field $C$
and $s=2,p$,
\begin{equation}\label{r3:local-product}
 \|CH\|_{W^{1,s}}
 \le C_p\bigl(\|C\|_\infty+\|\nabla C\|_p\bigr)
                         \|H\|_{W^{1,s}}.
\end{equation}
For $s=2$ the only additional term is bounded by
$\|\nabla C\|_p\|H\|_{2p/(p-2)}$, and
$2p/(p-2)<6$ permits the $H^1$ embedding. For $s=p$ use
$W^{1,p}\hookrightarrow L^\infty$. The chain rule and
$F^{-1}-\widetilde F^{-1}
 =F^{-1}(\widetilde F-F)\widetilde F^{-1}$ show that the maps
$F\mapsto F^{-1},\det F,\det F\,F^{-\mathsf T}$ are locally
Lipschitz in $W^{1,p}$ on this ball. They also preserve the $H^1$
norm of their perturbations from $I$ or $1$, by
\eqref{r3:local-product}. For differences in $H^1$, one additionally
uses the $L^\infty$ difference controlled by $W^{1,p}$.

Put $\mathbb V(H)=\mu H+(\nu-\mu)\tr(H)I$ and define
\[
\begin{aligned}
 \mathcal R_v
 &=J_v\mathbb V(\nabla vF_v^{-1})F_v^{-\mathsf T}
                                      -\mathbb V(\nabla v),\\
 \mathcal P_v
 &=J_v\bigl(p(r_0/J_v)-a\bigr)F_v^{-\mathsf T}.
\end{aligned}
\]
The Lagrangian momentum equation is
$r_0v_t-\LL v=\dv_y(\mathcal R_v-\mathcal P_v)$.
The Piola identity $\dv_y(J_vF_v^{-\mathsf T})=0$, with divergence
taken row by row, justifies the subtraction of $a$.
For $v,z$ in the ball and $s=2,p$, the preceding product estimates give
\begin{align}
 \|\dv\mathcal R_v\|_{L^s_tL^s}
 &\le C_N\tau^{1-1/p}\|v\|_{E_s},\notag\\
 \|\dv(\mathcal R_v-\mathcal R_z)\|_{L^s_tL^s}
 &\le C_N\tau^{1-1/p}\|v-z\|_E.
 \label{r3:local-viscous-difference}
\end{align}
Indeed each term is a product of $\nabla v$ and a coefficient
vanishing at $F_v=I$; in a difference, either the coefficient or
$\nabla v$ is differenced.

The range of $r_0/J_v$ is a compact subset of $(0,\infty)$.
Composition by $p$ is smooth on this range. Moreover
$p(r_0/J_v)-a$ has finite $W^{1,p}\cap H^1$ norm, because
$r_0-1$ and $J_v-1$ do. To check its difference explicitly, write
$p(q_v)-p(q_z)=(q_v-q_z)\int_0^1p'(q_z+\theta(q_v-q_z))\,d\theta$,
where $q_v=r_0/J_v$. The chain rule, the bounded density range
and \eqref{r3:local-product} give
\begin{align}
 \|\dv\mathcal P_v\|_{L^s_tL^s}
 &\le C_N\tau^{1/s},\notag\\
 \|\dv(\mathcal P_v-\mathcal P_z)\|_{L^s_tL^s}
 &\le C_N\tau^{1/s}
       \bigl(\tau^{1/2}+\tau^{1-1/p}\bigr)\|v-z\|_E.
 \label{r3:local-pressure-difference}
\end{align}
Here $C_N$ is allowed to depend on both initial density norms and
on $b^{-1}$. The factor $\tau^{1/2}$ controls $J_v-J_z$ in $H^1$;
the other factor controls its $W^{1,p}$ and $L^\infty$ norms.
No derivative of $r_0$ is suppressed in this local estimate.

Let $w^{\rm lin}$ solve the homogeneous equation in
\eqref{r3:local-linear} with initial value $u_0$. On the closed ball
of functions of $E$ with this trace and radius
$N\ge2\|w^{\rm lin}\|_E+1$, let $\Phi(v)$ be the solution of the
linear equation with forcing $\dv(\mathcal R_v-\mathcal P_v)$.
Equations~\eqref{r3:local-linear}--\eqref{r3:local-pressure-difference}
show that $\Phi$ preserves the ball and has Lipschitz constant less
than $1/2$ when $\tau$ is small enough. The intersection solvability
proved in Step~1 makes this a map on the same space $E$ at each
iteration. Banach's theorem yields a unique fixed point in $E$.
Set $U=v\circ X_v^{-1}$ and $r=(r_0/J_v)\circ X_v^{-1}$.
The change-of-variables and Piola identities give both Eulerian
equations. The trace theorem and the flow estimates give the asserted
density and velocity traces; in particular
$X_p\hookrightarrow L^\infty$ since $p>5/2$, so the convective
term in the change back to Eulerian coordinates is integrable in
the stated parabolic spaces.

\medskip
\noindent\emph{Step 3: Smoothness and continuation.}
The coefficients, products and pressure compositions in the fixed-point
map are smooth on the positive density range. Its derivative in $v$
has norm less than $1/2$, so $I-D_v\Phi$ is invertible. Translating
smooth initial data and differentiating the fixed-point equation
therefore gives spatial derivatives of every order on the same base
interval. The equations give the corresponding time derivatives.
For continuation, restart with $X(t_0,y)=y$ at a later slice. All
constants in the construction are bounded in terms of the quantities
stated in the lemma, giving a uniform positive restart time if those
quantities remain bounded. Higher smooth norms can be propagated on
that interval by the differentiated fixed-point equation and need not
enter the restart time. This proves the continuation criterion.
\end{proof}

\subsection{A common lifespan}\label{sec:fractional-local}

We now use the velocity decomposition and interpolation in the initial
data to obtain the fractional time weights. This is the part of the
construction that depends only on the prescribed density, energy and
$H^\beta$ bounds.

\begin{lemma}[A common lifespan]\label{prop:frac-local}
Under the uniform initial bounds in Proposition~\ref{piA:supply},
there is a common lifespan $T_*>0$ on which the smooth positive
approximations satisfy $r\le2\max(R_0,1)$ and
\begin{equation}\label{r3:cons-weights}
\begin{aligned}
 &\sup_{0<s<T_*}
   \left(s^{1-\beta}\|\nabla U(s)\|_2^2+s^{2-\beta}g(s)^2\right)\\
 &\qquad+\int_0^{T_*}
   \left(s^{1-\beta}g(s)^2+s^{2-\beta}h(s)^2\right)\,ds
 \le C.
\end{aligned}
\end{equation}
The time $T_*$ and the constant $C$ depend only on the upper density
bound, a fixed upper bound $E_*$ for the initial relative energy,
the $H^\beta$ velocity bound, $\beta$ and the equation coefficients.
They do not depend on the lower density, on $\nabla r_0$, or on
higher initial velocity norms.
\end{lemma}
\begin{proof}
\medskip
\noindent\emph{Step 1: Velocity decomposition and the first time weight.}
Fix an energy ceiling $E_*$ before making any small-energy choice.
Work while $r\le2K$, $K=\max(R_0,1)$ and $t\le1$. On smooth
solutions spatial integrations by parts follow by exhaustion from
the $L^2$ differentiability of the perturbations. Testing momentum
with $U$ and renormalizing mass with $H$ gives
$E(t)+\int_0^t D(U)=E(0)$, since $rH'-H=P-a$.
All coercivity below is the integrated coercivity $D(V)\ge
m\|\nabla V\|_2^2$. No sign for the pointwise quadratic expression
with coefficient $\nu-\mu$ is required.
The homogeneous elliptic equations for
$W=U-\nu^{-1}\Rop(P-a)$ and $G=\nu\dv U-(P-a)$ give
\[
 \|\nabla W\|_6+\|\nabla G\|_2\le Cg,\qquad
 \|\nabla^2W\|_6+\|\nabla G\|_6\le C h.
\]
Here $\|rA\|_2\le Cg$ and $\|A\|_6\le C h$.
Put $j=1+\|\nabla U\|_2$ and $I(t)=\int_0^t\|\nabla U\|_3^2$.
With $(r,U)$ fixed as coefficients, decompose $U=w_1+w_2$, where
\[
\begin{aligned}
 rD_Uw_1-\LL w_1&=0,& w_1(0)&=u_0,\\
 rD_Uw_2-\LL w_2&=-\nabla P,& w_2(0)&=0.
\end{aligned}
\] These linear solutions exist for each positive regular
approximation by the preceding parabolic estimates in Lagrangian
coordinates on successive short intervals. The homogeneous equation
tested with $w$ and $D_Uw$ gives, with $d=\|\sqrt rD_U w\|_2$,
\[
\begin{aligned}
 \int_0^tD(w)\,ds&\le C\|w(0)\|_2^2,\\
 \left(\frac12D(w)\right)'+d^2
 &\le C\|\nabla U\|_3\|\nabla w\|_2d.
\end{aligned}
\]
Indeed $\|\nabla w\|_6\le Cd$ by the homogeneous elliptic equation,
and integration by parts leaves only $\nabla U\,\nabla w\,\nabla w$.
Multiplication by $s$ in the second inequality and Gronwall's
inequality give the two endpoint estimates
\[
\begin{aligned}
 \sup_{0<s<t}sD(w(s))+\int_0^tsd(s)^2\,ds
 &\le Ce^{CI(t)}\|w(0)\|_2^2,\\
 \sup_{0<s<t}D(w(s))+\int_0^td(s)^2\,ds
 &\le Ce^{CI(t)}\|w(0)\|_{H^1}^2.
\end{aligned}
\]
Keep the coefficients $(r,U)$ fixed while interpolating the linear
operators $w(0)\mapsto\nabla w(s)$ at each $s>0$ and
$w(0)\mapsto\sqrt rD_Uw$ into $L^2(s\,ds\,dx)$ and
$L^2(ds\,dx)$. The identities
$[L^2,H^1]_\beta=H^\beta$ and
$[L^2(s\,ds\,dx),L^2(ds\,dx)]_\beta
=L^2(s^{1-\beta}\,ds\,dx)$ give
\[
 \sup_{0<s<t}s^{1-\beta}D(w_1(s))
 +\int_0^ts^{1-\beta}\|\sqrt rD_Uw_1\|_2^2\,ds
 \le Ce^{CI(t)}M^2.
\]

For the pressure-driven component, set
\[
 H_2=\frac12D(w_2)-\int(P-a)\dv w_2\,dx+C_*
 \asymp1+D(w_2),
\]
with $C_*$ sufficiently large, and use
\[
 \|\nabla w_2\|_6\le C\left(1+\|\sqrt rD_Uw_2\|_2\right).
\]
In the derivative of the pressure work,
$D_U(P-a)=-\gamma P\dv U$; the leftover terms are bounded by
$C\|\nabla U\|_2\|\nabla w_2\|_2$. The viscous error is at most
$C\|\nabla U\|_3\|\nabla w_2\|_2\|\nabla w_2\|_6$.
Since $\|\nabla U\|_2=\|\nabla w_1+\nabla w_2\|_2$, one may
bound the pressure error by $CH_2+C\|\nabla U\|_2^2$;
the latter term has integral bounded by the physical energy.
Young's inequality and Gronwall bound
$\sup D(w_2)+\int\|\sqrt rD_Uw_2\|_2^2\le C e^{C(t+I)}$.
Thus, with
\[
 Z_1(t)=\sup_{0<s<t}s^{1-\beta}j(s)^2
       +\int_0^ts^{1-\beta}g(s)^2\,ds,
\]
we obtain $Z_1(t)\le Ce^{C(t+I(t))}$. Interpolating $\nabla W$
between $L^2$ and $L^6$ and estimating $\nabla\Rop(P-a)$ in $L^3$
gives $\|\nabla U\|_3^2\le C(1+jg)$. Consequently,
\[
 I(t)\le Ct+C_\beta t^{\beta-\frac12}Z_1(t).
\]
We make the bootstrap at the initial time explicit. For each smooth
approximation, $Z_1(t)\to0$ as $t\downarrow0$ if $\beta<1$.
If $\beta=1$, then
$Z_1(t)\to(1+\|\nabla U_0\|_2)^2\le(1+M)^2$.
These limits use smoothness only for each individual approximation;
no uniform higher initial norm is needed. Choose $B_1$ larger than
twice this endpoint bound and twice the prefactor in the exponential
estimate. Then choose $T_1\le1$ so small that
\[
 C\exp\!\left(C T_1+C_\beta T_1^{\beta-1/2}B_1\right)<B_1/2.
\]
Continuity rules out the first time $Z_1=B_1$ before $T_1$, as long
as the density bootstrap holds. The strictly positive exponent
$\beta-1/2$ is the only restriction needed at this stage.

\medskip
\noindent\emph{Step 2: Acceleration and the density bound.}
Put $H_{ij}=\partial_jU_i$, $V=\mathbb V(H)$,
and sum over repeated indices. Differentiating momentum in conservative
form gives
\begin{align}
 rD_UA&=\LL A+\dv\mathbb T,\label{r3:cons-acc}\\
 \mathbb T_{ij}
 &=-\mu\partial_jU_k\partial_kU_i
   -(\nu-\mu)\delta_{ij}\partial_lU_k\partial_kU_l\notag\\
 &\quad+(\dv U)V_{ij}-V_{ik}\partial_kU_j\notag\\
 &\quad+P\left((\gamma-1)\dv U\,\delta_{ij}+\partial_iU_j\right).
 \notag
\end{align}
Indeed applying $\partial_t+\dv(U\,\cdot)$ to $\partial_j S_{ij}$ gives
$\partial_j(D_U S_{ij}+(\dv U)S_{ij}-S_{ik}\partial_kU_j)$, with
$S=V-PI$. This computation retains the full $P$ in $\mathbb T$.
Testing \eqref{r3:cons-acc} with $A$ and using the integrated
coercivity yields
$(g^2)' + c h^2\le C(\|\nabla U\|_2^2+\|\nabla U\|_4^4)$.
The same elliptic interpolation gives $\|\nabla U\|_4^4\le C(1+jg^3)$.
For $Z_2(t)=\sup_{0<s<t}s^{2-\beta}g^2+
\int_0^t s^{2-\beta}h^2\,ds$, the derivative of the
time weight contributes $(2-\beta)\int s^{1-\beta}g^2$ and
\[
 \int_0^t s^{2-\beta}jg^3\le
       Z_1^{\frac{1}{2}}Z_2^{\frac{1}{2}}\int_0^t s^{\frac{1}{2}}g^2
       \le t^{\beta-\frac12}Z_1^{\frac{3}{2}}Z_2^{\frac{1}{2}}.
\]
The weighted initial term is zero for every smooth approximation,
including $\beta=1$, because $2-\beta>0$. Integrating the weighted
inequality and using Young's inequality therefore gives
\[
 Z_2(t)\le C(1+Z_1(t))+Ct^{2\beta-1}Z_1(t)^3,
 \qquad 0<t\le T_1,
\]
with a changed constant. This is a common bound without an assumption
on $g(0)$.
By homogeneous Sobolev and interpolation $\|G\|_\infty+
\|\nabla W\|_\infty\le C\sqrt{g h}$. H\"older with exponents $4,4,2$ gives
\[
 \int_0^t \sqrt{g h}\le C(Z_1 Z_2)^{\frac{1}{4}}
       \left(\int_0^t s^{-(3-2\beta)/2}\,ds\right)^{\frac{1}{2}}
       \le C t^{\frac{2\beta-1}{4}}.
\]
Consequently $\int_0^t\|\dv U\|_\infty\le C(t+t^{\frac{2\beta-1}{4}})$.
Reduce the common time to $T_*$ so that this is less than
$\log(3/2)$. The characteristic equation then gives $r\le3K/2$,
strictly inside the bootstrap bound $2K$, and gives
$r(t)\ge\inf r_0\exp(-\int_0^t\|\dv U\|_\infty)>0$ for
each individual approximation. Apply the $Z_1$ argument on the
intersection of the two bootstrap intervals. Neither a first density
contact at $2K$ nor a first contact of $Z_1$ at $B_1$ is possible
before $T_*$.

\medskip
\noindent\emph{Step 3: Continuation to the common endpoint.}
Suppose that the maximal smooth lifespan ends at some $S<T_*$.
 On $[S/2,S)$
the preceding bounds control $\sup(j+g)+\int h^2$.
For $q=2,p$, write $N_q=\|\nabla r\|_q$. Interpolation between the
$L^2,L^6$ bounds of $rA$ gives
$\|\nabla G\|_q+\|\nabla^2W\|_q\le C(g+h)$ and hence
$\|\nabla\dv U\|_q\le C(g+h+N_q)$.
Split the singular integral for $\nabla\Rop(P-a)$ at radius
$(2+N_p)^{-1/(1-3/p)}$ and at radius one. Morrey's inequality and
kernel cancellation control the inner ball, $\|P-a\|_\infty$
controls the intermediate annulus by $C\log(2+N_p)$, and
$\|P-a\|_2$ controls the exterior. The differentiated transport equation
and this bound give
\[
\begin{aligned}
 N_q'&\le C\|\nabla U\|_\infty N_q+C(g+h+N_q),\\
 \|\nabla U\|_\infty
 &\le C\left(1+\sqrt{g h}+\log(2+N_p)\right).
\end{aligned}
\]
For completeness, with $Y=\log(2+N_p)$ the first inequality gives
\[
 Y'\le C\bigl(1+\sqrt{g h}\bigr)Y+C(g+h+1).
\]
The coefficients on the right are integrable on $[S/2,S)$, so
Gronwall bounds $Y$ and hence $N_p$.
The time integral of $\|\nabla U\|_\infty$ is now bounded, so the
$q=2$ inequality bounds $N_2$. In this continuation argument the initial value of each
$N_q$ and the lower bound for $r$ may depend on the approximation.
The elliptic equation gives a bound on $\|\nabla^2U\|_2$ by
$C(g+\|\nabla r\|_2)$. The $L^2$ velocity follows by splitting at
$r=1/2$, using its mass-weighted kinetic energy on the upper part and
$\|U\|_6\le C\|\nabla U\|_2$ on the lower part of bounded volume.
The density perturbation stays bounded in $L^2\cap L^p$.
The strict restriction $p<10/3$ is used here: the Sobolev--Besov
embedding
\[
 H^2=B^2_{2,2}\hookrightarrow B^{2-2/p}_{p,p},
 \qquad 2-\frac32>2-\frac5p,
\]
shows that the resulting $H^2$ bound controls both velocity trace
norms. The individual continuation criterion above
now extends the solution past $S$ from a slice sufficiently close to $S$.
This proves \eqref{r3:cons-weights}.
\end{proof}

\subsection{Acceleration estimates}\label{sec:fractional-lifting}

The comparison with an unbounded density requires control of
$\sqrt t\,\|A(t)\|_\infty$ near the initial time. We obtain this
control from estimates for $\nabla A$ on dyadic intervals. The
linear and nonlinear terms in the differentiated stress are kept
in their respective spatial dualities.

\begin{lemma}[Acceleration estimates]\label{prop:frac-lift}
On a finite interval with a common upper density bound and the estimates
\eqref{r3:cons-weights}, smooth approximations satisfy
\begin{equation}\label{r3:cons-dyad}
\begin{aligned}
 \int_\tau^{2\tau}\|\nabla A(s)\|_6^2\,ds
 &\le C\tau^{\beta-3},\\
 \int_0^t\sqrt s\,\|A(s)\|_\infty\,ds
 &\le Ct^{\frac{2\beta-1}{4}},
\end{aligned}
\end{equation}
for $2\tau\le T$, $\tau\le1$ and $0<t\le\min(T,1)$, respectively.
For $[b,T']\subset(0,T)$, one also has
\[
 \sup_{b\le s\le T'}\|A(s)\|_{H^1}^2
 +\int_b^{T'}\left(\|\sqrt r D_UA\|_2^2+\|\nabla A\|_6^2\right)\,ds
 \le C_{b,T'}.
\]
The constants are independent of the lower density bound and of
higher initial norms.
\end{lemma}
\begin{proof}
\medskip
\noindent\emph{Step 1: The differentiated stress.}
Write $I=(\tau/2,2\tau)$. The fractional estimates imply
\[
 \sup_I j^2+\int_Ig^2\le C\tau^{\beta-1},\qquad
 \sup_I g^2+\int_I h^2\le C\tau^{\beta-2}.
\]
For $F=\nabla U$, decompose $F=\nabla W+\nu^{-1}\nabla\Rop(P-a)$.
The second term is bounded in every fixed $L^q$, $2\le q<\infty$.
Interpolation of the first between $L^2,L^6$ and
$\|\nabla W\|_\infty\le C\sqrt{g h}$ gives
\begin{align*}
 \|F\|_3^2 &\le C(1+jg), &\|F\|_4^4 &\le C(1+jg^3),\\
 \|F\|_{\frac{18}{5}}^6 &\le C(1+j^2g^4), &\|F\|_{12}^4 &\le C(1+g^3h).
\end{align*}
Also $\|F\|_{\frac{12}{5}}^4\le Cj^3(1+g)$ by $L^2$--$L^6$
interpolation. The explicit tensor in \eqref{r3:cons-acc} gives
$|\mathbb T|\le C(|F|+|F|^2)$. Split
$D_U\mathbb T=T_2+T_{\frac{6}{5}}$, where $T_2$ collects the terms linear
in $\nabla A$ with bounded pressure coefficients. Since
$D_U F=\nabla A-F^2$ (with the indicated index contractions) and
$D_UP=-\gamma P\dv U$,
\[
 |T_2|\le C|\nabla A|,\qquad
 |T_{\frac{6}{5}}|\le C(|F||\nabla A|+|F|^2+|F|^3).
\]
These two pieces enter different spatial dualities. The corresponding
norm bounds, before using time weights, are
\begin{align*}
 \|\mathbb T\|_2^2
 &\le C\bigl(\|F\|_2^2+\|F\|_4^4\bigr),\\
 \|\mathbb T\|_6^2
 &\le C\bigl(\|F\|_6^2+\|F\|_{12}^4\bigr),\\
 \|T_{\frac65}\|_{\frac65}^2
 &\le C\bigl(\|F\|_3^2h^2+
              \|F\|_{\frac{12}{5}}^4+
              \|F\|_{\frac{18}{5}}^6\bigr),\\
 \|T_2\|_2^2&\le C h^2.
\end{align*}
In particular no $L^2$ bound is being asserted for
$F\nabla A$: that product is estimated in $L^{6/5}$.
On the dyadic interval these estimates give
\begin{align*}
 \sup_I\|F\|_3^2 &\le C\tau^{\beta-\frac32},\\
 \sup_I\|\mathbb T\|_2^2+\int_I\|\mathbb T\|_6^2
                  +\int_I\|T_{\frac{6}{5}}\|_{\frac{6}{5}}^2
       &\le C\tau^{2\beta-\frac72}.
\end{align*}
To verify the powers, all integrals in the following display are over
$I$:
\begin{align*}
 \int g^3h
 &\le\sup_Ig^2\left(\int g^2\int h^2\right)^{1/2}
       \le C\tau^{2\beta-7/2},\\
 \int j^2g^4
 &\le\sup_Ij^2\sup_Ig^2\int g^2
       \le C\tau^{3\beta-4},\\
 \int\|F\|_3^2h^2
 &\le\sup_I\|F\|_3^2\int h^2
       \le C\tau^{2\beta-7/2},\\
 \int\|F\|_{12/5}^4
 &\le C\sup_Ij^3\left(\tau+\tau^{1/2}
                                  \left(\int g^2\right)^{1/2}\right)
       \le C\tau^{2\beta-3/2}.
\end{align*}
Since $\tau\le1$ and $3\beta-4\ge2\beta-7/2$ for
$\beta\ge1/2$, these bounds give the displayed estimate.

\medskip
\noindent\emph{Step 2: Estimates on dyadic intervals.}
Choose $s_*\in(\tau/2,\tau)$ with $h(s_*)^2\le C\tau^{\beta-3}$.
Set $f=\|\sqrt r D_UA\|_2$. Testing \eqref{r3:cons-acc} with $D_UA$,
the tensor work is
\[
 -\frac {d}{dt}\int\mathbb T:\nabla A
 +\int(D_U\mathbb T+(\dv U)\mathbb T):\nabla A
 -\int\mathbb T_{ij}\partial_jU_k\partial_kA_i.
\]
The viscous transport error is at most $C\|F\|_3h\|\nabla A\|_6$.
The elliptic equation gives $\|\nabla A\|_6\le C(f+\|\mathbb T\|_6)$:
the $rD_U A$ part is in $L^2$, and the divergence part is estimated
by an order-zero operator. Pair $T_2$ with $\nabla A$ in $L^2$, and
$T_{\frac{6}{5}}$ with it in $L^6$. Young's inequality yields
\[
\begin{aligned}
 &\left(\frac12D(A)+\int\mathbb T:\nabla A\,dx\right)'
       +\frac12f^2\\
 &\qquad\le C\left(h^2+\|\mathbb T\|_6^2
                  +\|T_{\frac{6}{5}}\|_{\frac{6}{5}}^2\right)\\
 &\qquad\quad+C\|F\|_3^2\left(h^2+\|\mathbb T\|_2^2\right).
\end{aligned}
\]
The term $\int_I\|F\|_3^2\|\mathbb T\|_2^2$ is bounded by
$|I|\sup_I\|F\|_3^2\sup_I\|\mathbb T\|_2^2
\le C\tau^{3\beta-4}$. The modified energy need not be positive;
we use at both endpoints the estimate
\[
 \left|\int\mathbb T:\nabla A\,dx\right|
 \le\tfrac14D(A)+C\|\mathbb T\|_2^2.
\]
It follows by integration from $s_*$ that
\begin{align*}
 \sup_{\tau\le s\le2\tau}h(s)^2+
                  \int_\tau^{2\tau}f^2\,ds
 &\le C\bigl(\tau^{\beta-3}
              +\tau^{2\beta-7/2}+\tau^{3\beta-4}\bigr)\\
 &\le C\tau^{\beta-3}.
\end{align*}
The last comparison uses $\beta-1/2>0$ and $2\beta-1>0$.
The elliptic estimate then gives the first assertion of
\eqref{r3:cons-dyad}. This integration uses only already controlled
quantities on its right; it does not presume a bound for
$\sup h$ in the nonlinear error terms.
\medskip
\noindent\emph{Step 3: Estimates away from zero.}
On a compact positive-time interval, the original weighted estimates
bound $j,g$ uniformly and $h$ in $L^2$. Choose a slice in a short
preceding interval at which $h^2$ is bounded by its time average and
repeat the preceding integration. All its right-hand terms are then
integrable, giving the asserted bound for $h$, $f$ and
$\nabla A$ in $L^2L^6$. Finally the set $\{r<1/2\}$ has measure
at most $CE_*$ because $H$ is bounded below there. Splitting
the $L^2$ norm of $A$ on this set and its complement, and using
$\|A\|_6\le C h$, gives
\[
 \|A\|_2^2\le2g^2+CE_*^{2/3}h^2.
\]
This establishes the full $H^1$ estimate without a positive lower
density bound.
\medskip
\noindent\emph{Step 4: Summation over dyadic intervals.}
The interpolation inequality
$\|A\|_\infty\le C\|A\|_6^{\frac{1}{2}}\|\nabla A\|_6^{\frac{1}{2}}$ and
$\|A\|_6\le C h$ imply
\[
 \int_\tau^{2\tau}\sqrt s\,\|A\|_\infty\,ds
 \le C\tau\|h\|_{L^2(\tau,2\tau)}^{\frac{1}{2}}
              \|\nabla A\|_{L^2(\tau,2\tau;L^6)}^{\frac{1}{2}}
 \le C\tau^{\frac{2\beta-1}{4}}.
\]
Summing over $\tau=2^{-k-1}t$ proves the initial estimate.
\end{proof}

\subsection{\texorpdfstring{$H^1$}{H1} continuation}\label{sec:construction}

Small initial energy controls the time integral of the effective
viscous flux on each common local interval. This keeps the density
below a fixed upper bound and allows the local construction to be
restarted at a time selected by the viscous dissipation.

\begin{lemma}[Small-energy continuation in $H^1$]\label{ref-thm:ref}
Given $R\ge1$ and $M_1\ge1$, there is
$\varepsilon_H>0$, depending only on these bounds and the equation
coefficients, with the following property. Positive smooth data with
$r_0\le R$, $\|\nabla U_0\|_2^2\le M_1$ and
$E(0)\le\varepsilon_H$ generate global smooth approximations with
$r\le7R/4$. On every finite interval they satisfy
\eqref{r3:cons-weights} with $\beta=1$, with common constants.
Neither $\varepsilon_H$ nor these constants depend on the lower
density or on higher initial norms.
\end{lemma}
\begin{proof}
Set $K=3R/2$ and $B=(1+K)/2$, so that $1<B<K$.
We first fix the energy ceiling $1$ and construct all local constants
under that ceiling; the small threshold is chosen only afterwards.
Whenever $r(t_0)\le K$, $\|\nabla U(t_0)\|_2^2\le M_1$, and $E(0)\le1$,
splitting at $r=1/2$ bounds $\|U(t_0)\|_{H^1}$ in terms of $M_1$ and
the energy bound. Lemma~\ref{prop:frac-local} at $\beta=1$ gives a
common length $L\le1$ on which $r\le2K$, with estimates measured from
$t_0$. Energy equality for the smooth solution from its original initial time
and $|P-a|^2\le C H(r)$ on $[0,2K]$ give
\[
 \int_{t_0}^{t_0+L}\|G\|_2^2\le CE(0),\qquad
 \int_{t_0}^{t_0+L}(s-t_0)\|\nabla G\|_6^2\,ds\le C.
\]
The homogeneous interpolation inequality
$\|G\|_\infty\le C\|G\|_2^{\frac{1}{4}}\|\nabla G\|_6^{\frac{3}{4}}$
and H\"older with exponents $8,8/3,2$ yield
\[
 \nu^{-1}\int_{t_0}^{t_0+L}\|G\|_\infty
 \le C E(0)^{\frac{1}{8}}
              \left(\int_0^L s^{-3/4}\,ds\right)^{\frac{1}{2}}
 =C_G E(0)^{1/8}=: \eta.
\]
Both $L$ and $C_G$ are now fixed independently of the eventual
smallness threshold and of the approximate lower density.
On $r\ge B$, $(p(r)-a)/\nu\ge c_0=(p(B)-a)/\nu>0$.
Integrate $D_U\log r=-(G+P-a)/\nu$ on each characteristic from its
last crossing of $B$, or from $t_0$ if it stays above $B$. This gives
\[
 \log r(t_0+s)\le\max(\log B+\eta,\ \log K-c_0s+\eta).
\]
Choose first
\[
 \eta_0=\tfrac12\min\left\{\log(7/6),
                           \tfrac12\log(K/B),c_0L/4\right\}>0,
\]
and then take
\[
 \varepsilon_H\le\min\left\{1,(\eta_0/C_G)^8,
                                  mLM_1/4\right\}.
\]
This gives $\eta\le\eta_0$ with a strict margin in each density
inequality.
Then $r\le7R/4$ throughout, and $r\le K$ on the second half.
By the global energy dissipation there is an
$s\in[L/2,3L/4]$ with
$\|\nabla U(t_0+s)\|_2^2\le4E(0)/(mL)\le M_1$.
Restarting on this positive smooth slice
recovers both hypotheses and advances the construction by at least $L/2$.
Every new interval overlaps its predecessor by at least $L/4$. Beyond
the first interval the estimates can therefore be taken at least $L/8$
after the most recent restart used in a bound, using the predecessor on
the first $L/8$. Finitely many intervals cover each finite horizon, so
the required material norms are finite there. The density cap holds on
the entire half-line.
\end{proof}

For the original fractional data, apply Lemma~\ref{prop:frac-local}
with the energy ceiling $1$. This fixes $T_*$ and its constants from
$R_0,M,\beta$ and the equation coefficients. At the fixed time
$s_0=5T_*/8$, that lemma supplies common bounds
\[
 r(s_0)\le R_1,\qquad
 \|\nabla U(s_0)\|_2^2\le M_1,
\]
enlarging $R_1,M_1$ to be at least $1$. Choose
$\varepsilon_0\le\tfrac12\min\{1,\varepsilon_H(R_1,M_1)\}$.
If the original relative energy is at most $\varepsilon_0$, its
convergence under the initial smoothing ensures that all sufficiently
small approximations have energy below
$\min\{1,\varepsilon_H(R_1,M_1)\}$. Discarding finitely many
approximations if necessary, Lemma~\ref{ref-thm:ref} continues each
of them globally from $s_0$. The fractional estimates apply up to
$T_*$ and the continuation estimates apply thereafter, with their
overlap providing bounds on every compact positive-time interval.
Thus \eqref{r3:cons-weights} holds on each finite horizon with the
original $\beta$, and Lemma~\ref{prop:frac-lift} supplies
\eqref{r3:cons-dyad} there. All smallness choices precede the limit
in the approximation parameter.

\subsection{Compactness with rough density}\label{sec:compactness}

We pass to the limit without differentiating the density. The argument
uses local compactness for the velocity and the continuity equation,
then the sign of the effective-flux defect. The initial entropy trace
and the spatial tails are kept in the same argument.

\begin{lemma}[Compactness with bounded density]\label{prop:frac-compact}
Let $(r_j,U_j)$ be the smooth positive approximations constructed above
on a common interval $(0,T)$. Assume that their densities have a common
upper bound and that the energy, the estimates
\eqref{r3:cons-weights}, and the additional estimates of
Lemma~\ref{prop:frac-lift} are uniform in $j$ on the intervals where
they are stated. The initial data are the approximations in
Section~\ref{sec:R5-positive}; in particular, their relative energies
converge to $\mathcal E(d)$.
Then a subsequence converges to a solution
$(r,U)\in\mathcal{H}_{\beta,T}(d)$ with the same density upper bound.
Its distributional material derivative on the whole space satisfies
\eqref{r3:cons-dyad} and belongs to
$L^2_{\rm loc}((0,T);W^{1,6})$. The solution satisfies the energy
equality from time zero.
\end{lemma}

\begin{proof}
Fix a common density bound $R$ and an initial relative-energy bound
$E_*$. All constants in this proof may depend on these bounds and on
the fixed time interval, but not on a positive lower bound for $r_j$.
Write
\[
 P_j=p(r_j),\qquad
 A_j=\partial_tU_j+U_j\cdot\nabla U_j.
\]
On $[0,R]$, both $H(y)$ and
$B(y)=y\log y-y+1$, with $B(0)=1$, are comparable to $|y-1|^2$.
In particular,
\[
 \sup_j\|r_j-1\|_{L^\infty L^2}
 +\sup_j\|P_j-a\|_{L^\infty L^2}<\infty.
\]

\medskip
\noindent\emph{Step 1: Compactness and the conserved initial traces.}
The kinetic energy and the density bound give
$\|r_jU_j\|_{L^\infty L^2}\le C$.
After multiplication by a compactly supported spatial cutoff, the
continuity equation therefore bounds $\partial_t r_j$ in
$L^\infty(0,T;H^{-1})$. The localized densities are uniformly bounded
in $L^2$ on a fixed larger ball, which embeds compactly into
$H^{-1}$ on that ball. Equicontinuity and this compact embedding give,
after a diagonal extraction,
\[
 r_j\longrightarrow r
 \quad\hbox{in }C([0,T];H^{-1}_{\rm loc}).
\]
Here and below the localized norms are taken on fixed bounded sets.
The limit also satisfies $0\le r\le R$ and
$r-1\in L^\infty L^2$.

Lemma~\ref{lem:weighted-mean} and the first time-weighted gradient
bound give
\begin{equation}\label{r3:compact-initial-velocity}
 \sup_j\int_0^\epsilon\|U_j(s)\|_{H^1}^2\,ds
 \le C(\epsilon+\epsilon^\beta),
 \qquad 0<\epsilon\le\min\{1,T\}.
\end{equation}
Thus $U_j$ is bounded in $L^2(0,T;H^1)$.
On every compact interval $I\Subset(0,T)$ the estimates already
proved give
\[
 U_j\in L^\infty(I;H^1),\qquad
 A_j\in L^2(I;H^1),
\]
uniformly. In obtaining the second bound, the unweighted norm follows
from
\[
 \|A_j\|_2^2
 \le 2\|\sqrt{r_j}A_j\|_2^2
       +CE_*^{2/3}\|\nabla A_j\|_2^2.
\]
The effective-flux decomposition gives the additional uniform bound
\[
 \|U_j\|_{L^\infty(I\times\mathbb R^3)}\le C_I,
\]
because
\[
\begin{aligned}
 \|W_j\|_\infty^2
 &\le C\|\nabla W_j\|_2\|\nabla^2W_j\|_2
 \le C(1+\|\nabla U_j\|_2)\|\sqrt{r_j}A_j\|_2,\\
 \|\Rop(P_j-a)\|_\infty
 &\le C\bigl(\|P_j-a\|_2+\|P_j-a\|_\infty\bigr).
\end{aligned}
\]
Consequently,
\[
 \partial_tU_j=A_j-U_j\cdot\nabla U_j
 \quad\hbox{is bounded in }L^2(I;L^2).
\]
Spatial localization, compactness of $H^1$ in $L^2$ on bounded
sets, and time equicontinuity give strong local velocity convergence
on $I$. Estimate~\eqref{r3:compact-initial-velocity} extends it to
the initial time. We may therefore choose one subsequence such that
\[
\begin{aligned}
 U_j&\rightharpoonup U&&\text{in }L^2(0,T;H^1),\\
 U_j&\longrightarrow U&&\text{in }L^2((0,T)\times K)
 \quad\text{for every compact }K.
\end{aligned}
\]
At this stage no strong convergence of the densities is used.
Boundedness of $r_j$ and strong local convergence of $U_j$ identify
the limit of $r_jU_j$ in distributions as $rU$. Hence the continuity
equation passes to the limit with its initial datum $\rho_0$.

For every fixed $\phi\in C_c^\infty(\mathbb R^3;\mathbb R^3)$,
the smooth momentum equations give
\[
 \left|\int r_jU_j(t)\cdot\phi\,dx
             -\int r_{0j}U_{0j}\cdot\phi\,dx\right|
 \le C_\phi(t+\sqrt t).
\]
The convective term is controlled by the kinetic energy, the
relative pressure is bounded on the support of $\phi$, and the
viscous term is estimated in space--time $L^2$. The constant is
uniform in $j$. Since the initial momenta converge on compact tests,
this also fixes the initial momentum trace of the limit.

\medskip
\noindent\emph{Step 2: The sign of the effective-flux defect.}
Set
\[
 G_j=\nu\dv U_j-(P_j-a).
\]
On each $I\Subset(0,T)$, the preceding bounds give
$G_j$ bounded in $L^2(I;H^1)$.
For $\phi\in C_c^\infty(I\times\mathbb R^3)$, choose a spatial
cutoff $\chi$ equal to one near its support. Then
\[
\begin{aligned}
 \left|\int_I\!\int(r_j-r)G_j\phi\,dx\,dt\right|
 &\le
 \|\chi(r_j-r)\|_{C_tH^{-1}}
       \|G_j\phi\|_{L^1_tH^1_x}
 \longrightarrow0.
\end{aligned}
\]
If a bar denotes a weak limit of the indicated functions, the weak
limit of $G_j$ is $\nu\dv U-(\overline{p(r)}-a)$.
Expanding the preceding convergence yields
\begin{equation}\label{r3:cons-cov}
 \nu\left(\overline{r\,\dv U}-r\,\dv U\right)
 =\overline{rp(r)}-r\,\overline{p(r)}\ge0
 \quad\hbox{on }(0,T)\times\mathbb R^3.
\end{equation}
To justify the sign, let $\lambda_{t,x}$ be a Young measure
generated by $r_j$, supported in $[0,R]$. Its barycenter is $r$,
and the covariance on the right is
\[
 \frac12\int_{[0,R]^2}
        (y-y')\bigl(p(y)-p(y')\bigr)\,
        d\lambda_{t,x}(y)\,d\lambda_{t,x}(y')\ge0.
\]
The identification uses strong compactness of the density in
$H^{-1}_{\rm loc}$ and spatial $H^1$ bounds for the flux; it does
not require time compactness of $G_j$.

\medskip
\noindent\emph{Step 3: Renormalization with the initial entropy trace.}
Extend $r$ by $\rho_0$ and $U$ by zero for negative times, using
the distributional initial trace from Step~1. The DiPerna--Lions
commutator lemma~\cite{DiPernaLions1989} applies locally since
$r$ is bounded and $U\in L^1W^{1,1}_{\rm loc}$. In particular,
$\dv(Ur_\epsilon)-[\dv(rU)]_\epsilon\to0$ in $L^1_{\rm loc}$ for
spatial mollifications of $r$. Renormalization across the join
therefore gives the prescribed initial value for each renormalizer.

For fixed $\delta>0$, apply the chain rule to
\[
 B_\delta(y)
 =(y+\delta)\log\frac{y+\delta}{1+\delta}-(y-1),
\]
extended above $R$ with compactly supported derivative.
First let $\epsilon\downarrow0$. On $[0,R]$,
\[
\begin{aligned}
 B_\delta(y)&\longrightarrow B(y),\\
 yB_\delta'(y)-B_\delta(y)
 &=y-1-\delta\log\frac{y+\delta}{1+\delta}
   \longrightarrow y-1
\end{aligned}
\]
uniformly as $\delta\downarrow0$.
Passing to this second limit locally gives
\[
 \partial_tB(r)+\dv(B(r)U)=-(r-1)\dv U
\]
with the initial term $B(\rho_0)$.
The same commutator proof gives all the renormalized equations
required in Definition~\ref{def:LF}.

The smooth approximate entropy equations have the corresponding
source $(r_j-1)\dv U_j$. Their source terms cannot acquire an
initial atom, because
\begin{equation}\label{r3:entropy-initial-strip}
 \int_0^\epsilon\!\int
       |(r_j-1)\dv U_j|\,dx\,dt
 \le C\sqrt\epsilon\,
       \|\nabla U_j\|_{L^2((0,\epsilon)\times\mathbb R^3)}
 \le C\sqrt\epsilon.
\end{equation}
The initial entropy converges in $L^1$ on compact sets, since
$r_{0j}\to\rho_0$ in $L^2$ and $B$ is continuous on the common
bounded density range. Strong local convergence of $U_j$ identifies
the weak entropy flux as $\overline{B(r)}U$.
Subtracting the limiting and renormalized equations therefore gives
\begin{equation}\label{r3:entropy-defect}
\begin{gathered}
 \partial_tD_B+\dv(D_BU)=-Q_B,
 \qquad D_B|_{t=0}=0,\\
 D_B=\overline{B(r)}-B(r)\ge0,
 \qquad
 Q_B=\overline{r\,\dv U}-r\,\dv U\ge0.
\end{gathered}
\end{equation}
The last sign is supplied by~\eqref{r3:cons-cov}.
The weak limits defining the source are locally square integrable;
the uniform global $L^1$ estimate used in
\eqref{r3:entropy-initial-strip}, also on any finite time interval,
gives $Q_B\in L^1((0,T)\times\mathbb R^3)$.

Since $B(y)\le CH(y)$ on $[0,R]$, one has
$D_B\in L^\infty(0,T;L^1\cap L^\infty)$.
In particular $D_B\in L^\infty L^2$, so
$D_BU\in L^1((0,T)\times\mathbb R^3)$ by the global
$L^2_tL^2_x$ bound for $U$.
Let $\chi_N$ be a nonnegative cutoff equal to one on $B_N$,
supported in $B_{2N}$, and satisfying $|\nabla\chi_N|\le C/N$.
Equation~\eqref{r3:entropy-defect}, including its zero initial term,
gives for almost every $t$
\[
 \int D_B(t)\chi_N\,dx
 +\int_0^t\!\int Q_B\chi_N\,dx\,ds
 =\int_0^t\!\int D_BU\cdot\nabla\chi_N\,dx\,ds.
\]
The right-hand side tends to zero in absolute value as $N\to\infty$.
Both terms on the left are nonnegative. It follows that $D_B=0$
almost everywhere. Strict convexity of $B$ on $[0,R]$ forces
$\lambda_{t,x}$ to be a point mass. Consequently, after extraction,
\[
\begin{gathered}
 r_j\longrightarrow r\quad\hbox{almost everywhere},\\
 r_j\longrightarrow r,\qquad p(r_j)\longrightarrow p(r)
 \quad\hbox{in }L^q_{\rm loc}((0,T)\times\mathbb R^3),
 \qquad 1\le q<\infty.
\end{gathered}
\]
No $L^1$ bound for $r_j-1$ or $r-1$ is used.

\medskip
\noindent\emph{Step 4: The weak equations and the unweighted acceleration.}
Boundedness and almost everywhere convergence of the densities,
together with the strong local velocity convergence, give
\[
 r_jU_j\longrightarrow rU\quad\hbox{in }L^2_{\rm loc},
 \qquad
 r_jU_j\otimes U_j\longrightarrow rU\otimes U
       \quad\hbox{in }L^1_{\rm loc}.
\]
For example, subtract the two velocities in the quadratic term
first, using the uniform density bound, and then apply dominated
convergence to $(r_j-r)U\otimes U$.
The momentum equation now passes to the limit with pressure $p(r)$
and with the initial term fixed in Step~1.

On a positive-time compact interval, extract weak limits of $A_j$
in $L^2H^1$ and in $L^2W^{1,6}$ using
Lemma~\ref{prop:frac-lift}. They coincide as distributions.
For each compactly supported smooth vector test $\phi$,
\[
 \int A_j\cdot\phi
 =-\int U_j\cdot\partial_t\phi
       +\int(U_j\cdot\nabla U_j)\cdot\phi
 \longrightarrow
 -\int U\cdot\partial_t\phi
       +\int(U\cdot\nabla U)\cdot\phi.
\]
The last passage uses a strong $L^2$ factor and a weak $L^2$
factor on the support of $\phi$. Thus the common weak limit is
\[
 A=\partial_tU+U\cdot\nabla U
\]
on the whole space, including vacuum. This identification precedes
any multiplication by $r$ and requires no division by the density.
Since $r_j\phi\to r\phi$ and
$\sqrt{r_j}\phi\to\sqrt r\phi$ strongly in $L^2$ on compact
cylinders, the weak limits of $r_jA_j$ and $\sqrt{r_j}A_j$ are
$rA$ and $\sqrt rA$, respectively. Passing to the material equation
therefore yields
\[
 rA=\LL U-\nabla p(r).
\]

Weak lower semicontinuity gives the time-weighted gradient and
acceleration estimates, including the weighted essential suprema.
For the latter, take weak-star limits in $L^\infty_tL^2_x$ and
identify them on positive-time compact cylinders as above.
The low-density estimate also gives
\[
 \int_0^T t^{2-\beta}\|A\|_2^2\,dt
 \le C_T\int_0^T t^{1-\beta}\|\sqrt rA\|_2^2\,dt
       +CE_*^{2/3}\int_0^T t^{2-\beta}\|\nabla A\|_2^2\,dt.
\]
This supplies the unweighted $H^1$ term in
Definition~\ref{def:fractional}. The first dyadic estimate in
\eqref{r3:cons-dyad} passes by weak lower semicontinuity; its second
estimate follows for the limit by the same Sobolev interpolation
and dyadic summation as in Lemma~\ref{prop:frac-lift}.

\medskip
\noindent\emph{Step 5: The energy inequality and equality.}
The preceding strong convergences allow a further diagonal
extraction such that, for almost every time, the densities converge
almost everywhere in space and the weighted velocities converge
strongly on each bounded spatial set.
Fatou's lemma, exhaustion of space, and weak lower semicontinuity
of the integrated viscous form yield
\[
 \mathcal E(r(t),rU(t))+\int_0^tD(U)\,ds
 \le\liminf_j\left(
        \mathcal E(r_j(t),r_jU_j(t))+\int_0^tD(U_j)\,ds\right)
 =\mathcal E(d).
\]
Here the coercive form is
$D(U)=\mu\|\curl U\|_2^2+\nu\|\dv U\|_2^2$; pointwise
nonnegativity of $T(U):\nabla U$ is not required.
Together with the weak and renormalized equations, this proves
$(r,U)\in\LF_T(d)$. Lemma~\ref{lem:preparation} now gives the
strong initial traces of the energy coordinates and
$\mathcal E(t)\to\mathcal E(d)$ along admissible times.

The limit satisfies the assumptions of Lemma~\ref{lem:fractional-ref},
which supplies the energy equality from time zero and continuous
energy representatives on each finite interval. This completes
both the compactness and the trace assertions.

\end{proof}

\subsection{Flow map}\label{sec:ref}

The velocity modulus and compression estimates in the proof of
Lemma~\ref{lem:fractional-ref} are uniform for the approximations.
In particular, the integral of their velocity suprema has a common
modulus at zero, and $\int_0^T\sqrt{g_jh_j}$ is uniformly absolutely
continuous on finite intervals by the fractional estimates. Strong
local $L^2$ convergence of $U_j$ and the common spatial modulus give
$U_j\to U$ in $L^1_tC^0_{\rm loc}$: the spatial smoothing error at
scale $d$ is bounded by
$Cd\int_0^T\sqrt{g_jh_j}+CTd\log(e+1/d)$.

Osgood's inequality and the uniform displacement bounds give locally
uniform convergence, after extraction, of the forward and backward
characteristics; the velocity convergence identifies the limiting
integral equations, whose solutions are unique. The Jacobian bounds
$\exp(\int_0^T\|\dv U_j\|_\infty)$ pass to both maps. Since the
preimages of compact sets stay in a common compact set, passage in
the smooth transport identity gives
$r(t)\,dx=Y(t,\cdot)_\#(\rho_0\,dx)$.

\subsection{Global construction}\label{piA:closure}

\begin{proof}[Proof of Proposition~\ref{piA:supply}]
The initial approximations converge in relative energy and in the
prescribed velocity-lift norm. Lemmas~\ref{prop:frac-local}
and~\ref{prop:frac-lift} give a common local interval and the required
time-weighted and additional material estimates, independently of the
lower density bounds. Lemma~\ref{prop:frac-compact} identifies a
finite-energy weak limit with the prescribed initial density and
momentum and the energy equality from time zero.

For sufficiently small initial relative energy, the uniform gradient
bound at a positive time in the initial interval permits the
continuation of Lemma~\ref{ref-thm:ref}. The same smooth
approximations then exist globally with one upper density bound.
Apply Lemma~\ref{prop:frac-compact} on successive integer time
intervals and use a diagonal subsequence. The resulting solution
satisfies the fractional estimates near zero and the continued
estimates on every finite interval. This proves the local and global
assertions of Proposition~\ref{piA:supply}.
\end{proof}

\section{Stability}\label{r3:stability}\label{sec:perturb}

The comparison also controls perturbations of the initial momentum
with the density fixed. The common initial mass remains completely
matched, while the initial kinetic discrepancy tends to zero.
We first obtain convergence of the comparison quantities and then
recover convergence in the physical energy coordinates.

\subsection{Initial-data stability}
For the normalized far field set $e(y)=\operatorname{sgn}(y-1)\sqrt{H(y)}$
and $k(d)=m/\sqrt{\rho}$, with value zero on vacuum. Both are $L^2$
coordinates for relative energy. The sign of $e$ records on which side
of the far-field density the state lies.

\begin{theorem}[Perturbation of the initial momentum]\label{prop:Sbeta-fixed}
Fix the physical coefficients, a finite $T$, and initial data
$d=(\rho_0,m_0)$. Let $(r,U)\in\mathcal{H}_{\beta,T}(d)$ satisfy the
additional material estimates on $(0,T)$ and the energy equality
from time zero. Let $d_i=(\rho_0,m_i)$ have finite relative energy
with $\|k(d_i)-k(d)\|_2\to0$.
For every choice $(\varrho_i,v_i)\in\LF_T(d_i)$,
\[
\begin{aligned}
 &\|e(\varrho_i)-e(r)\|_{L^\infty L^2}
 +\|\sqrt{\varrho_i}v_i-\sqrt r\,U\|_{L^\infty L^2}\\
 &\hspace{35mm}+\|v_i-U\|_{L^2H^1}\longrightarrow0.
\end{aligned}
\]
In particular $\|\varrho_i^{\gamma/2}-r^{\gamma/2}\|_{L^\infty_tL^2_x}\to0$.
The finite-energy assumption on $d_i$ permits momentum perturbations
without a uniformly bounded $H^\beta$ velocity lift.
\end{theorem}
\begin{proof}
\medskip
\noindent\emph{Step 1: Convergence of the comparison quantities.}
For every $i$, couple the entire common initial mass;
thus $\ell_i(0)=0$ even for nonzero initial momentum error.
The energies $\mathcal E(d_i)$ tend to $\mathcal E(d)$ and give uniform
bounds. Intersect the admissible time sets for the countable family.
Lemma~\ref{r3:anchor} gives
$\lim_{\tau\downarrow0}\limsup_i b_{i,\tau}=0$ on these times.
The fixed-coefficient inequality of Corollary~\ref{piJ:interval}
has a common integrable majorant on every $(0,T')$, $T'<T$.
Indeed the absolute displacements and losses are bounded in terms of
uniform energy, dissipation and the fixed reference, and the bound
$C_*$ for the comparison quantities follows from the initial estimates
and the positive-time bounds. Osgood's integral criterion~\cite{Bihari1956}, first
taking $\limsup_i$ at fixed $\tau$ and then sending $\tau$ to zero,
therefore yields, on each $I\Subset(0,T)$,
\[
 \mathop{\rm ess\,sup}_{I}(E_{c,i}+Y_{\beta,i}+\ell_i)
 \longrightarrow0,\qquad
 \Delta_i(b)\longrightarrow0\quad (0<b<T).
\]
For the second assertion, choose the terminal time beyond $b$.
In particular, $\delta_{2,i}$, $\delta_{3,i}$ and $\chi_{2,i}$
tend to zero uniformly on common times in $I$. The potential estimate gives
$\|c_i\|_2\le C\chi_{2,i}$ and $\nabla c_i$ is uniformly bounded
in each fixed $L^p$, $p>3$, since $q_i-P$ is bounded in $L^2\cap
L^\infty$. Ball averaging as in Lemma~\ref{lem:q-endpoints} gives
$\|c_i\|_\infty\to0$ there. The weighted $L^2$ bound for $z_i$,
the vanishing of $\int_I D(z_i)$, and the uniform finite volume
of $\{\varrho_i<1/2\}$ imply $z_i\to0$ in $L^2(I;H^1)$.
Consequently $v_i\to U$ in $L^2(I;L^2)$. The physical gradients
$\nabla v_i$ are uniformly bounded in $L^2((0,T)\times\mathbb R^3)$.
Interior distributional identification implies
$\nabla v_i\rightharpoonup\nabla U$ in this whole Hilbert space.

\medskip
\noindent\emph{Step 2: The conserved variables at the endpoints.}
We identify the conserved variables along arbitrary sequences of
admissible time slices.
For $\phi\in C_c^\infty$ the difference between the two marked
density pairings is bounded by $C\delta_{2,i}\|\nabla\phi\|_2$
by the two-point Sobolev estimate. The two complementary pieces are bounded by
$2\ell_i\|\phi\|_\infty$. Thus $\varrho_i-r\to0$ on fixed smooth
tests uniformly on $I$. For the momentum, decompose $v_i=z_i+c_i+U$.
The first two errors on a compact test tend to zero by Cauchy--Schwarz
and $K_{z,i}\to0$, $\|c_i\|_\infty\to0$, and the uniform local mass
bound from the relative energy. To compare $\varrho_i U$ with $rU$,
approximate $U(s)\phi$ uniformly by smooth compactly supported fields
on $I$. The family of such products is compact in $C^0$ by
Lemma~\ref{lem:q-endpoints}, so a finite approximation suffices.
Hence both conserved variables converge on compact tests uniformly
on every interior interval.

For any fixed compact smooth spatial test, the continuity equation
bounds the increment of its mass pairing by $C_\phi|t-s|$ by
Cauchy--Schwarz and the local mass bound. The momentum equation gives
$C_\phi(|t-s|+|t-s|^{\frac{1}{2}})$ using the $L^\infty_tL^1_x$ convective
flux, the locally integrable relative pressure with uniform slice
bounds, and the $L^2_{t,x}$ viscous stress. These bounds extend the
distributional convergence to sequences of common times $t_i\to
s\in[0,T]$, with limit $(r,rU)(s)$ in the trace sense.

Lemma~\ref{lem:fractional-ref} gives strong continuity of the two
reference energy coordinates up to $T$. Thus the limiting traces
satisfy $\mathcal E(r(s),rU(s))=\mathcal E(d)-\int_0^sD(U)$ also at
$s=T$. At $s=0$ use Lemma~\ref{lem:preparation}.

\medskip
\noindent\emph{Step 3: Recovery of the physical energy.}
For $t_i\to s>0$, fix $b<s$. The anchored inequality and weak lower
semicontinuity of the physical dissipation on $(0,b)$ yield
\[
 \limsup_i\mathcal E_i(t_i)\le \mathcal E(d)-\int_0^b D(U).
\]
Taking $b\uparrow s$ gives the upper bound $\mathcal E(r(s),rU(s))$.
For $s=0$ the original anchored inequality gives the same upper bound
directly. On the other hand distributional convergence of the conserved
variables gives separate lower bounds for the kinetic perspective and
for the convex relative internal energy. These follow by local
lower semicontinuity and exhaustion applied to nonnegative integrands.
Consequently each energy integral converges to its reference value.

Convergence of the energy integrals also controls their spatial
tails. We give the argument for both energy coordinates. The measures $H(\varrho_i(t_i))dx$
have local weak limits dominating $H(r(s))dx$ by convexity. Convergence
of their full integrals forces equality, and hence no missing energy
at infinity. On bounded sets the density sequences are bounded in
$L^\gamma$ and their local Young measures have barycenter $r(s)$.
Strict Jensen for $H$, together with equality of the limiting measures,
forces each such Young measure to be a point mass. This gives density
convergence in measure locally and identifies the weak $L^2$ limit of
$e(\varrho_i(t_i))$ as $e(r(s))$. Convergence of its norm gives
strong $L^2$ convergence on all of space. Similarly
$\sqrt{\varrho_i(t_i)}\to\sqrt{r(s)}$ in local $L^2$ by the local
$L^\gamma$ bound and $\gamma>1$. If $k'$ is a weak $L^2$ limit of
the kinetic coordinates, multiplication on compact tests gives
$\sqrt{r(s)}\,k'=(rU)(s)$. The kinetic norm convergence forces
$k'=0$ on vacuum and gives strong $L^2$ convergence also for the
kinetic coordinates, using the initial data convention when $s=0$.
This argument applies to every sequence of common times. Compactness
of $[0,T]$ and continuity of the reference coordinates prove the two
essential supremum assertions. Finally $y^{\gamma/2}-1$ is a continuous
function of $e(y)$, vanishes at $e=0$, and has absolute value at most
$C|e(y)|$ for $y\ge0$, by its behavior at $0,1$ and infinity.
The induced map is continuous in $L^2$ by uniform integrability and
tightness of a strongly convergent squared $L^2$ sequence. Applying
this to the same time slices proves the stated power convergence.

\medskip
\noindent\emph{Step 4: Strong velocity convergence.}
Choose common times $t_i>T-1/i$ with $\int_{t_i}^T D(v_i)\le1/i$,
which exist by integrability for each individual solution. The anchored
inequality and terminal energy convergence then give
\[
 \limsup_i\int_0^T D(v_i)\le\mathcal E(d)-\mathcal E(r(T),rU(T))
   =\int_0^T D(U).
\]
Weak convergence of the gradients and the positive quadratic norm
from the viscous form imply strong gradient convergence. On either
edge interval $J$ the low-density set estimate gives
$\int_J\|v_i\|_2^2\le C|J|+C\int_J\|\nabla v_i\|_2^2$, and likewise
for $U$. Strong convergence of the gradients makes these bounds tend
to zero as the edge lengths tend to zero, after taking $\limsup_i$.
Together with the interior $L^2_tL^2_x$ convergence this proves the
full velocity assertion.
\end{proof}

\subsection{Perturbations of the initial density}

The fixed-density hypothesis has a specific role in the construction
of the coupling. Relative-energy convergence alone does not guarantee
a finite quadratic displacement between distinct initial densities.
The following example records this limitation of the present argument.
Take the equilibrium reference density one and
zero initial momenta. Let
$\rho_{0,i}(x)=1+\epsilon_i(1+|x|^2)^{-1}$, $0<\epsilon_i\downarrow0$.
These bounded smooth densities converge to the reference in the
relative-energy coordinate, since $(1+|x|^2)^{-1}\in L^2(\mathbb R^3)$.
Their excess mass is infinite. The excess is also outside
$\dot H^{-1}$ for every $i$. Indeed take a fixed nonzero nonnegative
smooth test $\phi$ supported in $1<|x|<2$, and
$\phi_R(x)=R^{-1/2}\phi(x/R)$. Its gradient $L^2$ norm is constant
whereas the excess pairing is bounded below by
$c\epsilon_iR^{\frac{1}{2}}$ for $R\ge1$. If a coupling of the two full
initial marginals had finite quadratic displacement, the two-point
Sobolev estimate with their bounded marginal densities would give
\[
 \left|\int(\rho_{0,i}-1)\phi_R\,dx\right|
 \le C\left(\int|X-Y|^2\,d\eta\right)^{\frac{1}{2}}\|\nabla\phi_R\|_2,
\]
a contradiction. Removing complementary masses of finite size would
add at most their total size times $\|\phi_R\|_\infty$, which tends
to zero, and does not remove this obstruction. The example concerns the initial
coupling, and does not imply failure
of stability for the equations. It shows that extending the preceding
proof to arbitrary density perturbations in the relative-energy
topology requires another initial matching argument. Perturbations
of the coefficients and of an artificial pressure likewise fall
outside the fixed-coefficient assertion proved here.

\section{Further results and applications}\label{sec:examples}\label{app:R3applications}

We first establish comparison when both densities are bounded, using
only the estimates in Definition~\ref{def:fractional}. This identifies
every Hoff-type weak solution with the local construction of
Appendix~\ref{sec:fractional} and transfers the higher material
estimates required in Proposition~\ref{prop:R3-direct-enhanced}.
We then characterize the initial velocity on vacuum for $H^1$ data
and explain the relation to classical weak--strong uniqueness.

\subsection{Comparison with bounded densities}\label{sec:frac-bounded}

The additional material estimates are needed in the full comparison to
test the regular velocity component against the complementary
momentum. If both densities are bounded, the entire mass remains
marked and this term is absent.

\begin{lemma}[Bounded-density comparison]\label{prop:frac-bounded}
Suppose $(r,U)\in\mathcal{H}_{\beta,T}(d)$ and $(\varrho,v)\in\LF_T(d)$
with $\varrho\in L^\infty((0,T)\times\mathbb R^3)$. Then
$\varrho=r$ and $v=U$ almost everywhere on $(0,T)\times\mathbb R^3$.
\end{lemma}
\begin{proof}
\medskip
\noindent\emph{Step 1: Weak tests and the relative energy.}
Fix $T'<T$. Choose the initial threshold above both density bounds and
take $M_0,K_{\rm sat},K$ as in Lemma~\ref{lem:matched-sources}, increasing them
accordingly. The graph marginals give $e^L=S$ and $L<\log M_0$ for
almost every path and almost every time. Path continuity and the strict
gap to the threshold extend the upper bound to every time. Thus
$\theta=1$, $\ell=k=\kappa=\pi_E=\Pi=0$, $\varrho_{\rm w}=\varrho$,
$b=R^{\gamma-1}$ and $y_X=S^{\gamma-1}$. The quadratic and cubic
displacements and the finite complement $\widehat B$ are those already
constructed; in particular $\mathcal P_c\ge0$. Put
$E=K_z/2+H_c$ and keep $\Delta,Y_\beta,Z$ with this choice of energy.

By the pressure transport equation and the basic estimates in
Lemma~\ref{lem:q-endpoints}, on each $[\tau,t]\subset(0,T')$ the
corrected velocity is continuous into $L^2\cap C_b$, with time
derivative in $L^2L^2$ and gradient in $L^2(L^2\cap L^3)$.
Here $\|c\|_j\le C\delta_j$ for $j=2,3$ and the only compression
source is $F_U$. Since the full competing density is bounded,
$\varrho v\in L^\infty L^2$, $\varrho v\otimes v\in L^2L^{\frac{3}{2}}$
and $p(\varrho)-a\in L^\infty L^2$. For the flux use
$\sqrt\varrho v\in L^\infty L^2\cap L^2L^6$.
Consequently the momentum equation can be tested with the common spatial
mollifications $\widetilde U_j$ and mass with $|\widetilde U_j|^2/2$.
At fixed $j$, use time smoothing, then the spatial cutoff of the
proof of Corollary~\ref{piJ:interval}. The stress and centered pressure
cutoff errors are bounded by $C R^{-1}\|\widetilde U_j\|_{L^2_t L^2_x}$;
the momentum flux error uses its $L^1$ norm and the bounded test.
The square-test error uses $\varrho v\in L^\infty L^2$ and
$|\widetilde U_j|^2\in L^\infty L^2$. All disappear as $R\to\infty$.
Strong convergence of the test derivatives in the spaces above, uniform
endpoint convergence in $L^2\cap C_b$, and bounded $\varrho$ now pass
every term to the limit. For example the time term in the square test
uses $L^2$ for both velocity and time derivative. The convection term
uses $\varrho v\,\widetilde U_j\in L^2L^{\frac{3}{2}}$, by
$\varrho v\in L^\infty L^2$ and $\widetilde U_j\in L^2L^6$.
No term involving a material derivative paired against complementary
momentum arises.

In the resulting cross-term identity, subtract the evolution of
$\widehat B$ in Proposition~\ref{lem:relative-pressure} and polarize viscosity
using $\LL\widetilde U=rA+\nabla(q-a)$. Adding the original energy
inequality with its slack at $\tau$ gives
\begin{align*}
 &E(t)+\int_\tau^t\left(D+\frac{\mathcal P_c}{\nu}\right)\,ds\\
 &\quad\le E(\tau)+B^{\rm slack}(\tau)
   +\int_\tau^t\langle(r-\varrho)A,z\rangle\,ds\\
 &\qquad-\int_\tau^t\!\int
          \varrho z\cdot(D_v\widetilde U-A)\,dx\,ds\\
 &\qquad-(\gamma-1)\int_\tau^t\E[F_c(\dv U)(Y)]\,ds\\
 &\qquad-\frac a\nu\int_\tau^t
       \E[(y_X-b)(G(X)-G(Y))]\,ds.
\end{align*}
Indeed $p(\varrho)-q=a\varrho\,\E[y_X-b\mid X]$; substituting the two
effective flux identities in the pressure work gives the two displayed
flux terms and $-\mathcal P_c/\nu$ before moving the production to the
left. All integrals are finite by the relative-pressure estimates.

\medskip
\noindent\emph{Step 2: Comparison estimates.}
Lemma~\ref{prop:frac-inertia} bounds the first force by
$C\delta_3 h\sqrt D$. The material identity in the proof of
Lemma~\ref{lem:R2-prefix} uses only $W,V$, the pressure equations
and the two homogeneous potential bounds. Its $z\cdot\nabla W$
term is bounded by $CL_0 K_z$ in the kinetic pairing; the remaining terms
are bounded by
\[
 C\sqrt{K_z}\,[L_0(\delta_2+\delta_3)+\sqrt{K_z}+\sqrt D].
\]
More explicitly the two parts of the Hodge identity pair $c\in L^2$
against $\nabla W\in L^\infty$ and $c\in L^3$ against
$\nabla V,\nabla V_r\in L^6$. The transport projection of $qz$ is in
$L^2$ by $q^2\le C\varrho$, while $z\cdot\nabla\Rop(q-a)$ is in $L^2$
by homogeneous Sobolev. The remaining difference of compression
potentials is bounded by $C\|\dv U\|_\infty\delta_2$. The last two energy terms
are bounded by $CL_0 H_c+C\sqrt{H_c}\delta_3 h$, by the
$L^2(d\eta)$ bound on $y_X-b$ and the two-point estimate for $G$.
Young's inequality absorbs a fraction of $D$. Since
$\delta_j^2\le s^{2-\beta}Z(s)$, the remainder is bounded by
$C_{T'}(1+L_0+s^{2-\beta}h^2)Z(s)$.
Combining the energy inequality with Lemma~\ref{prop:frac-displacement},
taking the terminal and intermediate suprema as in
Corollary~\ref{piJ:interval} and absorbing the small coefficient of the integrated dissipation,
gives
\[
 Z(t)\le C b_\tau+C\int_\tau^t
 (1+L_0+s^{2-\beta}h^2+k_X(s))\Psi(Z(s))\,ds,
\]
where $k_X$ is the coefficient in Lemma~\ref{prop:frac-displacement}.
All these coefficients are integrable from zero under the basic
material estimates. This deduction uses only the displayed bounded-density tests.

\medskip
\noindent\emph{Step 3: The initial trace and identification.}
We have $\Delta(\tau),Y_\beta(\tau)\to0$ by integrability
and the two absolute displacement bounds. The internal part has
zero trace by Proposition~\ref{lem:relative-pressure} and Lemma~\ref{lem:preparation}.
For $\phi\in C_c^\infty$ insert $\phi(X),\phi(Y),U(Y)$ between $v(X)$ and
$U(X)$. The squared error between the two smooth test values is bounded by
$\|\nabla\phi\|_\infty^2\delta_2^2$, and that between $U(Y)$ and $U(X)$
is bounded by $C\delta_3^2\|\nabla U\|_6^2\le C(s^{\frac{3}{2}}+s^{\beta-\frac12})$.
The other two integrals tend to the common initial
$\int\rho_0|u_0-\phi|^2$ by the strong energy traces and compact tests.
Density of smooth fields in $L^2(\rho_0\,dx)$ and
$\int\varrho|c|^2\le\|\varrho\|_\infty\|c\|_2^2\to0$ give $K_z\to0$.
The initial energy trace also gives $B^{\rm slack}(\tau)\to0$.
These estimates, and the positive-time bounds, bound $Z$ uniformly on
the comparison horizon, as required in the displacement inequality.
Osgood's criterion~\cite{Bihari1956} gives $\Delta(t)=\delta_2(t)=\delta_3(t)=0$ at
common times. The marginals coincide, $q=P$, and $\nabla(v-U)=0$.
The $L^6$ representative gives equality of the velocities on the
whole space. Let $T'\uparrow T$.
\end{proof}

\subsection{Material regularity}

We now apply the bounded-density comparison with a locally constructed
solution as the reference. Equality of the velocity fields on the whole
space identifies their distributional material derivatives, including
on vacuum.

\begin{proposition}[Material estimates]\label{prop:frac-identify}
Every $(r,U)\in\mathcal{H}_{\beta,T}(d)$ satisfies
\[
 A\in L^2_{\rm loc}((0,T);W^{1,6})
\]
and the initial time estimate~\eqref{eq:enhanced}.
\end{proposition}
\begin{proof}
\medskip
\noindent\emph{Step 1: Identification on the initial interval.}
Use the local part of Proposition~\ref{piA:supply} at the prescribed
initial density and an $H^\beta$ lift of its momentum. Its positive
lifespan depends on the indicated data bounds and the relative energy.
Lemmas~\ref{prop:frac-lift} and~\ref{prop:frac-compact} give a solution with the additional material estimates on this interval,
with the same data. Use it as the reference and
the given solution as the bounded-density competitor in
Lemma~\ref{prop:frac-bounded}. The solutions agree, hence their
distributional material derivatives agree also on vacuum. This transfers
the higher estimates near zero.

\medskip
\noindent\emph{Step 2: Identification at positive times.}
Choose $b>0$ strictly inside the common interval.
On $[b,T)$ the density and the $H^1$ norm of $U$ are uniformly bounded
by the time-weighted estimates, the kinetic energy and Lemma~\ref{lem:weighted-mean}.
The local construction with exponent one then gives a length $L>0$
independent of the restart slice in $[b,T)$. Time cutoffs in the mass,
momentum and renormalized equations give the initial data at almost
every such slice, simultaneously for all compact tests by density.
For the renormalizers use a countable family dense in $C^1$ on the
common density range. The energy equality of Lemma~\ref{lem:fractional-ref}
gives the anchored inequality from each selected slice. Its restriction
is thus a bounded-density finite-energy competitor. The new constructed
solution is the reference, with initial lift $U$ at that slice.
Lemma~\ref{prop:frac-bounded} identifies the two as far as both exist.

Shrink $L$ so that the first identified interval extends past $b+L$.
If identification has reached $b_j\ge b+L$ with $b_j<T$, take an
admissible slice in $(b_j-L/4,b_j-L/8)$ and use its local construction.
The portion from $b_j$ to $\min(b_j+L/4,T)$ lies between ages $L/8$
and $L/2$ of that construction. Its positive-time higher estimates
hold through the end of this portion, with no singular restart weight.
Finitely many steps cover $[b,T)$ for finite $T$. In particular
$A\in L^2_{\rm loc}((0,T);W^{1,6})$, and the integral in
\eqref{eq:enhanced} away from zero is finite by Sobolev embedding.
Together with the initial power bound this proves \eqref{eq:enhanced}
on its entire stated range, enlarging the constant on intervals bounded
away from zero.
\end{proof}

\begin{theorem}[Comparison for Hoff-type data]\label{th:R2-direct}
Assume $\mu>0$ and $\nu=2\mu+\lambda>0$.
For the same equation coefficients and common initial data $d$, if
$(r,U)\in\mathcal{H}_{\beta,T}(d)$ then every $(\varrho,v)\in\LF_T(d)$ equals
$(r,U)$ almost everywhere on $(0,T)\times\mathbb R^3$.
\end{theorem}
\begin{proof}
Proposition~\ref{prop:frac-identify} verifies the two additional material bounds on
the reference. Proposition~\ref{prop:R3-direct-enhanced} then applies
with the competing solution in its natural finite-relative-energy class.
\end{proof}

\subsection{Initial velocity on vacuum}
\label{app:min-trace}

The initial density and momentum prescribe the velocity on positive
density. For $\beta=1$, the viscous dissipation also selects
its trace on initial vacuum. Write
\[
 \mathfrak b(u,w)=\mu\int\nabla u:\nabla w+
                  (\nu-\mu)\int\dv u\,\dv w,\qquad D(u)=\mathfrak b(u,u).
\]
Here the homogeneous velocity space is represented by functions in $L^6$.

\begin{proposition}[Initial velocity trace]
\label{lem:initial-velocity-trace}
Suppose a bounded-density Hoff-type weak solution $(r,U)$ with $\beta=1$ has
initial data $d=(\rho_0,m_0)$ admitting an $H^1$ lift. Then $U$ has
a representative in
$C([0,T);H^1(\mathbb R^3))$, with initial value the unique minimizer of
$D(w)$ over
\[
 \mathcal V_0=\{w\in\dot H^1(\mathbb R^3)\cap L^6:
                         \rho_0 w=m_0\}.
\]
For the solution constructed with the minimizing lift, the assertion
holds directly, before any comparison.
\end{proposition}
\begin{proof}
\medskip
\noindent\emph{Step 1: Minimization and the constructed solution.}
The constraint is weakly closed in $\dot H^1$, by the $L^6$ embedding
and distributional testing. This affine space is nonempty, and $D$ is
an equivalent squared Hilbert norm there in the ambient homogeneous
space, since its symbol is bounded below by
$\min(\mu,\nu)|\xi|^2$. Projection gives a unique minimizer $w_0$.
It satisfies $\mathfrak b(w_0,z)=0$ for every direction with
$\rho_0z=0$. All lifts in $\mathcal V_0$ belong to $H^1$: their difference
from the given $H^1$ lift vanishes outside the initial vacuum set, whose
volume is finite by relative energy, and is in $L^6$ there.

Construct the local solution in Proposition~\ref{piA:supply} from $w_0$,
using $U_{0j}=\phi_j*w_0$. Lemma~\ref{prop:frac-bounded} identifies
this solution with the given $(r,U)$ on their common initial interval.
Write $u_j,r_j$ for its smooth approximations,
$P_j=p(r_j)$ and $g_j=\|\sqrt{r_j}D_{u_j}u_j\|_2$. Their local $\beta=1$
bounds are uniform, including $\sup\|\nabla u_j\|_2$. Testing the
material equation with $D_{u_j}u_j$ and transporting the pressure work
give
\[
\begin{aligned}
 H_j&=\frac12D(u_j)-\int(P_j-a)\dv u_j\,dx,\\
 H_j'+g_j^2&\le C\left(\|\nabla u_j\|_3^3
                           +\|\nabla u_j\|_2^2\right).
\end{aligned}
\]
Indeed the viscous transport terms contain three velocity gradients,
and $D_{u_j}P_j=-\gamma P_j\dv u_j$ leaves only terms bounded by the
density bound times $|\nabla u_j|^2$ after the pressure work is extracted.
Interpolating $\nabla W_j$ between its bounded $L^2$ norm and its $L^6$
bound $Cg_j$, and estimating $\nabla\Rop(P_j-a)$ in $L^3$, gives
$\|\nabla u_j\|_3^3\le C(1+g_j^{\frac{3}{2}})$. Absorbing $Cg_j^{\frac{3}{2}}\le g_j^2/2+C'$ gives
$H_j(t)\le H_j(0)+Ct$ on the common initial interval.

\medskip
\noindent\emph{Step 2: Tightness of the pressure work.}
Let $\chi_N$ be zero
on $|x|\le N$, one on $|x|\ge2N$, nonnegative and bounded by one,
with $|\nabla\chi_N|\le C/N$. Write
$e_j=r_j|u_j|^2/2+H(r_j)$. The local energy equation tested
with $\chi_N$ gives
\begin{align*}
 &\int\chi_N e_j(t)\,dx
  +\int_0^t\!\int\chi_N
       \left(\mu|\curl u_j|^2+\nu|\dv u_j|^2\right)\,dx\,ds\\
 &\quad\le\int\chi_N e_j(0)\,dx\\
 &\qquad+\frac C N\int_0^t\!\int
       \left(e_j|u_j|+|P_j-a||u_j|+|u_j||\nabla u_j|\right)\,dx\,ds.
\end{align*}
For the localized viscous form, integrate
$\partial_i u_k\,\partial_k u_i-(\dv u)^2$
against $\chi_N$ by parts. The absolute value of the resulting integral is bounded by
$C\int|\nabla\chi_N|\,|u|\,|\nabla u|$ after cancellation of the
second derivatives. This gives the displayed nonnegative form even
when $\nu-\mu<0$. The outer cutoff used to justify $\chi_N$ itself
can be removed by the same bound. The error is $O_T(1/N)$ uniformly:
$\int_0^T\|u_j\|_\infty$ is bounded by the velocity estimates, and
$u_j,P_j-a,\nabla u_j$ are bounded in $L^\infty_tL^2_x$ here.
The initial $e_j(0)$ converge in $L^1$ by the construction. Hence
\[
 \lim_{N\to\infty}\sup_j\sup_{0<t<T_*}
                  \int_{|x|>2N} e_j(t)=0.
\]
In particular $|P_j-a|^2\le C H(r_j)$ has uniformly tight
integrals. Strong local convergence of the densities from
Lemma~\ref{prop:frac-compact} and extraction on time slices now give
$P_j(t)-a\to P(t)-a$ strongly in $L^2(\mathbb R^3)$ for a.e. $t$.
On these slices the uniform global $H^1$ bound and local compactness
also give $u_j(t)\rightharpoonup U(t)$ in $H^1$. Therefore
\[
\begin{aligned}
 \frac12D(U(t))-\int(P(t)-a)\dv U(t)\,dx
 &\le\frac12D(w_0)\\
 &\quad-\int(p(\rho_0)-a)\dv w_0\,dx+Ct.
\end{aligned}
\]

\medskip
\noindent\emph{Step 3: The initial velocity trace.}
The bounded density and the renormalized equation for $(r-1)^2$ yield
$r-1\in C([0,T);L^2)$: its norm squared has integrable source
$-(r^2-1)\dv U$ and integrable flux on finite intervals, with its
prescribed initial term. Combine norm continuity with weak continuity
from the mass equation. Thus $P(t)-a\to p(\rho_0)-a$ strongly in $L^2$.
Every weak $H^1$ cluster point $w$ of $U(t)$ as $t\downarrow0$ on
admissible slices satisfies $\rho_0w=m_0$ by the momentum trace.
For $z=w-w_0$, its Sobolev gradient is zero a.e.\ on $\{\rho_0>0\}$.
Moreover $z,\nabla z$ are integrable on their remaining support of
finite volume. Testing $\dv z$ by cutoffs tending to one gives
$\int\dv z=0$. It follows that
$\int(p(\rho_0)-a)\dv z=-a\int\dv z=0$.
The preceding inequality gives, along any such subsequence,
\[
 D(w_0)\le D(w)\le\liminf_{t\downarrow0}D(U(t))
                 \le\limsup_{t\downarrow0}D(U(t))\le D(w_0).
\]
Thus $w=w_0$ and the gradients converge strongly. The initial strong
kinetic trace, and $\sqrt{r(t)}w_0\to\sqrt{\rho_0}w_0$ in $L^2$ by
boundedness and convergence in measure, give
$\|\sqrt{r(t)}(U(t)-w_0)\|_2\to0$. The low-density volume bound and
homogeneous Sobolev inequality yield
\[
\begin{aligned}
 \|U(t)-w_0\|_2^2
 &\le2\|\sqrt{r(t)}(U(t)-w_0)\|_2^2\\
 &\quad+CE(0)^{\frac23}\|\nabla(U(t)-w_0)\|_2^2.
\end{aligned}
\]
This gives the full $H^1$ trace without a compact embedding on the
whole space.

\medskip
\noindent\emph{Step 4: Continuity at positive times.}
On each positive-time compact interval $I$, $U_t\in L^2 L^2$
and $\nabla^2W\in L^2L^2$, with $\nabla W\in L^\infty L^2$.
The pressure equation gives
\[
\begin{aligned}
 \partial_t\Rop(P-a)
 &=-\Qop(PU)\\
 &\quad-(\gamma-1)
    \left(\Rop((P-a)\dv U)+a\Qop U\right)
 \in L^2(I;L^2).
\end{aligned}
\]
Indeed $P-a\in L^\infty L^3$, $\dv U\in L^2 L^2$, and the
order-minus-one potential maps $L^{\frac{6}{5}}$ to $L^2$. Hence
$\nabla W\in L^2H^1$ and $\partial_t\nabla W\in L^2 H^{-1}$,
which give $\nabla W\in C(I;L^2)$ by the Hilbert space trace theorem.
Strong $L^2$ continuity of $P-a$ then gives continuity of $\nabla U$,
and $U_t\in L^2 L^2$ gives continuity of $U$. This avoids an $L^2$
assumption on $W$. Continuity at positive times extends the initial
limit from admissible slices to all times, both for the constructed
solution and for the reference identified with it on the initial interval.
\end{proof}

\subsection{Smooth positive density}\label{r3:classical-case}

Let $(r,U)$ be a classical solution on $[0,T]$ with
$0<b\leq r\leq B$ and $r-1,U\in C([0,T];H^4(\mathbb R^3))$.
The classical energy identity holds by integration by parts, and the
momentum equation gives $A\in C([0,T];H^2)$. Thus the reference
satisfies Definition~\ref{def:fractional} and the additional material
estimates in Proposition~\ref{prop:R3-direct-enhanced}. Its conclusion
is thus the usual weak--strong identification on $[0,T]$.
For the classical relative-energy approach, see~\cite{Germain,FJN},
in particular~\cite[Theorem~4.2]{FJN} in its pressure and viscosity
range. The present comparison recovers the same identification
for the smooth reference under the hypotheses of our finite-energy
formulation.

\subsection{The periodic problem}\label{sec:periodic-adaptation}
We give the changes in the construction and comparison needed to
prove Remark~\ref{rem:periodic}. The argument is carried out in
the periodic energy space, with unit total mass and zero total
momentum, rather than by periodic extension to the whole-space
finite-energy class.

\emph{Means and elliptic estimates.}
Write $\av f=\int_{\Torus}f\,dx$ and replace the potential by
$\Rop_{\rm per}f=\nabla\Delta^{-1}(f-\av f)$.
For $\rho\geq0$ with $\int\rho=1$ and a fixed $L^\gamma$ bound,
$\gamma>1$, the weighted Poincar\'e inequality gives
\[
 \|w\|_{H^1(\Torus)}
 \leq C\bigl(\|\nabla w\|_2+\|\sqrt\rho w\|_2\bigr).
\]
Indeed, choose $0<c<C_0$ so that
$\{c\leq\rho\leq C_0\}$ has measure bounded below, using unit
mass and the $L^\gamma$ bound. Control $w$ on this set by its
weighted kinetic norm, and then apply Poincar\'e's inequality to
$w-\av w$. For the bounded reference density, conservation of
momentum and the integrated material equation give
$\int rU=\int rA=0$; hence
$\|U\|_{H^1}\leq C\|\nabla U\|_2$ and
$\|A\|_{H^1}\leq C\|\nabla A\|_2$.
All nonzero Fourier modes satisfy the elliptic estimates used below.

\emph{Pressure and comparison.}
The path measure has mass one. Define the transport weight and $q$
as in Section~\ref{sec:graph}, and set
\[
\begin{gathered}
 P=p(r),\qquad G=\nu\dv U-(P-\av P),\\
 \widetilde U=U+\nu^{-1}\Rop_{\rm per}(q-P),\qquad
 \nu\dv\widetilde U=G+q-\av q.
\end{gathered}
\]
The mean pressures satisfy the exact identity
\[
 0\leq\av P-\av q
 =a\E\bigl[(1-\theta)R^{\gamma-1}\bigr]
 \leq a\|r\|_\infty^{\gamma-1}\ell.
\]
Choosing the moving threshold with
$\Lambda=\nu^{-1}(\|G^-\|_\infty+\av P)$ therefore gives
$\dv\widetilde U\geq-\Lambda$ and the same mass-loss bound
$\ell(t)\leq Ct\Delta(t)$. Lift paired torus paths continuously
to $\mathbb R^3$ from a common initial lift and use their cubic
displacement $\delta_3$. The periodic potential estimate is
\[
 \|\Rop_{\rm per}(q-P)\|_3
 \leq C(\delta_3+\ell^{2/3});
\]
it also controls the $L^2$ norm on the unit torus. The two-point
inertial estimate holds in $H^{-1}(\Torus)$, and the weighted
Poincar\'e inequality controls its pairing with $z$ by
$C(\sqrt{D(z)}+\sqrt{K_z})$.

There are two mean terms to retain in the algebra. For
$f=q-P$ and $g_f=\Rop_{\rm per}f$, the Hodge decomposition in the
material derivative of the correction has the additional term
$-\av f\,\Qop\widetilde U$, where
$\Qop=\Rop_{\rm per}\dv$. Its $L^2$ norm is at most
$C\ell\|\widetilde U\|_2$.
For $F=(r-\varrho_{\rm w})A$, the identity
$\dv\Rop_{\rm per}F=F-\av F$ places $\av F$ in the force
$B_m$ of the mixed momentum equation; both
$\|\Rop_{\rm per}F\|_2$ and $|\av F|$ are bounded by
$C\|F\|_{H^{-1}}$. The extra term in the relative pressure
identity is
\[
 -\frac{a}{\nu}(\av P-\av q)\E(y_X-b),
\]
whose absolute value is at most $C\ell$, since the path measure
has mass one and $y_X,b$ are bounded. Thus all mean contributions
are controlled by the existing comparison quantities. The
space--time truncation in Section~\ref{sec:frac-ledger} is performed
on $\mathbb R\times\Torus$; its exceptional-set and $H^1$ endpoint
estimates are unchanged. The finite-volume pressure complement is
integrable directly. The resulting Osgood inequality uses
$Y_\beta=\delta_3^2/t^{2-\beta}$ and yields $\varrho=r$ and
$\nabla(v-U)=0$. Finally, $v-U$ is a spatial constant and
$\int\varrho v=\int rU$, with unit common mass, forces that
constant to vanish, including on vacuum.

\emph{Construction and small energy.}
Periodic convolution followed by a positive-density regularization
preserves unit mass; subtracting the initial weighted velocity mean
preserves zero momentum. The local Lam\'e argument, material
estimates, and compactness proof in Appendix~\ref{sec:fractional}
apply with the preceding Poincar\'e estimates. For the global
density bound, the exact identity
\[
 \av P=a+(\gamma-1)\int_{\Torus}H(r)\,dx
 \leq a+(\gamma-1)E_0
\]
replaces the constant far-field pressure. For a fixed $B>1$, the choice
\[
 E_0\leq\frac{a(B^\gamma-1)}{2(\gamma-1)}
 \quad\hbox{gives}\quad
 p(r)-\av P\geq\frac a2(B^\gamma-1)
 \quad\hbox{on }r\geq B
\]
provides the restoring pressure bound. Since $\av G=0$ and
$\|P-\av P\|_2\leq\|P-a\|_2$, the periodic interpolation
estimate gives
$\int_{t_0}^{t_0+L}\|G\|_\infty\,dt\leq CE_0^{1/8}$
on each common local interval used in Lemma~\ref{ref-thm:ref}.
The length $L$ and constant $C$ are fixed before choosing the
small-energy threshold. These two bounds close the density
bootstrap; selection of the restart slice by the energy dissipation
continues the solution globally as in that lemma. This proves the
periodic assertion in its own finite-volume energy space. As in
the direct positive far-field construction, the proof uses the
weaker integrated coercivity conditions of Remark~\ref{rem:R9-local}.

\section{Nonnegative far-field densities: construction and comparison}\label{sec:farfield}

We prove the construction theorem used in the proof of
Theorem~\ref{th:initial} and establish the comparison at vacuum
far field. The smooth approximations are supplied by Huang, Li
and Xin~\cite[Theorem~1.1]{HLX2012}. Their low-order estimates are
uniform for the approximation. The rough-density compactness,
additional material estimates and homogeneous weak tests are
proved below. No limiting argument in the far-field parameter is
used.

\subsection{The construction theorem}

We keep the prescribed value $\rho_\infty\geq0$ and use the
energy $\mathcal E_{\rho_\infty}$ and the solution classes of
Section~\ref{sec:model}. The homogeneous time-weighted estimate
\eqref{ff:budget} does not contain an unweighted $L^2$ norm
of $A$. At vacuum far field the velocity and the material
derivative use their homogeneous Sobolev representatives.

\begin{theorem}[Construction at a nonnegative far-field density]
\label{ff:construction}
Fix $a>0$, $\rho_\infty\geq0$, and viscosities satisfying
$\mu>0$, $2\mu+3\lambda\geq0$. Let $\gamma>1$,
$\frac12<\beta\leq1$, and fix bounds $R_0,M$.
Suppose that
\[
 0\leq\rho_0\leq R_0,\qquad
 m_0=\rho_0u_0,\qquad
 u_0\in\dot H^\beta(\mathbb R^3),\qquad
 \|u_0\|_{\dot H^\beta}\leq M.
\]
There exists $\varepsilon_{\rm ff}>0$, depending only on these
fixed quantities, such that
\[
 E_0=\int\left(\frac12\rho_0|u_0|^2
                      +H_{\rho_\infty}(\rho_0)\right)\,dx
 \leq\varepsilon_{\rm ff}
\]
implies the existence of a global finite-energy weak solution
$(r,U)$ with initial density and momentum $(\rho_0,m_0)$.
For $\overline R=1+\max\{R_0,\rho_\infty\}$ it satisfies
\[
 0\leq r\leq2\overline R,\qquad
 rA=\LL U-\nabla p(r).
\]
Moreover, the left-hand side of \eqref{ff:budget} is bounded
uniformly for $T>0$. The constants are independent of initial density derivatives,
higher initial velocity norms and a positive lower density bound.
No uniformity as $\rho_\infty\downarrow0$ is asserted.
The solution satisfies the energy equality from time zero and,
on each finite time interval, the additional material estimates
of Lemma~\ref{ff:material}. In particular,
\[
 A\in L^\infty_{\rm loc}((0,T);\dot H^1)
       \cap L^2_{\rm loc}((0,T);W^{1,6}),\qquad
 \int_0^t\sqrt{s}\,\|A(s)\|_\infty\,ds
       \le C_Tt^{(2\beta-1)/4}
\]
for $0<t\le\min\{1,T\}$.
\end{theorem}

The physical viscosity condition in this construction is the one
in the smooth existence theorem used below; see
Remark~\ref{rem:R9-local} for its role. Theorem~\ref{ff:construction}
supplies the reference. The vacuum comparison is proved independently
in Theorem~\ref{ff:vacuum-comparison}, yielding the uniqueness and
regularity conclusion of Theorem~\ref{th:initial}.

\subsection{Smooth data and estimates independent of the approximation}

\begin{lemma}[Uniform smooth supply]\label{ff:smooth-supply}
Under the hypotheses of Theorem~\ref{ff:construction}, the data
can be approximated by smooth data $(r_{0n},U_{0n})$ to which
\cite[Theorem~1.1]{HLX2012} applies. Their initial energies converge
to $E_0$, and
\begin{equation}\label{ff:initial-approximation}
 \sqrt{r_{0n}}\,U_{0n}\longrightarrow\sqrt{\rho_0}\,u_0
 \quad\hbox{in }L^2,\qquad
 U_{0n}\longrightarrow u_0\quad\hbox{in }\dot H^\beta.
\end{equation}
After discarding finitely many terms, the resulting global smooth
solutions have a common density bound $2\overline R$, satisfy the
energy equality, and obey \eqref{ff:budget} uniformly in both $n$
and $T$.
\end{lemma}
\begin{proof}
First choose $U_{0n}\in C_c^\infty$ such that
\[
 \|U_{0n}-u_0\|_{\dot H^\beta}
 +\|\sqrt{\rho_0}(U_{0n}-u_0)\|_2\longrightarrow0.
\]
To see this simultaneous density statement, multiply $u_0$ by
smooth cutoffs tending to one. Such cutoffs converge in
$\dot H^\beta$ for $0<\beta<3/2$ and in $L^2(\rho_0\,dx)$.
For a fixed cutoff, the resulting function is in $L^2$ and can
be mollified in both $L^2$ and $\dot H^\beta$; boundedness of
$\rho_0$ then gives convergence in the weighted norm. A diagonal
choice proves the assertion. In particular,
$\|U_{0n}\|_{\dot H^\beta}\leq M+1$ for large $n$.

Let $J_\epsilon$ be a nonnegative compactly supported mollifier and
let $0\leq\chi_R\leq1$ be a smooth cutoff equal to one on $B_R$.
For $\rho_\infty>0$ use
\begin{equation}\label{ff:positive-approximation}
 r_0^{R,\epsilon,\delta}
 =\rho_\infty+(1-\delta)J_\epsilon*
                  \bigl[\chi_R(\rho_0-\rho_\infty)\bigr],
 \qquad 0<\delta<1.
\end{equation}
This is a convex mixture with the positive constant state, so
$r_0^{R,\epsilon,\delta}\geq\delta\rho_\infty$ and it has the
required upper bound. Its perturbation from $\rho_\infty$ is
smooth and compactly supported. Convexity of $H_{\rho_\infty}$,
followed by Jensen's inequality, gives
\[
 \int H_{\rho_\infty}(r_0^{R,\epsilon,\delta})\,dx
 \leq\int H_{\rho_\infty}(\rho_0)\,dx.
\]
Taking $R\to\infty$, $\epsilon\downarrow0$ and
$\delta\downarrow0$ in succession gives almost-everywhere
convergence and convergence of these integrals by Fatou's lemma.
On the common bounded density range,
$H_{\rho_\infty}(y)\asymp|y-\rho_\infty|^2$, and the same
approximations converge to $\rho_0$ in $L^2$.
In this case the finite initial energy and homogeneous Sobolev
embedding also give $u_0\in L^2$, as shown in
Remark~\ref{ff:positive-initial-space}. Choose the velocity
cutoffs and mollifications above to converge in $H^\beta$ as well.

For $\rho_\infty=0$, use instead
\begin{equation}\label{ff:vacuum-approximation}
 r_0^{R,\epsilon,\delta}
 =J_\epsilon*(\chi_R\rho_0)+\delta e^{-|x|^2}.
\end{equation}
These densities are strictly positive at every finite point,
are bounded by $R_0+\delta$, and converge to $\rho_0$ in
$L^\gamma$. Their internal energies therefore converge. Each
individual density and its pressure belong to $H^3$: outside
a compact set they are Gaussian functions raised to fixed
positive powers, while on that compact set the density has a
positive minimum. This argument permits nonintegrable total
mass in the limiting datum.

For each fixed $U_{0n}$, the density parameters can be chosen
far enough along the relevant approximation so that
\[
 \int|r_{0n}-\rho_0|\,|U_{0n}|^2\,dx\longrightarrow0,
\]
in addition to the stated density and internal-energy convergence.
The support of $U_{0n}$ is compact, so this is a diagonal use of
local $L^1$ convergence. The inequality
$|\sqrt{x}-\sqrt{y}|^2\leq|x-y|$ then proves
\eqref{ff:initial-approximation}, and hence convergence of the
total initial energies. It also gives
$r_{0n}U_{0n}\to m_0$ in $L^2$ by the common density bound and
dominated convergence.

It remains to check the compatibility condition in the cited
smooth theorem. Define
\[
 g_{0n}=\frac{-\LL U_{0n}+\nabla p(r_{0n})}{r_{0n}}.
\]
At positive far field this function is smooth and compactly
supported. At vacuum far field it is smooth on every compact set
and, outside a sufficiently large ball,
\[
 g_{0n}(x)=-2a\gamma x\,\delta_n^{\gamma-1}
                     e^{-(\gamma-1)|x|^2}.
\]
Consequently $g_{0n}\in\dot H^1$ with its $L^6$
representative and $\sqrt{r_{0n}}g_{0n}\in L^2$ in both cases.
Also $U_{0n}\in\dot H^1\cap\dot H^3$ and
$(r_{0n}-\rho_\infty,p(r_{0n})-p_\infty)\in H^3$.
These are exactly the additional smoothness and compatibility
conditions of \cite[Theorem~1.1]{HLX2012}. Their norms may depend
on $n$ and no uniform bound for them is used.

Apply that theorem with the fixed bounds $\overline R$ and
$M+1$. Choose $\varepsilon_{\rm ff}$ no larger than half its
small-energy threshold and half the threshold in
\cite[Lemma~3.2]{HLX2012}. The energy convergence permits the
removal of finitely many terms so that every remaining datum
satisfies both thresholds. The theorem gives global smooth
solutions with $r_n\leq2\overline R$. The bounds in
\cite[Lemma~3.2, (3.20)--(3.21)]{HLX2012} give precisely the two
fractional time weights in \eqref{ff:budget} on $(0,1)$.
On $(1,\infty)$ the bounds $A_1+A_2\leq E_{0n}^{1/2}$ in
\cite[Proposition~3.1, (3.1)--(3.5)]{HLX2012} control the same
quantities because $\sigma=1$. These constants depend only on
the fixed low-order bounds above. This proves the uniform
estimate on the whole half-line.
\end{proof}

\subsection{Compactness at vacuum far field}\label{ff:compactness-section}

The entropy used in Appendix~\ref{sec:compactness} is adapted to a
positive background. At vacuum far field it is replaced by a power
that is integrable under the natural energy bound. Compactness of
that power in a negative Sobolev space supplies the needed flux
product; time compactness of the effective flux is unnecessary.

\begin{lemma}[Power defects at vacuum far field]\label{ff:compactness}
Let $(r_j,U_j)$ be smooth solutions with far-field density zero,
a common bound $0\le r_j\le R$, uniformly bounded initial
energies, and the natural energy inequality with those initial
energies. Suppose that their homogeneous fractional estimates
\eqref{ff:budget} hold uniformly on each finite interval.
Assume that the initial densities converge to $\rho_0$ in $L^\gamma$
and that
\[
 \sqrt{r_{0j}}U_{0j}\longrightarrow\sqrt{\rho_0}u_0
 \quad\hbox{in }L^2,
 \qquad E_{0j}\longrightarrow E_0.
\]
Then a subsequence converges to a renormalized finite-energy weak
solution with initial density $\rho_0$ and momentum $\rho_0u_0$.
The limit has the same density bound and homogeneous fractional
estimates. Its material derivative is a distributional derivative
on the whole space, including vacuum. It satisfies the energy
equality from time zero. No bound on $\int r_j$ is required.
\end{lemma}

\begin{proof}
Fix $T<\infty$, and write
\[
 P_j=ar_j^\gamma,\qquad
 A_j=\partial_tU_j+U_j\cdot\nabla U_j,\qquad
 G_j=\nu\dv U_j-P_j.
\]
The energy and density bounds imply
\[
 \sup_j\bigl(\|r_j\|_{L^\infty L^\gamma}
       +\|P_j\|_{L^\infty(L^1\cap L^\infty)}
       +\|r_jU_j\|_{L^\infty L^2}\bigr)<\infty.
\]
All weak limits below are taken along a common subsequence.

\medskip
\noindent\emph{Step 1: Local velocity compactness and initialized traces.}
The energy bound gives $U_j$ bounded in $L^2\dot H^1$, with its
$L^6$ representative. Moreover,
\begin{equation}\label{ff:initial-velocity-strip}
 \sup_j\int_0^\epsilon\|U_j\|_6^2\,dt
 \le C\int_0^\epsilon t^{\beta-1}\,dt
 \le C\epsilon^\beta.
\end{equation}
For $I\Subset(0,T)$, the fractional estimates give
\[
 U_j\in L^\infty(I;\dot H^1),\qquad
 A_j\in L^2(I;\dot H^1),
\]
uniformly. These imply the corresponding $H^1$ bounds on every
bounded spatial set, without asserting global $L^2$ integrability.
To control the transport term, put
$W_j=U_j-\nu^{-1}\Rop P_j$. The homogeneous elliptic estimates give
\[
 \|\nabla W_j\|_2\le C(1+\|\nabla U_j\|_2),\qquad
 \|\nabla^2W_j\|_2\le C\|\sqrt{r_j}A_j\|_2.
\]
The homogeneous interpolation inequality for $W_j$, and the
near/far kernel decomposition for $\Rop P_j$, therefore give
\begin{equation}\label{ff:velocity-infinity}
 \|U_j\|_\infty
 \le C\left[1+
  \bigl((1+\|\nabla U_j\|_2)
                   \|\sqrt{r_j}A_j\|_2\bigr)^{1/2}\right].
\end{equation}
This is bounded uniformly on $I$. Hence
$\partial_tU_j=A_j-U_j\cdot\nabla U_j$ is bounded in
$L^2(I;L^2_{\rm loc})$. Spatial localization and compactness on
bounded sets, followed by~\eqref{ff:initial-velocity-strip}, give
\[
 U_j\rightharpoonup U\quad\hbox{in }L^2\dot H^1,
 \qquad U_j\longrightarrow U\quad\hbox{in }L^2_{\rm loc}
       ([0,T)\times\mathbb R^3).
\]
The continuity equation bounds $\partial_t r_j$ in
$L^\infty H^{-1}_{\rm loc}$. Compactness of localized bounded
densities in $H^{-1}$ and equicontinuity in time imply
\begin{equation}\label{ff:density-negative-compactness}
 r_j\longrightarrow r\quad\hbox{in }C([0,T];H^{-1}_{\rm loc}).
\end{equation}
Thus the limit continuity equation has its prescribed initial
trace. For each compact momentum test, the uniform kinetic energy,
local pressure bound and viscous dissipation give the same
$C_\phi(t+\sqrt t)$ modulus as in
Lemma~\ref{prop:frac-compact}. This fixes the initial momentum
trace without a strong convergence assertion at individual times.

\medskip
\noindent\emph{Step 2: Compactness of a density power.}
Fix $q=\max\{2,\gamma\}$. Boundedness of $r_j$ and its
$L^\gamma$ norm imply
\[
 r_j^q\in L^\infty(0,T;L^1\cap L^\infty)
 \quad\hbox{uniformly}.
\]
Their renormalized continuity equations read
\begin{equation}\label{ff:power-equation}
 \partial_t r_j^q+\dv(r_j^qU_j)
       =-(q-1)r_j^q\dv U_j.
\end{equation}
On bounded sets the flux and source on the right are bounded in
$L^2L^2$. Consequently $\partial_t r_j^q$ is bounded in
$L^2H^{-1}_{\rm loc}$, and the same compactness and equicontinuity
argument yields
\begin{equation}\label{ff:power-negative-compactness}
 r_j^q\longrightarrow\overline{r^q}
       \quad\hbox{in }C([0,T];H^{-1}_{\rm loc}).
\end{equation}
The bar is retained because strong density convergence has not yet
been proved. Both the density and its power are compact in this
negative norm, whereas $G_j$ need only be weakly compact in
$L^2(I;H^1)$ for $I\Subset(0,T)$.

Indeed $\nabla G_j$ is bounded in $L^2(I;L^2)$ by the material
equation, and $G_j=\nu\dv U_j-P_j$ is bounded in $L^2(I;L^2)$.
Pairing~\eqref{ff:power-negative-compactness} with a localized
$G_j$ therefore proves
\begin{equation}\label{ff:power-flux-product}
 \overline{r^qG}=\overline{r^q}\,G,
 \qquad G=\nu\dv U-\overline{p(r)}.
\end{equation}
For example, the error is bounded by
$\|\chi(r_j^q-\overline{r^q})\|_{C_tH^{-1}}
 \|G_j\phi\|_{L^1_tH^1_x}$ for compactly supported $\phi$
and a cutoff $\chi$ equal to one near its support.

\medskip
\noindent\emph{Step 3: An integrable effective flux.}
Set $g_j=\|\sqrt{r_j}A_j\|_2$ and $h_j=\|\nabla A_j\|_2$.
The homogeneous elliptic equations and Sobolev inequality give
\[
 \|G_j\|_6\le Cg_j,\qquad
 \|\nabla G_j\|_6\le Ch_j,\qquad
 \|G_j\|_\infty\le C(g_jh_j)^{1/2}.
\]
The prescribed $L^2$ representative of $G_j$ excludes a harmonic
constant in the first inequality. Weighted H\"older gives
\begin{equation}\label{ff:flux-initial-modulus}
\begin{aligned}
 \int_0^t\|G_j\|_\infty\,ds
 &\le C
  \left(\int_0^t s^{1-\beta}g_j^2\,ds\right)^{1/4}
  \left(\int_0^t s^{2-\beta}h_j^2\,ds\right)^{1/4}
  \left(\int_0^t s^{\beta-3/2}\,ds\right)^{1/2}\\
 &\le C_Tt^{(2\beta-1)/4},\qquad 0<t\le\min\{1,T\}.
\end{aligned}
\end{equation}
For a direct weak-limit formulation, the same estimates give
\begin{equation}\label{ff:weighted-flux-compactness}
\begin{aligned}
 \int_0^T\sigma^{4-2\beta}\|G_j\|_\infty^4\,dt
 &\le C\left(\ess_{0<t<T}
                    \sigma^{2-\beta}g_j^2\right)
             \int_0^T\sigma^{2-\beta}h_j^2\,dt
 \le C_T.
\end{aligned}
\end{equation}
Weak-star compactness of
$\sigma^{1-\beta/2}G_j$, tested against
$L^{4/3}(0,T;L^1)$ functions, identifies its limit with
$\sigma^{1-\beta/2}G$ on positive-time compact cylinders.
The bound \eqref{ff:weighted-flux-compactness} passes by duality.
Consequently
\[
 \int_0^t\|G\|_\infty\,ds
 \le C_T\left(\int_0^t
                s^{-(4-2\beta)/3}\,ds\right)^{3/4}
 \le C_Tt^{(2\beta-1)/4}.
\]
The last integral is finite precisely because $\beta>1/2$.
In particular, $G\in L^1(0,T;L^\infty)$; the limiting defect
equation therefore has an integrable coefficient down to zero.

\medskip
\noindent\emph{Step 4: Vanishing of the power defect.}
The bounded-density commutator proof in Step~3 of
Lemma~\ref{prop:frac-compact} is local in space. It therefore applies
to $r,U$ in the present homogeneous spaces, including the initial
time after constant extension of $r$ and zero extension of $U$.
Use a $C^1$ renormalizer equal to $s^q$ on $[0,R]$. Its derivative
can be cut off above $R$. Subtracting the renormalized limit equation
from the weak limit of~\eqref{ff:power-equation}, and using
\eqref{ff:power-flux-product}, gives
\begin{equation}\label{ff:power-defect}
\begin{gathered}
 \partial_tD_q+\dv(D_qU)
 =-\frac{q-1}{\nu}
       \left(GD_q+C_q+\overline{p(r)}D_q\right),\\
 D_q=\overline{r^q}-r^q\ge0,
 \qquad
 C_q=\overline{r^qp(r)}-\overline{r^q}\,\overline{p(r)}\ge0.
\end{gathered}
\end{equation}
The last sign follows from the Young measure on $[0,R]$:
\[
 C_q=\frac12\iint
  (y^q-z^q)\bigl(p(y)-p(z)\bigr)\,
             d\lambda_{t,x}(y)\,d\lambda_{t,x}(z)\ge0.
\]
The initial defect is zero. To see explicitly that no initial
source atom is lost, use
\begin{equation}\label{ff:power-initial-strip}
 \int_0^\epsilon\!\int |r_j^q\dv U_j|
 \le C\sqrt\epsilon\,
       \|\nabla U_j\|_{L^2((0,\epsilon)\times\mathbb R^3)}
 \le C\sqrt\epsilon.
\end{equation}
Here $\|r_j^q\|_2$ is uniform. The initial powers converge in
$L^1$, since $q\ge\gamma$, the initial densities have a common
upper bound and converge in $L^\gamma$. The fluxes also pass at
zero by strong local velocity convergence. These facts justify
\eqref{ff:power-defect} with $D_q|_{t=0}=0$.

Globally, $D_q\in L^\infty(L^1\cap L^\infty)$, hence
$D_q\in L^\infty L^{6/5}$ and $D_qU\in L^1_{t,x}$.
The other terms in~\eqref{ff:power-defect} are integrable, since
$G\in L^1L^\infty$, $p(r_j)$ is bounded, and
$r_j^{q+\gamma}\le R^\gamma r_j^q$.
Spatial exhaustion therefore yields
\[
 \int D_q(t)\,dx
 \le\frac{q-1}{\nu}\int_0^t
       \|G(s)\|_\infty\int D_q(s)\,dx\,ds.
\]
Gronwall's inequality implies $D_q=0$. Strict convexity of $s^q$
then forces the density Young measure to be a point mass. Thus
\begin{equation}\label{ff:strong-density}
 r_j\longrightarrow r\ \hbox{a.e.},\qquad
 r_j\longrightarrow r,\quad p(r_j)\longrightarrow p(r)
       \ \hbox{in }L^p_{\rm loc},\quad 1\le p<\infty.
\end{equation}
The argument uses integrable powers of the density, not its total
mass or an absolute low-density logarithmic moment.

\medskip
\noindent\emph{Step 5: The material field and the energy inequality.}
Strong local velocity convergence and~\eqref{ff:strong-density}
pass the conservative equations to the limit, including their
initial terms. On $I\Subset(0,T)$, extract $A_j$ weakly in
$L^2(I;\dot H^1)$, using its $L^6$ representative.
Testing the identity $A_j=\partial_tU_j+U_j\cdot\nabla U_j$
against a smooth compactly supported function identifies its limit
as
\[
 A=\partial_tU+U\cdot\nabla U
       \quad\hbox{on all of }(0,T)\times\mathbb R^3.
\]
The nonlinear term has a strong $L^2$ velocity factor and a weak
$L^2$ gradient factor locally. Only after this identification do we
multiply by $r$: the strong convergence of $r_j$ and $\sqrt{r_j}$
on compact sets identifies the weak limits of $r_jA_j$ and
$\sqrt{r_j}A_j$. Thus
$rA=\LL U-\nabla p(r)$ and all the homogeneous fractional bounds
follow by weak lower semicontinuity. No division by $r$ is involved.

Fatou's lemma and weak lower semicontinuity of
$D(U)=\mu\|\curl U\|_2^2+\nu\|\dv U\|_2^2$ give
\begin{equation}\label{ff:energy-inequality}
 \int\left(\frac12r|U|^2+\frac{a}{\gamma-1}r^\gamma\right)(t)
      +\int_0^tD(U)\,ds\le E_0
\end{equation}
for almost every $t$. The bounded-density commutator argument gives
every required renormalized continuity equation, so this is a weak
solution in the natural vacuum far-field class.

\medskip
\noindent\emph{Step 6: The initial energy trace and energy equality.}
Lemma~\ref{lem:preparation} at $\rho_\infty=0$ gives the strong
initial density and kinetic traces and convergence of the energy
to $E_0$ along admissible times. The renormalized equation for
$r^\gamma$ also has an integrable global source, since
$r^\gamma\in L^\infty L^2$ and $\nabla U\in L^2L^2$, and an integrable
flux since $r^\gamma\in L^\infty L^{6/5}$ and $U\in L^2L^6$.

On a compact positive-time interval, the local velocity bounds give
$U\in W^{1,2}_{\rm loc}$ in space--time, with $U$ bounded.
Thus a common space--time mollification approximates $|U|^2$
times a compact cutoff as a test for continuity, and approximates
$U$ times that cutoff as a test for
$rA=\LL U-\nabla P$. The products pass locally by the bounded
density, $U_t\in L^2L^2_{\rm loc}$ and $\nabla U\in L^2$.
Combining the two tests gives the local kinetic identity;
renormalization supplies the internal-energy identity. All these
limiting operations are local until spatial exhaustion. The kinetic and
internal-energy fluxes are globally integrable there, using
$U\in L^\infty_{t,x}$, $r|U|^2\in L^\infty L^1$ and
$P\in L^\infty L^1$. The only different boundary estimate is
the viscous one. With $\chi_N$ supported on $B_{2N}$ and
$|\nabla\chi_N|\le C/N$, H\"older and the volume of the annulus
$\mathcal A_N=B_{2N}\setminus B_N$ give
\begin{equation}\label{ff:viscous-spatial-tail}
 \frac1N\int_I\!\int_{\mathcal A_N}|U||\nabla U|
 \le C\|U\|_{L^2(I;L^6(\mathcal A_N))}
       \|\nabla U\|_{L^2(I;L^2(\mathcal A_N))}
 \longrightarrow0.
\end{equation}
Consequently the energy equality holds between positive admissible
times. Letting the earlier time decrease to zero gives the energy
equality from the initial data. This completes the proof.
\end{proof}

\begin{corollary}[Global compactness in the energy coordinates]
\label{ff:global-compactness}
Assume $\rho_\infty=0$ and take the smooth approximations of
Lemma~\ref{ff:smooth-supply}. For the subsequence and limit of
Lemma~\ref{ff:compactness}, and every finite $T>0$, one has
\begin{equation}\label{ff:global-energy-convergence}
\begin{aligned}
 r_j&\longrightarrow r
       &&\text{in }C([0,T];L^\gamma),\\
 p(r_j)&\longrightarrow p(r)
       &&\text{in }C([0,T];L^1),\\
 \sqrt{r_j}\,U_j&\longrightarrow\sqrt r\,U
       &&\text{in }C([0,T];L^2),\\
 \nabla U_j&\longrightarrow\nabla U
       &&\text{in }L^2((0,T)\times\mathbb R^3).
\end{aligned}
\end{equation}
The initial weighted velocity is interpreted as
$\sqrt{\rho_0}u_0$. The density convergence also holds in
$C([0,T];L^q)$ for every finite $q\ge\gamma$, and the pressure
convergence in $C([0,T];L^p)$ for every finite $p\ge1$.
No assertion of unweighted $L^2$ velocity convergence is made.
\end{corollary}

\begin{proof}
\medskip
\noindent\emph{Step 1: Uniform spatial tails.}
The bounds \eqref{ff:velocity-infinity}, \eqref{ff:budget} and
\eqref{ff:flux-initial-modulus} give finite constants
\[
 L_T=\sup_j\int_0^T\|U_j\|_\infty\,dt,
 \qquad M_T=\sup_j\int_0^T\|\dv U_j\|_\infty\,dt.
\]
For the first assertion, the initial-time bound is
$\|U_j(t)\|_\infty\le C(1+t^{\beta/2-3/4})$.
For the second use $\nu\dv U_j=G_j+p(r_j)$ and the common
pressure upper bound. Each individual smooth solution has a
classical flow $Y_j$, whose displacement is at most $L_T$.
The continuity equation along this flow and its Jacobian give
\begin{equation}\label{ff:uniform-density-tail}
\begin{aligned}
 \sup_{0\le t\le T}\int_{|x|>N}r_j(t,x)^\gamma\,dx
 &\le e^{(\gamma-1)M_T}
       \int_{|a|>N-L_T}r_{0j}(a)^\gamma\,da.
\end{aligned}
\end{equation}
Since $r_{0j}\to\rho_0$ in $L^\gamma$, the right-hand side
tends to zero uniformly in $j$ as $N\to\infty$. This is a
pressure-energy tail estimate, and does not require finite mass.
The limit has the same tail bound by local convergence and
Fatou's lemma.

Local strong density convergence from
Lemma~\ref{ff:compactness} and \eqref{ff:uniform-density-tail}
therefore give $r_j\to r$ in
$L^\gamma((0,T)\times\mathbb R^3)$. The common density upper
bound then yields
\[
 r_j^\gamma\longrightarrow r^\gamma
       \quad\text{in }L^2((0,T)\times\mathbb R^3).
\]

\medskip
\noindent\emph{Step 2: Uniform convergence of the internal-energy norms.}
Set
\[
 S_j(t)=\int r_j^\gamma\dv U_j\,dx,
 \qquad S(t)=\int r^\gamma\dv U\,dx.
\]
The uniform $L^\infty_tL^2_x$ bound for $r_j^\gamma$ and the
dissipation bound give $S_j$ bounded in $L^2(0,T)$.
The strong convergence just proved and weak convergence of
$\nabla U_j$ imply $S_j\rightharpoonup S$ in $L^2(0,T)$:
first test with bounded time functions, and then approximate
an arbitrary $L^2$ test using the uniform $L^2$ bound.
Consequently their time primitives converge uniformly, by
equicontinuity and pointwise weak convergence of the integrals.
The initialized renormalized identities give
\[
 \int r_j(t)^\gamma\,dx
 =\int r_{0j}^\gamma\,dx-(\gamma-1)\int_0^tS_j(s)\,ds,
\]
and the analogous identity for $r$. Hence these density norms
converge uniformly on $[0,T]$.

Equation~\eqref{ff:density-negative-compactness} and the common
$L^\gamma$ bound imply weak convergence in $L^\gamma$ uniformly
in time when paired with any fixed $L^{\gamma'}$ function.
The norm identity holds at each canonical weak density endpoint:
extend that density trace constantly past the endpoint, put the
velocity equal to zero on the added interval, and apply the
bounded-density commutator argument across the join. Spatial
exhaustion is justified by the same $L^{6/5}$ flux and $L^2$
source bounds as in Lemma~\ref{ff:compactness}.
Thus weak continuity and uniform convexity give
$r\in C([0,T];L^\gamma)$.
If strong density convergence were not uniform, choose
$t_j\to t_*$ for a subsequence on which the strong error stays
positive. Then $r_j(t_j)\rightharpoonup r(t_*)$ and their norms
converge to $\|r(t_*)\|_\gamma$. Uniform convexity gives strong
convergence, contradicting continuity of $r(t)$.
This proves the first assertion of
\eqref{ff:global-energy-convergence}. The pressure assertion
follows from
\[
 \|r_j^\gamma-r^\gamma\|_1
 \le C_\gamma\|r_j-r\|_\gamma
       \bigl(\|r_j\|_\gamma^{\gamma-1}
                        +\|r\|_\gamma^{\gamma-1}\bigr).
\]
The additional finite-exponent conclusions follow from the
common density and pressure upper bounds.

\medskip
\noindent\emph{Step 3: Canonical energy representatives.}
On $I\Subset(0,T)$ the elliptic estimate gives
$\nabla U\in L^\infty(I;L^6)$, while
$A\in L^2(I;L^6)$ and $U\in L^\infty(I\times\mathbb R^3)$.
Thus $U_t=A-U\cdot\nabla U\in L^2(I;L^6)$, and $U$ has a
continuous $L^6$ representative on $I$. Together with
$r\in C_tL^\gamma$ and the bounded density, this gives local
$L^2$ continuity of $\sqrt rU$. Fatou's lemma then extends the
global energy bound from almost every time to every such endpoint.
The localized energy identity in Step~6 of
Lemma~\ref{ff:compactness} therefore holds at all positive
endpoints for these representatives. The same spatial exhaustion,
including \eqref{ff:viscous-spatial-tail}, gives
\begin{equation}\label{ff:canonical-energy-equality}
 E(t)+\int_s^tD(U)\,d\tau=E(s),
       \qquad 0<s<t\le T.
\end{equation}
The initial trace extends it to $s=0$.
Internal-energy continuity makes $\|\sqrt rU(t)\|_2$ continuous.
Local $L^2$ continuity, the global norm bound and continuity of
that norm give strong $L^2$ continuity at positive times.
At zero, the canonical energy identity and initialized density
and momentum traces give the convexity argument of Lemma~\ref{lem:preparation}, now along
all positive times.
Thus $\sqrt rU\in C([0,T];L^2)$. The identical conclusions
hold for each smooth approximation.

\medskip
\noindent\emph{Step 4: Strong dissipation and kinetic coordinates.}
For $\phi\in C_c^\infty$, the momentum equations give the
uniform modulus
\[
 |\langle r_jU_j(t)-r_jU_j(s),\phi\rangle|
       \le C_\phi\bigl(|t-s|+|t-s|^{1/2}\bigr).
\]
Together with local convergence, this identifies the momentum
convergence uniformly in time on distributional tests.
The kinetic energy is lower semicontinuous at each fixed
endpoint: any weak $L^2$ limit of $\sqrt{r_j}U_j$ there agrees
with $\sqrt rU$ on $\{r>0\}$, by the momentum convergence and
strong local density convergence, and its norm on vacuum is
nonnegative. The pressure energy converges by Step~2.

Choose a finite $T'>T$. The approximate energy equalities,
\eqref{ff:canonical-energy-equality}, and convergence of the
initial energies imply
\[
 \limsup_j\int_0^{T'}D(U_j)\,ds
 \le E_0-E(T')=\int_0^{T'}D(U)\,ds.
\]
The reverse inequality is weak lower semicontinuity.
The integrated Lam\'e form is a Hilbert norm equivalent to the
gradient norm, so $\nabla U_j\to\nabla U$ in $L^2(0,T';L^2)$.
Their integrated dissipations consequently converge uniformly
in the upper endpoint. The energy equalities and Step~2 yield
\[
 \sup_{0\le t\le T}
 \left|\|\sqrt{r_j}U_j(t)\|_2^2
                    -\|\sqrt rU(t)\|_2^2\right|\longrightarrow0.
\]

Finally take any sequence $t_j\to t_*$. Weak compactness in
$L^2$, the uniform momentum convergence and the strong density
convergence constrain every weak cluster point of
$\sqrt{r_j}U_j(t_j)$ to equal $\sqrt rU(t_*)$ on $\{r(t_*)>0\}$.
The convergence of norms excludes an additional component on
vacuum and gives strong $L^2$ convergence. Continuity of
$\sqrt rU$ now proves the asserted convergence uniformly in
time. This proves all of \eqref{ff:global-energy-convergence}.
\end{proof}

\subsection{Material estimates in homogeneous spaces}
\label{sec:ff-material}

Write $P_\infty=p(\rho_\infty)$ and $Q=P-P_\infty$. At positive far
field the relative energy and a density upper bound control $Q$ in
$L^q$, $2\le q\le\infty$. At vacuum far field the same assertion
follows from
\[
 \|P\|_1=(\gamma-1)\int H_0(r)\,dx,
 \qquad
 \|P\|_q^q\le\|P\|_\infty^{q-1}\|P\|_1.
\]
Thus the estimates below require no unweighted $L^2$ bound for $U$
or $A$. The first-order homogeneous space $\dot H^1$ is
realized by its $L^6$ representative.

\begin{lemma}[Homogeneous material estimates]\label{ff:material}
Let $(r_n,U_n)$ be the smooth solutions used in the far-field
construction, with a common upper density bound, a common energy
bound, and the uniform estimates \eqref{ff:budget}, where
$g_n=\|\sqrt{r_n}A_n\|_2$, $h_n=\|\nabla A_n\|_2$ and
$A_n=\partial_tU_n+U_n\cdot\nabla U_n$. Set
$\alpha=(2\beta-1)/4$. Uniformly in $n$, for
$2\tau\le T$, $\tau\le1$, one has
\begin{equation}\label{ff:material-dyad}
 \begin{split}
 &\sup_{\tau\le s\le2\tau}\|\nabla A_n(s)\|_2^2\\
 &\quad+\int_\tau^{2\tau}
 \left(\|\sqrt{r_n}D_{U_n}A_n\|_2^2
               +\|\nabla A_n\|_6^2\right)\,ds
 \le C_T\tau^{\beta-3}.
 \end{split}
\end{equation}
Moreover, for $0<t\le\min(T,1)$,
\begin{equation}\label{ff:material-initial}
 \int_0^t\sqrt{s}\,\|A_n(s)\|_\infty\,ds
       \le C_Tt^\alpha.
\end{equation}
For every compact interval $[b,T']\subset(0,T)$, the bounds give
$A_n$ uniformly in $L^\infty(b,T';\dot H^1)$ and
$L^2(b,T';W^{1,6})$.

These conclusions pass to the constructed limit with
$A=\partial_tU+U\cdot\nabla U$ as an unweighted distribution on
all of $(0,T)\times\mathbb R^3$. The weighted second material
estimate means that there is $B\in L^2((b,T')\times\mathbb R^3)$,
chosen zero on $\{r=0\}$, for which
\begin{equation}\label{ff:weighted-second-material}
 \partial_t(rA)+\dv(rA\otimes U)=\sqrt r\,B
\end{equation}
in distributions, with the bound for $\|B\|_2^2$ inherited from
\eqref{ff:material-dyad}. Thus $B$ is the conservative weighted
meaning of $\sqrt r\,D_UA$. No unweighted $L^2$ estimate for
$A$, and no unweighted time derivative of $A$, is asserted at
vacuum far field. For the vacuum construction the explicit
material stress is also identified without a defect:
\[
 \sqrt r\,B=\LL A+\dv\mathbb T(U,P),
\]
where $\mathbb T$ is the tensor in \eqref{r3:cons-acc}.
\end{lemma}

\begin{proof}
We give the homogeneous-space justification of the acceleration
argument. Suppress the approximation index and put
\[
 j=1+\|\nabla U\|_2,\qquad
 W=U-\nu^{-1}\Rop Q,\qquad
 G=\nu\dv U-Q.
\]
The pressure bounds above, the momentum equation and homogeneous
elliptic estimates give
\[
 \begin{gathered}
 \|W\|_6\le Cj,\qquad
 \|\nabla W\|_6+\|\nabla G\|_2\le Cg,\\
 \|\nabla^2W\|_6+\|\nabla G\|_6\le Ch,\qquad
 \|A\|_6\le Ch.
 \end{gathered}
\]
In particular,
\[
 \|G\|_\infty+\|\nabla W\|_\infty\le C\sqrt{gh},
 \qquad
 \|U\|_\infty\le C(1+\sqrt{jg}).
\]
Here $\Rop Q\in L^6\cap L^\infty$ follows from
$Q\in L^2\cap L^\infty$; splitting the order-minus-one kernel
at radius one proves the $L^\infty$ assertion. These estimates
also give $U\in L^2(0,T;L^\infty)$ and
$\dv U\in L^1(0,T;L^\infty)$, with uniform bounds on finite
intervals.

For each individual smooth approximation, the positive-time
regularity in \cite[Theorem~1.1, (1.12)]{HLX2012} gives
\[
 U\in L^\infty(I;\dot H^1\cap\dot H^3),\qquad
 U_t\in L^\infty(I;\dot H^1\cap\dot H^2)
                    \cap H^1(I;\dot H^1)
\]
on a compact interval $I\Subset(0,T)$, using the $L^6$
representative whenever a first homogeneous derivative is involved.
Expanding the second material derivative gives
\[
\begin{aligned}
 D_UA={}&U_{tt}+U_t\cdot\nabla U+2U\cdot\nabla U_t\\
 &+(U\cdot\nabla U)\cdot\nabla U
                  +(U\otimes U):\nabla^2U.
\end{aligned}
\]
The displayed regularity, homogeneous Sobolev embedding and
interpolation show that $D_UA\in L^2(I;\dot H^1)$, with
its $L^6$ representative. These are individual regularity
statements; their constants are not used in the uniform estimates.

It is useful to establish the individual finiteness of the weighted
test before estimating it uniformly. Let $\chi_R$ be a nonnegative
spatial cutoff tending to one. Test
$rD_UA=\LL A+\dv\mathbb T$ with $\chi_RD_UA$.
Since $\nabla A,\mathbb T\in L^2(I;L^2)$ and
$\chi_RD_UA\to D_UA$ in $L^2(I;\dot H^1)$, the right side has
a finite limit. The nonnegative left side then gives
$\sqrt rD_UA\in L^2(I;L^2)$ by exhaustion. In particular,
no unweighted $L^2$ bound for $D_UA$ has been presumed.

For example, a cutoff error is bounded after time integration by
\[
 C\|\nabla A\|_{L^2(I;L^2(R<|x|<2R))}
       \|D_UA\|_{L^2(I;L^6(R<|x|<2R))}
 \longrightarrow0.
\]
The same estimate applies with $\mathbb T$ in place of
$\nabla A$. Transport boundary terms contain the bounded
velocity and a product of two square-integrable fields and vanish
under spatial exhaustion. Thus the following global integrations
are legitimate for each approximation, before the uniform bounds
are deduced.

The exact equation \eqref{r3:cons-acc} remains valid with its full
pressure $P$. With $F=\nabla U$ its tensor satisfies
\[
 |\mathbb T|\le C(|F|+|F|^2),\qquad
 D_U\mathbb T=T_2+T_{6/5},
\]
where
\[
 |T_2|\le C|\nabla A|,
 \qquad
 |T_{6/5}|\le C(|F||\nabla A|+|F|^2+|F|^3).
\]
This follows from $D_UP=-\gamma P\dv U$ and
$D_U\nabla U=\nabla A-(\nabla U)^2$, with the corresponding
index contractions. In particular $T_2\in L^2$ and
$T_{6/5}\in L^{6/5}$; one never estimates
$F\nabla A$ in $L^2$.

On $I=(\tau/2,2\tau)$, the fractional estimates give
\[
 \sup_Ij^2+\int_Ig^2\le C_T\tau^{\beta-1},
 \qquad
 \sup_Ig^2+\int_Ih^2\le C_T\tau^{\beta-2}.
\]
Decompose $F=\nabla W+\nu^{-1}\nabla\Rop Q$. The latter term
is bounded in every fixed $L^q$, $2\le q<\infty$, and homogeneous
interpolation gives
\[
 \begin{aligned}
 \|F\|_3^2&\le C(1+jg),&
 \|F\|_4^4&\le C(1+jg^3),\\
 \|F\|_{18/5}^6&\le C(1+j^2g^4),&
 \|F\|_{12}^4&\le C(1+g^3h),\\
 \|F\|_{12/5}^4&\le Cj^3(1+g).
 \end{aligned}
\]
Consequently
\[
 \begin{split}
 \sup_I\|F\|_3^2&\le C_T\tau^{\beta-3/2},\\
 \sup_I\|\mathbb T\|_2^2+\int_I\|\mathbb T\|_6^2
           +\int_I\|T_{6/5}\|_{6/5}^2
       &\le C_T\tau^{2\beta-7/2}.
 \end{split}
\]
For the last estimate one uses
$\|T_{6/5}\|_{6/5}^2\le
C(\|F\|_3^2h^2+\|F\|_{12/5}^4+\|F\|_{18/5}^6)$.
The potentially largest integrals are
\[
 \int_Ig^3h\le C_T\tau^{2\beta-7/2},\qquad
 \int_Ij^2g^4\le C_T\tau^{3\beta-4},
 \qquad
 \int_I\|F\|_3^2h^2\le C_T\tau^{2\beta-7/2}.
\]
The second exponent is no smaller than the first because
$\beta>1/2$.

Choose $s_*\in(\tau/2,\tau)$ with
$h(s_*)^2\le C_T\tau^{\beta-3}$ and put
$f=\|\sqrt rD_UA\|_2$. The homogeneous elliptic equation yields
\[
 \|\nabla A\|_6\le C(f+\|\mathbb T\|_6).
\]
Its normalization is fixed by $A\in L^6$; no constant component
or unweighted $L^2$ estimate is needed. Testing
\eqref{r3:cons-acc} with $D_UA$, pairing $T_2$ with
$\nabla A$ in $L^2$ and $T_{6/5}$ with it in $L^6$, gives
\[
 \begin{split}
 &\left(\frac12D(A)+\int\mathbb T:\nabla A\,dx\right)'
       +\frac12f^2\\
 &\quad\le C\left(h^2+\|\mathbb T\|_6^2
                      +\|T_{6/5}\|_{6/5}^2\right)
       +C\|F\|_3^2\left(h^2+\|\mathbb T\|_2^2\right).
 \end{split}
\]
The modified energy is compared with $D(A)$ at both endpoints by
\[
 \left|\int\mathbb T:\nabla A\,dx\right|
       \le\tfrac14D(A)+C\|\mathbb T\|_2^2.
\]
Integrating from $s_*$, rather than estimating an unknown supremum
on the right, therefore gives
\[
 \sup_{[\tau,2\tau]}h^2+\int_\tau^{2\tau}f^2\,ds
 \le C_T\left(\tau^{\beta-3}
        +\tau^{2\beta-7/2}+\tau^{3\beta-4}\right)
 \le C_T\tau^{\beta-3}.
\]
The elliptic estimate proves \eqref{ff:material-dyad}. Choosing an
averaging slice before an arbitrary compact positive-time interval
also gives the asserted bounds there.

Finally, homogeneous Sobolev and Gagliardo--Nirenberg imply
\[
 \|A\|_\infty\le C\|A\|_6^{1/2}\|\nabla A\|_6^{1/2}
       \le Ch^{1/2}\|\nabla A\|_6^{1/2}.
\]
Hence
\[
 \begin{split}
 \int_\tau^{2\tau}\sqrt{s}\,\|A(s)\|_\infty\,ds
 &\le C\tau\|h\|_{L^2(\tau,2\tau)}^{1/2}
               \|\nabla A\|_{L^2(\tau,2\tau;L^6)}^{1/2}\\
 &\le C_T\tau^{(2\beta-1)/4}.
 \end{split}
\]
Summation over $\tau=2^{-k-1}t$ proves
\eqref{ff:material-initial}.

To pass to the limit, the bounds on $A_n$ in $L^2_{\rm loc}L^6$
and the local strong convergence of $U_n$ identify
$A=\partial_tU+U\cdot\nabla U$ without multiplication or division
by $r$. Weak lower semicontinuity gives the bounds for
$\nabla A$, and the last interpolation argument proves
\eqref{ff:material-initial} for $A$ itself.
On a compact positive-time interval take a weak $L^2$ limit
$B$ of $\sqrt{r_n}D_{U_n}A_n$. The initialized mass equation
for the smooth approximations gives
\[
 \partial_t(r_nA_n)+\dv(r_nA_n\otimes U_n)
       =\sqrt{r_n}\,(\sqrt{r_n}D_{U_n}A_n).
\]
Strong local density convergence, local strong velocity convergence,
and the weak bounds for $A_n$ pass this identity to
\eqref{ff:weighted-second-material}. Replacing $B$ by
$B\mathbf1_{\{r>0\}}$ preserves the identity and decreases its
norm. This is precisely the weighted conclusion claimed.

\medskip
\noindent\emph{Identification of the material stress at vacuum infinity.}
When $\rho_\infty=0$, Corollary~\ref{ff:global-compactness}
also identifies the nonlinear stress in the limiting acceleration
equation. Fix $I\Subset(0,T)$ and write $F_n=\nabla U_n$,
$F=\nabla U$. The elliptic estimates and the common pressure
bound give $F_n$ bounded in $L^\infty(I;L^6)$, whereas the
corollary gives $F_n\to F$ in $L^2(I;L^2)$. In particular,
\[
\begin{aligned}
 \int_I\|F_n-F\|_4^4\,ds
 &\le \sup_I\|F_n-F\|_6^3
                   \int_I\|F_n-F\|_2\,ds\\
 &\le C_I|I|^{1/2}\|F_n-F\|_{L^2(I;L^2)}
       \longrightarrow0.
\end{aligned}
\]
Thus every quadratic gradient contraction in the explicit tensor
of \eqref{r3:cons-acc} converges strongly in $L^2(I\times\mathbb R^3)$.
For the pressure-gradient products, use the common pressure upper
bound and $P_n\to P$ in $C(\overline I;L^3)$ to obtain
\[
\begin{aligned}
 \|P_nF_n-PF\|_{L^2(I;L^2)}
 &\le C\|F_n-F\|_{L^2(I;L^2)}\\
 &\quad+\|P_n-P\|_{L^\infty(I;L^3)}
                         \|F\|_{L^2(I;L^6)}
 \longrightarrow0.
\end{aligned}
\]
The material tensors therefore satisfy
\begin{equation}\label{ff:material-stress-strong}
 \mathbb T(U_n,P_n)\longrightarrow\mathbb T(U,P)
       \quad\hbox{in }L^2(I\times\mathbb R^3).
\end{equation}

Set $B_n=\sqrt{r_n}D_{U_n}A_n$ and take the weak $L^2$
limit used in \eqref{ff:weighted-second-material}.
Passing to the limit in the exact acceleration equation uses
\eqref{ff:material-stress-strong}, the weak convergence of
$\nabla A_n$, and strong local convergence of $\sqrt{r_n}$.
It gives, in distributions,
\begin{equation}\label{ff:limiting-material-stress}
 \sqrt r\,B=\LL A+\dv\mathbb T(U,P).
\end{equation}
The same identity holds after choosing $B=0$ on $\{r=0\}$.
Together with \eqref{ff:weighted-second-material}, it identifies
the conservative weighted second material derivative with the
actual stress of the limit, without an additional stress defect.

The modified-energy cross term has the corresponding limit
after integration in time: for every $\phi\in C_c^\infty(I)$,
\[
 \int_I\phi(s)\int\mathbb T(U_n,P_n):\nabla A_n\,dx\,ds
 \longrightarrow
 \int_I\phi(s)\int\mathbb T(U,P):\nabla A\,dx\,ds.
\]
This follows by strong--weak $L^2$ duality and also identifies
its time derivative in distributions. It does not require
pointwise convergence of the cross term at fixed time endpoints.
The dyadic material bounds themselves pass by weak lower
semicontinuity, as above. The global strong convergence invoked
in this paragraph is asserted only for the vacuum construction.
\end{proof}

\subsection{Completion of the construction}

\begin{proof}[Proof of Theorem~\ref{ff:construction}]
Take the approximations of Lemma~\ref{ff:smooth-supply}.
Apply Lemma~\ref{ff:material} to obtain uniform additional
material estimates before extracting their weak limits.
For $\rho_\infty=0$, Lemma~\ref{ff:compactness} identifies their
pressure and yields a limit with the initialized mass and momentum
equations, renormalized continuity equation and initial energy
equality. For $\rho_\infty>0$, normalize the far-field density
and apply the proof of Lemma~\ref{prop:frac-compact}. That proof
uses convergence of the initial densities in $L^2$, of the
velocity lifts in $H^\beta$, and of the initial energies; it
does not use the particular convolution formula for the data.
These convergences were verified in Lemma~\ref{ff:smooth-supply}.
Its material derivative is identified as a distribution on the
whole space, rather than by division by the density.
Weak lower semicontinuity preserves \eqref{ff:budget} and the
density bound. Taking a diagonal subsequence on successive
finite time intervals gives the required global solution.
The additional material estimates, proved independently of
the higher initial norms in Lemma~\ref{ff:material}, can then
be passed to the same limit.
The bounded-compression flow also follows from
Section~\ref{sec:ref}: the pressure perturbation belongs to
$L^2\cap L^\infty$, the regular velocity has an integrable
Lipschitz seminorm, and \eqref{ff:velocity-infinity} and
\eqref{ff:flux-initial-modulus} control the initial interval.
All passages to the transported initial measure are local in
space and therefore do not require finite total mass.
\end{proof}

\begin{remark}[The initial velocity at positive far field]
\label{ff:positive-initial-space}
When $\rho_\infty>0$, the homogeneous initial velocity condition
and finite energy already imply $u_0\in L^2$. Indeed, for
$p_\beta=6/(3-2\beta)$, set
$B=\{\rho_0<\rho_\infty/2\}$. The relative energy gives
$|B|\leq C_{\rho_\infty}E_0$, while
$\dot H^\beta\hookrightarrow L^{p_\beta}$. Hence
\[
 \|u_0\|_2^2
 \leq\frac{4E_0}{\rho_\infty}
     +|B|^{2\beta/3}\|u_0\|_{p_\beta}^2
 \leq\frac{4E_0}{\rho_\infty}
     +C_{\rho_\infty,\beta}E_0^{2\beta/3}M^2.
\]
Thus $u_0\in H^\beta$ at positive far field. This recovery has
no counterpart at vacuum far field; neither $U\in L^2$ nor
$A\in L^2$ is built into the homogeneous construction there.
\end{remark}

\subsection{Homogeneous comparison estimates at vacuum infinity}
\label{ff:comparison}

The construction at $\rho_\infty=0$ does not provide an unweighted
$L^2$ bound for the velocity. We record the corresponding comparison
estimates separately. Let $(\varrho,v)$ be a finite-energy weak
solution with vacuum far field and let $(r,U)$ be a bounded-density
reference solution with the homogeneous material estimates above.
Assume that the initial density is common. In this subsection,
\[
 P=ar^\gamma,\qquad G=\nu\dv U-P,\qquad
 V_r=\nu^{-1}\Rop P,\qquad W=U-V_r.
\]
The competing density need not be bounded and no finite-total-mass
assumption is imposed. In particular, the available bounds are
\[
 \varrho\in L^\infty(0,T;L^\gamma),\qquad
 \sqrt\varrho\,v\in L^\infty(0,T;L^2),\qquad
 v\in L^2(0,T;\dot H^1),
\]
with the $L^6$ representative of the last space.

The saturated graph construction in
Corollary~\ref{lem:actual-log-graph} still applies. Its local mass
bound now follows from H\"older's inequality on unit balls, and
its action estimate is unchanged. Use the same coupling, permanent
cutoff $\theta$, and marks $S,R,b=\theta R^{\gamma-1}$, with
\[
 \Lambda(t)=\nu^{-1}\|G^-(t)\|_\infty
\]
in the definition of the moving threshold. The initial thresholds
are chosen larger than the two initial density bounds, as before.
The first hitting argument proves finiteness of the complementary
mass before introducing any pressure correction. The corrected
divergence is now $\nu\dv\widetilde U=G+q$, and hence the same
argument gives $\ell(t)\le Ct\Delta(t)$.

\begin{lemma}[Vacuum pressure complement]\label{ff:pressure-complement}
The pressure mark satisfies
\[
 0\le q\le C,\qquad
 \|q(t)\|_1=a\E b(t)\le a\int r(t)^\gamma\,dx.
\]
Put $y=\min(S,K)^{\gamma-1}$ and retain $F_c,H_c,\pi_E$ from
Section~\ref{sec:entropy}. With the value zero assigned to products
having factor $b=0$, the finite pressure complement is
\[
 B_0(t)=\frac a{\gamma-1}
       \E\left[b\left(1+\log\frac{S^{\gamma-1}}b\right)\right].
\]
It is absolutely continuous and satisfies
\begin{equation}\label{ff:pressure-complement-identity}
\begin{aligned}
 H_c+B_0+\frac1{\gamma-1}\int\pi_E\,dx
   &=\frac a{\gamma-1}\int\varrho^\gamma\,dx,\\
 B_0(0)&=\frac a{\gamma-1}\int\rho_0^\gamma\,dx,\\
 B_0'&=-\int q\dv v\,dx
   -a\E\left[b\log\frac{S^{\gamma-1}}b\,\dv U(Y)\right]-J.
\end{aligned}
\end{equation}
Here $J$ is the nonnegative killing term in
Proposition~\ref{lem:relative-pressure}, and
\[
 J+\|k\|_1+\|\kappa\|_1
       \le C\sqrt{H_cD(z)}.
\]
The pressure-tail and pressure-production estimates in
Lemma~\ref{piG:tails} hold with these definitions.
\end{lemma}

\begin{proof}
The $L^1$ bound for $q$ follows directly from its push-forward
definition and the $Y$-marginal. Boundedness follows from the
bounded marked $X$-marginal and the upper bound for $R$.
Thus $q\in L^\infty(0,T;L^1\cap L^\infty)$, so in particular
$q\in L^\infty L^2$ and $\nabla\Rop(q-P)\in L^\infty L^2$.
This defines the correction and $z$ in the homogeneous Sobolev
space. The weighted potential estimates subsequently give its
additional $L^2$ bound; that argument uses only bounded weighted
marginals and finite complementary mass.

The logarithmic term requires a dynamic estimate. On
$\{\theta(t)>0\}$, the logarithm has remained unsaturated on
$[0,t]$, and the common initial graph gives
\[
 \log\frac{S(t)}{R(t)}
 =-\int_0^t\bigl(\dv v(s,X(s))-\dv U(s,Y(s))\bigr)\,ds.
\]
Moreover, for $0\le s\le t$,
\[
 b(t)\le C_Tb(s),\qquad
 C_T=\exp\left((\gamma-1)
                   \int_0^T\|\dv U(s)\|_\infty\,ds\right),
\]
because $\theta$ is nonincreasing. Multiplication by $b(t)$,
Cauchy--Schwarz in time, and the bounded marked marginals imply
\begin{equation}\label{ff:dynamic-log}
 \E\left[b(t)\left|\log\frac{S(t)}{R(t)}\right|^2\right]
 \le C_Tt\int_0^t
       \bigl(\|\nabla v(s)\|_2^2+\|\nabla U(s)\|_2^2\bigr)\,ds.
\end{equation}
For example, the competitor term is bounded by
$a^{-1}\int q(s)|\dv v(s)|^2\,dx$; the reference term is
bounded by $\int r(s)^\gamma|\dv U(s)|^2\,dx$.
The identities and nonnegative estimates can first be integrated
over an increasing exhaustion of path space by sets of finite
measure. Tonelli's theorem and monotone convergence then recover
the displayed global estimate. In particular, no integrability
assumption on $\varrho|\log\varrho|$ is used.

Since $\theta|\log\theta|^2\le C(1-\theta)$, and $R$ is
bounded, the identity
\[
 \log\frac{S^{\gamma-1}}b
       =(\gamma-1)\log\frac SR-\log\theta
\]
and~\eqref{ff:dynamic-log} yield
\begin{equation}\label{ff:log-coefficient}
 \left\|b\log\frac{S^{\gamma-1}}b\right\|_{L^2(d\eta)}^2
 \le C_T\left[t\int_0^t
       (\|\nabla v\|_2^2+\|\nabla U\|_2^2)\,ds+\ell(t)\right].
\end{equation}
There is also an $L^1(d\eta)$ bound. For the ratio $S/R$, use
Cauchy--Schwarz with measure $b\,d\eta$ and the bound on $\E b$;
for $\log\theta$, use $\theta|\log\theta|\le C(1-\theta)$.
Consequently $B_0$ is finite. The remaining nonnegative term is
integrable because $\E y\le\int\varrho^\gamma\,dx$.
Adding the integrands gives the first identity
in~\eqref{ff:pressure-complement-identity} before integration.
The physical energy bounds, the absolute first-hitting bound
for $\ell$, and~\eqref{ff:dynamic-log} also give
$\sup_{0\le t\le T}H_c(t)<\infty$. This bound precedes and
does not use a relative energy inequality or a source estimate
involving $H_c$.

On each path the product rule gives
\[
\begin{aligned}
 \frac{d}{dt}\left[b\left(1+
                       \log\frac{S^{\gamma-1}}b\right)\right]
 & =-(\gamma-1)b\dv v(X)\\
 &\quad-(\gamma-1)b\log\frac{S^{\gamma-1}}b\,\dv U(Y)\\
 &\quad+R^{\gamma-1}\theta'\log\frac{S^{\gamma-1}}b.
\end{aligned}
\]
The first term integrates as $q\dv v/a$, in $L^1$ of space
and time. The second is integrable by
\eqref{ff:log-coefficient}, the reference marginal, and
$\dv U\in L^2(0,T;L^2)$. The square cutoff at extinction
justifies the chain rule through $\theta=0$.
On the support of $-\theta'$, the same fixed gap between $S$
and $R$ as in Proposition~\ref{lem:relative-pressure} gives
$F_c\ge c>0$. Its proof of the bound for $J,k,\kappa$ therefore
applies without alteration. All path derivatives are absolutely
integrable, so Fubini's theorem gives absolute continuity with
the initial path value. At time zero, $S=R=\rho_0$ and
$\theta=1$, which proves the stated initial value.

The scalar convexity and conditional-variance arguments proving
Lemma~\ref{piG:tails} are unchanged. Their integrability now
uses $q,P\in L^1\cap L^\infty$, rather than their centered
versions. For instance,
$\E[P(Y)^2]=a^2\int r^{2\gamma+1}\,dx<\infty$, and on
$S\le K$ the bounded $X$-marginal controls the analogous square
integral of $q(X)$. The contribution from $S>K$ has finite
path measure. This verifies all the pairings in that argument.
\end{proof}

\begin{lemma}[Homogeneous pressure-potential testing]
\label{ff:joint-testing}
Set $V=\nu^{-1}\Rop q$ and
$\widetilde U=U+\nu^{-1}\Rop(q-P)$. Then
\[
 V,V_r\in L^\infty(0,T;L^2\cap L^6\cap L^\infty),
 \qquad
 V_t,(V_r)_t\in L^2(I;L^2\cap L^6)
\]
on every compact positive-time interval $I$. Their $L^2$ time
representatives extend absolutely continuously to zero.
The potential part of the hypotheses of
Lemma~\ref{prop:R2-joint-abstract} holds for spatial
mollifications of $V$, with
\begin{equation}\label{ff:joint-coefficient}
 b_0=1+\|\widetilde U\|_6+\|\widetilde U\|_\infty
                  +\|\dv U\|_\infty+\|\nabla U\|_2.
\end{equation}
The remaining mixed-momentum and comparison-quantity inputs
are verified in Lemma~\ref{ff:mixed-regular}. Thus the abstract
joint estimate requires no unweighted $L^2$ bound for $v,U$, or $z$.
\end{lemma}

\begin{proof}
The homogeneous potential estimate
$\|\Rop f\|_2\le C\|f\|_{6/5}$ and
$q,P\in L^1\cap L^\infty$ give the $L^2$ bounds.
The $L^6$ and uniform bounds follow from the same estimates
used in Lemma~\ref{piJ:joint}. For the pressure source, the
push-forward formula gives
\[
 \|F_U\|_1\le\int P|\dv U|\,dx
       \le\|P\|_2\|\dv U\|_2,
 \qquad \|F_U\|_2\le C\|\dv U\|_2.
\]
Interpolation to $L^{6/5}$ therefore gives
\[
 \|\Rop F_U\|_2+\|\Rop F_U\|_6
       \le C\|\dv U\|_2.
\]
Also $q^2\le C\varrho$, while $qv\in L^2(I;L^6)$ by
boundedness of $q$ and the homogeneous velocity bound. The
source estimates in Lemma~\ref{ff:pressure-complement} give
\[
 \|\Rop\kappa\|_2\le C H_c^{1/3}\sqrt{D(z)},
 \qquad \|\Rop\kappa\|_6\le C\sqrt{D(z)}.
\]
Apply $\Rop$ to the transported pressure equation. These
estimates prove the assertions about $V_t$. For $V_r$, use
$P^2\le Cr$, the reference kinetic energy, and the same argument
with $P\dv U$ and no killing term. No polynomial ambiguity
remains because the potentials and their primitives lie in
spaces of finite exponent. The interpolation argument in
Lemma~\ref{lem:q-endpoints} also gives uniform-norm time
continuity of these potentials up to zero.

The derivative decomposition in Lemma~\ref{piJ:joint} is
unchanged, with $q$ in place of $q-a$. For $p\ge6$,
\[
 \|q\widetilde U\|_p
       \le C(\|\widetilde U\|_6+\|\widetilde U\|_\infty).
\]
Thus interpolation from $L^6$, together with the multiplier
bound $Cp$, supplies the required estimates for $F_{1,j}$.
The bounds for $F_{2,j}$ and $F_{3,j}$ use only
$q^2\le C\varrho$ and $\|\kappa\|_2\le C\sqrt{D(z)}$.
The coefficient~\eqref{ff:joint-coefficient} is integrable by
homogeneous Sobolev embedding, the material estimates, and
the bounded correction; also
$\int_0^{T'}\|\widetilde U\|_\infty^2\,ds<\infty$.
Finally, inspection of the abstract lemma shows that its velocity
input is precisely $\|z\|_6^2\le CD(z)$, with no $L^2$ norm.
This verifies all the potential inputs of the abstract joint estimate.
\end{proof}

\begin{lemma}[Weighted material testing through the coupling]
\label{ff:weighted-material-testing}
At every admissible positive time,
\begin{equation}\label{ff:weighted-acceleration}
 \int\varrho_{\rm w}|A|^2\,dx
 \le 2\int r|A|^2\,dx
                +C\delta_3^2\|\nabla A\|_6^2.
\end{equation}
The same estimate holds with $A$ replaced by $U$.
Consequently the left side of~\eqref{ff:weighted-acceleration}
is integrable on compact positive-time intervals. If $J_\epsilon$
is a smooth approximate identity, then
\begin{equation}\label{ff:homogeneous-mollification}
 \|J_\epsilon*f-f\|_2
       \le C\epsilon\|\nabla f\|_2,
 \qquad f\in\dot H^1,
\end{equation}
even when $f\notin L^2$.
In particular the spatial regularizations of $A$ converge in
$L^2(I;L^2(\varrho_{\rm w}\,dx))$ for every such interval $I$.
\end{lemma}

\begin{proof}
The marginal identities and the two-point Sobolev inequality give
\[
 \begin{aligned}
 \int\varrho_{\rm w}|A|^2\,dx
 &=\E[\theta|A(X)|^2]\\
 &\le2\E[\theta|A(Y)|^2]
       +2\E[\theta|A(X)-A(Y)|^2]\\
 &\le2\int r|A|^2\,dx
       +C\delta_3^2\|\nabla A\|_6^2.
 \end{aligned}
\]
In the last step apply H\"older's inequality with exponents
$3/2$ and $3$, the $L^6$ maximal-function estimate, and the
two bounded marked marginals. All quantities are finite by
the positive-time material bounds. The proof for $U$ is the
same. Formula~\eqref{ff:homogeneous-mollification} follows
first for compactly supported smooth $f$ by integrating its
gradient along line segments and then by density in $\dot H^1$.
Since $\varrho_{\rm w}$ is bounded, it also proves the asserted
weighted convergence.

These estimates give finite weighted square integrals of
$U$ and $\widetilde U$ on positive-time slices. On the
complementary density, use its finite mass and the bounded
reference velocity. In particular, $K_z$ is finite without
an unweighted velocity bound. They also give
\[
 U_t=A-U\cdot\nabla U
       \in L^2(I;L^2(\varrho_{\rm w}\,dx)),
\]
and the same statement for $\widetilde U_t$, since the
pressure-correction time derivative belongs to $L^2(I;L^2)$.
For that derivative the space--time weighted norm means
\[
 \int_I\int\varrho_{\rm w}(s,x)|\widetilde U_t(s,x)|^2\,dx\,ds.
\]
The statements concern the actual distributional derivatives;
no division by a possibly vanishing density is involved.
\end{proof}

\subsection{Closed-interval tests at vacuum far field}
\label{ff:closed-interval}

We continue with the actual mass coupling and transported pressure
of Section~\ref{ff:comparison}. All endpoints below belong to a
common full-measure set of density graph, energy and Lebesgue times.
No kinetic equation is assigned to either part of the split mass.

\begin{proposition}[Kinetic testing in homogeneous spaces]
\label{ff:kinetic-testing}
Let $I=[\tau,t]\Subset(0,T)$ and put $B=\widetilde U$,
$B_\epsilon=J_\epsilon*B$, where the same smooth approximate
identity is used in both weak tests. Define
\[
 J_B(s)=\int\left(\frac12\varrho|B|^2-\varrho v\cdot B\right)(s),
 \qquad
 Q_c(s)=\frac12\int\varrho_{\rm c}(s)|B(s)|^2.
\]
These quantities are finite at the chosen endpoints. The limit
\begin{equation}\label{ff:canonical-complement-work}
 \mathfrak C_I(B)
 =\lim_{\epsilon\downarrow0}
       \int_I\!\int\varrho_{\rm c}v\cdot D_vB_\epsilon
\end{equation}
exists, is finite, and is independent of the approximate identity.
It satisfies
\begin{equation}\label{ff:closed-kinetic-identity}
\begin{aligned}
 [J_B]_\tau^t={}&
 -\int_I\!\int\varrho_{\rm w}z\cdot D_vB
 -\mathfrak C_I(B)+[Q_c]_\tau^t
 -\frac12\int_I\!\int k|B|^2\\
 &-\int_I\!\int p(\varrho)\dv B
       +\int_I\mathfrak b(v,B)\,ds .
\end{aligned}
\end{equation}
The weighted integral in the first line is an ordinary integrable
product. Formula~\eqref{ff:canonical-complement-work} defines only
the joint complementary material pairing; it does not assert
separate integrability of its time and convective parts in the
limit.

For almost every time, the elliptic identity may be paired with
$z$ in $\dot H^{-1}$--$\dot H^1$, and gives
\begin{equation}\label{ff:elliptic-weighted-cancellation}
\begin{aligned}
 &D(z)-D(v)+\mathfrak b(v,B)
              -\int\varrho_{\rm w}z\cdot D_vB\\
 &\quad=\langle(r-\varrho_{\rm w})A,z\rangle
       -\int\varrho_{\rm w}z\cdot(D_vB-A)
       -\int q\dv z.
\end{aligned}
\end{equation}
Every term on the right is integrable on $I$.
\end{proposition}

\begin{proof}
\medskip
\noindent\emph{Step 1: Representatives and weighted bounds.}
The elliptic decomposition and the positive-time material estimates
give $\nabla U\in L^\infty(I;L^2\cap L^6)$ and
$A\in L^2(I;L^6)$. Hence
\[
 U_t=A-U\cdot\nabla U\in L^2(I;L^6),
 \qquad U\in C(I;L^6).
\]
The same assertions hold for $B$, by
Lemma~\ref{ff:joint-testing}; also $c_t\in L^2(I;L^2)$.
Ball averaging applied to $f=B(s)-B(s')$ gives
\[
 \|f\|_\infty
 \le CR^{-1/2}\|f\|_6+CR^{1/2}\|\nabla f\|_6.
\]
The uniform gradient bound therefore implies
$B\in C(I;C_b)$. This selects its endpoint values without
assuming $B\in L^2$.

Lemma~\ref{ff:weighted-material-testing}, the absolute displacement
bounds, and boundedness of $g$ and $\|\nabla U\|_6$ on $I$ give
\begin{equation}\label{ff:weighted-test-budget}
 \sup_{s\in I}\int\varrho(s)|B(s)|^2
       +\int_I\!\int\varrho_{\rm w}|B_t|^2<\infty.
\end{equation}
For the complementary density use its finite mass and boundedness
of $B$. For the weighted time derivative use
$B_t=A-U\cdot\nabla U+c_t$: its first term has the weighted
bound in Lemma~\ref{ff:weighted-material-testing}, while the last
two belong to $L^2(I;L^2)$.

The homogeneous mollification inequality gives
\begin{equation}\label{ff:kinetic-mollification-limits}
\begin{gathered}
 \sup_{s\in I}\|B_\epsilon(s)-B(s)\|_2
       \le C\epsilon\sup_I\|\nabla B\|_2\longrightarrow0,\\
 B_\epsilon\longrightarrow B\quad\hbox{in }C(I;L^6\cap C_b),\\
 \partial_sB_\epsilon-\partial_sB
       \longrightarrow0\quad\hbox{in }L^2(I;L^2),\\
 \nabla B_\epsilon\longrightarrow\nabla B
       \quad\hbox{in }L^2(I;L^2\cap L^3).
\end{gathered}
\end{equation}
The third convergence is a convergence of differences: for the
acceleration part use
$\|J_\epsilon*A-A\|_{L^2L^2}
 \le C\epsilon\|\nabla A\|_{L^2L^2}$, and for
$U\cdot\nabla U$ and $c_t$ use their global $L^2L^2$ bounds.
It does not imply $B_t\in L^2L^2$. For fixed $\epsilon$,
$B_\epsilon-B\in W^{1,2}(I;L^2)$; its continuous representative
extends the first estimate to the endpoints.
In particular, because $\varrho_{\rm w}$ is bounded,
\[
 \|\sqrt{\varrho_{\rm w}}\,
       (\partial_sB_\epsilon-\partial_sB)\|_{L^2(I\times\mathbb R^3)}
       \longrightarrow0.
\]
The limit derivative itself has the weighted norm in
\eqref{ff:weighted-test-budget}; its unweighted $L^2$ norm
is not assumed.

\medskip
\noindent\emph{Step 2: The global weak tests at fixed scale.}
For fixed $\epsilon$, spatial smoothing gives
$B_\epsilon,\nabla B_\epsilon\in L^\infty(I;L^6\cap L^\infty)$
and $\partial_sB_\epsilon\in L^2(I;L^\infty)$.
By~\eqref{ff:weighted-test-budget} and
\eqref{ff:kinetic-mollification-limits}, both
$\int\varrho|B_\epsilon|^2$ and
$\int_I\int\varrho_{\rm w}|\partial_sB_\epsilon|^2$ are finite.
On $\varrho_{\rm w}$, Cauchy--Schwarz with the mass weight
therefore justifies the time pairings with momentum and with
$B_\epsilon$. On $\varrho_{\rm c}$, finite complementary mass,
its finite kinetic energy and the fixed-scale uniform bounds
justify those pairings. The convective pairings are integrable
because $\nabla B_\epsilon$ is bounded and
\[
 \int\varrho|v||B_\epsilon|
 \le\|\sqrt\varrho v\|_2
       \|\sqrt\varrho B_\epsilon\|_2.
\]
Thus the closed-interval tests can first be performed with compact
spatial cutoffs, removing time smoothing at fixed spatial scale.

For a cutoff at radius $N$, the momentum flux error is at most
\[
 \frac{C}{N}\|B_\epsilon\|_\infty
       \int_I\!\int\varrho|v|^2\,dx\,ds.
\]
The continuity flux error is at most
\[
 \frac C N\|B_\epsilon\|_{L^\infty_{t,x}}
       \int_I\|\sqrt\varrho v\|_2
                 \|\sqrt\varrho B_\epsilon\|_2\,ds.
\]
The pressure error tends to zero because
$p(\varrho)\in L^\infty L^1$. The viscous error tends to zero
by the annulus estimate~\eqref{ff:viscous-spatial-tail}, with
$\nabla v$ and $B_\epsilon$ in place of $\nabla U$ and $U$.
Endpoint terms converge by integrability of their weighted products.
For complementary continuity the source uses $k\in L^1_{t,x}$
and the bounded square field. No global $L^2$ norm of the test
field itself is used in this exhaustion.

The two global tests yield the fixed-scale identity
\[
 [J_{B_\epsilon}]_\tau^t
 =-\int_I\!\int\varrho(v-B_\epsilon)\cdot D_vB_\epsilon
  -\int_I\!\int p(\varrho)\dv B_\epsilon
  +\int_I\mathfrak b(v,B_\epsilon)\,ds.
\]
Testing complementary continuity with $|B_\epsilon|^2/2$
replaces its contribution by
\[
 -\int_I\!\int\varrho_{\rm c}v\cdot D_vB_\epsilon
 +[Q_{c,\epsilon}]_\tau^t
 -\frac12\int_I\!\int k|B_\epsilon|^2.
\]

\medskip
\noindent\emph{Step 3: Limits and the joint complementary pairing.}
The endpoint products converge by
\eqref{ff:kinetic-mollification-limits}, using bounded
$\varrho_{\rm w}$, finite $\varrho_{\rm c}$ mass and the
weighted kinetic bounds. The source term converges by the uniform
spatial convergence and $k\in L^1_{t,x}$.
For the weighted time pairings use the strong $L^2$ convergence
of the derivative differences and
$\sqrt{\varrho_{\rm w}}v\in L^\infty L^2$, together with
\eqref{ff:weighted-test-budget}. For the weighted convection use
\[
 \varrho_{\rm w}v\otimes v\in L^2(I;L^{3/2}),
 \qquad \varrho_{\rm w}v\in L^\infty(I;L^2).
\]
The first follows by interpolating the weighted kinetic bound with
$\sqrt{\varrho_{\rm w}}v\in L^2L^6$; it pairs with strong
$L^2L^3$ convergence of the gradient. The second handles the
terms containing $B_\epsilon$, using its uniform convergence
and strong $L^2L^2$ gradient convergence.

Since $\nu\dv B=G+q$, the mollified divergences are bounded
by an $L^1(I)$ function in the spatial uniform norm. Their
almost-everywhere convergence therefore passes the pressure term
against $p(\varrho)\in L^\infty L^1$. The viscous pairing passes
by strong $L^2L^2$ gradient convergence. Every term in the
fixed-scale identity other than the joint complementary material
pairing has now converged to an ordinary, finite, uniquely
specified quantity. Solving that identity for the remaining
pairing proves~\eqref{ff:canonical-complement-work}, including
independence of the approximate identity, and yields
\eqref{ff:closed-kinetic-identity}.

\medskip
\noindent\emph{Step 4: Agreement of the weighted integral with duality.}
The equations imply
\[
 rA=\LL U-\nabla P\in\dot H^{-1},\qquad
 (r-\varrho_{\rm w})A\in\dot H^{-1}.
\]
The second assertion is Lemma~\ref{prop:frac-inertia}, whose
proof uses only homogeneous spaces and the two bounded marked
marginals. Their difference shows that
$\varrho_{\rm w}A\in\dot H^{-1}$. Its dual pairing with $z$
equals the weighted integral. Indeed, $z$ belongs to
$\dot H^1\cap L^2(\varrho_{\rm w}dx)$. Cut it off at radius
$N$; the gradient error is controlled by
$\|z\|_{L^6(B_{2N}\setminus B_N)}$, and the weighted error
by the tail of $\varrho_{\rm w}|z|^2$. Then mollify the fixed
compactly supported field. Boundedness of $\varrho_{\rm w}$
gives simultaneous convergence in both norms. Pairing with
$\varrho_{\rm w}A$ in duality and with $\sqrt{\varrho_{\rm w}}A$
in weighted $L^2$ gives the same limit.

Now $\LL B=rA+\nabla q$ and symmetry of $\mathfrak b$ give
\[
 D(z)-D(v)+\mathfrak b(v,B)
 =-\mathfrak b(z,B)
 =\langle rA,z\rangle-\int q\dv z.
\]
Subtract the weighted material pairing and use the equality just
proved to obtain~\eqref{ff:elliptic-weighted-cancellation}.
Its inertial difference is integrable by
Lemma~\ref{prop:frac-inertia}. Moreover,
\[
 D_vB-A=c_t+(v-U)\cdot\nabla U+v\cdot\nabla c
       \in L^2(I;L^2),
\]
since $v,U\in L^2(I;L^6)$ and
$\nabla U,\nabla c\in L^\infty(I;L^3)$.
The remaining weighted integral and pressure pairing are therefore
integrable. This proves the proposition.
\end{proof}

\begin{lemma}[Mixed momentum and regular material work at vacuum]
\label{ff:mixed-regular}
The mixed momentum equation and bounds in
Lemma~\ref{lem:R2-prefix} hold at vacuum far field, with
$p(\varrho),q,P$ in place of their centered versions and with
$z\in L^2\dot H^1$. The potential estimates of
Lemma~\ref{ff:joint-testing} consequently verify the complete
hypotheses of Lemma~\ref{prop:R2-joint-abstract}.
For the regular velocity $W=U-\nu^{-1}\Rop P$, the complementary
pairing with $D_vW_\epsilon$ converges, and its absolute value is
bounded by $C\int_I k_W Z$, for an integrable coefficient
$k_W$ independent of the comparison endpoints. The terminal
square estimate~\eqref{r3:eq:terminal-kinetic} also holds.
\end{lemma}

\begin{proof}
The comparison quantities are finite before using a relative
energy inequality: use the physical energies, the absolute
displacement and mass-loss bounds, Lemma~\ref{ff:pressure-complement}
and~\eqref{ff:weighted-test-budget}. Thus the definition
\eqref{r3:eq:comparison-quantity} is meaningful. The estimates
for complementary mass, momentum, pressure and flux in Step~1
of Lemma~\ref{lem:R2-prefix} use only these quantities and
$\|z\|_6^2\le CD(z)$. Its additional inhomogeneous $H^1$
statement is not needed.

The weighted continuity product with $B$ is justified locally by
$B_t\in L^2L^2_{\rm loc}$ and the bounded weighted density.
The global identification uses the weighted derivative bounds
in~\eqref{ff:weighted-test-budget}. It gives exactly
\[
 \partial_s(\varrho_{\rm w}B)
 +\dv(\varrho_{\rm w}B\otimes v)
 =\varrho_{\rm w}D_vB-kB.
\]
Subtracting it from total momentum yields the same stress and
source as before:
\[
 S_m=T(z)-(p(\varrho)-q-\Pi)I_3+\Rop((r-\varrho_{\rm w})A),
 \qquad B_m=-\varrho_{\rm w}(D_vB-A)+kB.
\]
Every term in the algebraic material identity
\eqref{r3:eq:comparison-acceleration} has the same homogeneous
meaning, with $q$ replacing $q-a$. In estimating $N$, use
$\|Pc\|_2\le\|P\|_6\|c\|_3$; the remaining products use
$c\in L^2\cap L^3$, $z\in L^6$, the weighted kinetic norm,
and the pressure-source potential bounds. In particular,
\[
 \|\varrho_{\rm w}(D_vB-A)\|_2
 \le C\bigl((1+L_0)\sqrt{K_z}
      +L_0(\chi_2+\chi_3)+\sqrt D\bigr).
\]
The time integration in Step~4 of that lemma is unchanged,
using $\chi_2^2+\chi_3^2\le CsZ(s)$,
$L_0\in L^1$, and $B\in L^2L^\infty$. This proves
\eqref{r3:eq:mixed-bounds}. Local distributional continuity of
the total momentum and the weighted continuity product, with
$B\in C(I;C_b)$, supplies the common endpoint representative.
Together with Lemma~\ref{ff:joint-testing}, these are all the
inputs of the abstract joint estimate.

For the regular component, the pressure equation gives
\[
 \nu D_UW_\alpha
 =\nu A_\alpha-\sum_k[U_k,\partial_k\Rop_\alpha]P
                 +(\gamma-1)\Rop_\alpha(P\dv U).
\]
The near-field log-Lipschitz kernel estimate and the far-field
$L^2$ estimate used in Lemma~\ref{lem:R2-Wterminal} imply
\[
 \|D_UW\|_\infty
 \le\|A\|_\infty+C(L_0+\|U\|_\infty+\|\nabla U\|_2).
\]
On $I$, one has $W_t\in L^2(L^6\cap L^\infty)$ and
$\nabla W\in L^2W^{1,6}$. Fix
$1<\gamma_*\le\min\{\gamma,3/2\}$, so that
$b_*=2\gamma_*/(\gamma_*-1)\ge6$. Spatial mollification then
converges in $L^2L^{b_*}$ for $W_t$ and in $L^2C_b$ for
$\nabla W$. These are the required dualities with
$\varrho_{\rm c}v\in L^\infty L^{b_*'}$ and
$\varrho_{\rm c}v\otimes v\in L^\infty L^1$.
The same decomposition of $D_vW$ proves the claimed bound,
with
\[
 k_W=C\left[\sqrt{s}
       (\|A\|_\infty+L_0+\|U\|_\infty+\|\nabla U\|_2)
           +(1+\sqrt{s}\|U\|_\infty)L_0\right]\in L^1.
\]
The terminal-square proof uses only
$\sqrt\ell\le C\int_0^t\sqrt D$ and
$\|B(t)\|_\infty^2\le C(1+t^{\beta-3/2})$.
It therefore gives~\eqref{r3:eq:terminal-kinetic} without change.
\end{proof}

\subsection{The vacuum comparison and its initial trace}
\label{ff:vacuum-uniqueness-section}

We use the initial energy traces in Lemma~\ref{lem:preparation}
with $\rho_\infty=0$.

\begin{theorem}[Comparison at vacuum far field]
\label{ff:vacuum-comparison}
Let $\mu,\nu,a>0$, $\gamma>1$ and $\frac12<\beta\le1$.
Suppose that $(r,U)$ is a finite-energy weak solution at vacuum
far field with bounded density and a bounded initial density.
Assume that its material derivative is
$A=\partial_tU+U\cdot\nabla U$ on the whole space, that
$rA=\LL U-\nabla p(r)$, and that the homogeneous time-weighted
estimate \eqref{ff:budget} holds on every interval $(0,T')$,
$T'<T$. Assume also
$A\in L^2_{\rm loc}((0,T);W^{1,6})$ and
\[
 \int_0^t\sqrt{s}\,\|A(s)\|_\infty\,ds
       \le C_{T'}t^{(2\beta-1)/4},
 \qquad 0<t\le\min\{1,T'\}.
\]
Then every finite-energy weak
solution $(\varrho,v)$ at vacuum far field with the same
initial density and momentum satisfies
\[
 \varrho=r,\qquad v=U\quad\hbox{a.e. on }(0,T)\times\mathbb R^3.
\]
No density upper bound or finite-total-mass condition is
imposed on $(\varrho,v)$.
Consequently, the reference solution in
Theorem~\ref{ff:construction} is the unique finite-energy weak
solution with its data also when $\rho_\infty=0$.
\end{theorem}

\begin{proof}
Fix $T'<T$. Use the initialized graph coupling, permanent
weight and common representatives from Section~\ref{ff:comparison}
and Proposition~\ref{ff:kinetic-testing}. The correction,
displacements, $K_z$, $H_c$, $\pi_E$, $E_c$ and $Z$ are
defined as in Sections~\ref{sec:displacement} and
\ref{sec:frac-ledger}, with
\[
 E_c=\frac12K_z+H_c+\frac1{\gamma-1}\int\pi_E.
\]
Write $Z=Z_\tau$ to remember that its definition includes the
left endpoint $\tau$. The physical energies give the absolute displacement bounds,
and the uncorrected first-hitting estimate gives finite
complementary mass before the correction is introduced.
Lemma~\ref{ff:pressure-complement} gives a bound on $H_c$
independent of the comparison inequality. The coupling estimate
for $U$ in Lemma~\ref{ff:weighted-material-testing}, together
with $\delta_3^2\|\nabla U\|_6^2\le C(s^{3/2}+s^{\beta-1/2})$,
bounds the weighted comparison kinetic energy near zero.
The complementary contribution is controlled by
$\ell\|U\|_\infty^2\le C(s+s^{\beta-1/2})\Delta(s)$.
For $c$ use its $L^2$ and uniform bounds, splitting the
competing density at a fixed threshold. Thus $Z\le C_*$
on every interval $[\tau,T']$, with $C_*$ independent of $\tau$.

\medskip
\noindent\emph{Step 1: Joint kinetic testing and dissipation.}
Use Proposition~\ref{ff:kinetic-testing}, the initial-time
energy inequality and the complement $B_0$ in place of
$\widehat B$. At endpoints,
\[
 \mathcal E+J_B-B_0=E_c,
 \qquad
 \mathcal E=\int\left(\frac12\varrho|v|^2
                     +\frac a{\gamma-1}\varrho^\gamma\right).
\]
The complementary source $-\frac12\int k|B|^2$ and the
initial complementary square have favorable signs.
Lemma~\ref{ff:mixed-regular} verifies all the hypotheses of
the abstract joint estimate and the regular-component bound.
By linearity at the common smoothing scale, the canonical
complementary work from
\eqref{ff:canonical-complement-work} is the sum of the regular
work and the pressure-potential work. The former converges
as an ordinary integral, and the latter inherits the abstract
joint bound by taking the limit. The terminal square is
estimated by \eqref{r3:eq:terminal-kinetic}.
The elliptic cancellation is exactly
\eqref{ff:elliptic-weighted-cancellation}; no unweighted
$L^2$ pairing between $rA$ and $z$ is used.

\medskip
\noindent\emph{Step 2: The vacuum pressure algebra.}
Differentiate $-B_0$ using
\eqref{ff:pressure-complement-identity}. The pressure terms
left after the elliptic cancellation are
\[
 -\int(p(\varrho)-q)\dv B
 +a\E\left[b\log\frac{y}{b}\,\dv U(Y)\right]+J.
\]
On $b>0$, $y=S^{\gamma-1}$, while terms with factor $b=0$
are assigned value zero. Using
\[
 p_c-q=a\varrho\E[y-b\mid X],\qquad
 \nu\dv B=G+q,\qquad \nu\dv U=G+P,
\]
the displayed expression equals
\begin{equation}\label{ff:pressure-cancellation}
\begin{aligned}
 &-\int\pi_E\dv B-\frac1\nu\mathcal P_c+J
       -(\gamma-1)\E[F_c\dv U(Y)]\\
 &\hspace{10mm}
       -\frac a\nu\E[(y-b)(G(X)-G(Y))],
\end{aligned}
\end{equation}
where $\mathcal P_c=a\E[(y-b)(q(X)-p(R))]\ge-C\ell$.
All pairings are finite by Lemma~\ref{ff:pressure-complement}.
In the last term split
$y-b=\theta(y-R^{\gamma-1})+(1-\theta)y$.
Scalar convexity bounds the squared first factor in
$L^2(\theta\,d\eta)$ by $C(H_c+\ell)$, while the two-point
estimate gives
\[
 \E[\theta|G(X)-G(Y)|^2]
       \le C\delta_3^2\|\nabla G\|_6^2
       \le C\delta_3^2h^2.
\]
The unmarked part is bounded by $CL_0\ell$.
The pressure contribution is therefore at most
\[
 \alpha D+C_\alpha(1+L_0+s^{2-\beta}h^2)Z
\]
for every $\alpha>0$.

\medskip
\noindent\emph{Step 3: The inertial terms and scalar inequality.}
The remaining terms of
\eqref{ff:elliptic-weighted-cancellation} are estimated by
the homogeneous inertial bound and the mixed-momentum
calculation in Lemma~\ref{ff:mixed-regular}:
\[
\begin{aligned}
 |\langle(r-\varrho_{\rm w})A,z\rangle|
 &\le\alpha D+
       C_\alpha(s^{2-\beta}h^2+sgh)Z,\\
 \left|\int\varrho_{\rm w}z\cdot(D_vB-A)\right|
 &\le\alpha D+C_\alpha(1+L_0)Z .
\end{aligned}
\]
In the second estimate the weight is retained on the
$z\cdot\nabla W$ term; the remaining terms pair in $L^2$.
Choosing $\alpha$ small, the joint and terminal estimates
therefore give
\[
 E_c(t)+c_1(\Delta(t)-\Delta(\tau))
 \le C_\epsilon b_\tau+\epsilon Z(t)
       +C_\epsilon\int_\tau^t k_\beta(s)\Psi(Z(s))\,ds,
\]
with the same definition of $b_\tau$ as in
Corollary~\ref{piJ:interval}, using the vacuum mechanical
energy for its slack. An integrable coefficient is
\[
\begin{aligned}
 k_\beta=C_{T'}[{}\,&1+L_0+b_0+\|B\|_\infty^2+k_W
       +s^{2-\beta}h^2+sgh+|\log s|\\
 &+s^{-(2-\beta)/2}+s^{-2(2-\beta)/3}
       +s^{\beta-1/3}+s^{\beta-2/3}],
\end{aligned}
\]
where $b_0$ is \eqref{ff:joint-coefficient}.
Homogeneous Sobolev controls its $\|B\|_6$ term.
The weighted Cauchy--Schwarz estimate
\[
 sgh=s^{\beta-1/2}
       (s^{1-\beta}g^2)^{1/2}(s^{2-\beta}h^2)^{1/2}
\]
proves integrability of the mixed material term.
The remaining coefficients are controlled by the established
reference estimates; the largest displacement singularity is
$s^{-2(2-\beta)/3}$, integrable because $\beta>1/2$.

The displacement estimate of
Lemma~\ref{prop:frac-displacement} uses only homogeneous
velocity norms, bounded marked marginals and the relative
potentials. It applies with $P$ in place of $P-a$.
Taking the essential supremum over intermediate comparison
times, adding that estimate and choosing $\epsilon$ small
absorbs the $Z(t)$ terms and gives
\begin{equation}\label{ff:vacuum-osgood}
 Z(t)\le Cb_\tau+
          C\int_\tau^t k_\beta(s)\Psi(Z(s))\,ds .
\end{equation}

\medskip
\noindent\emph{Step 4: The common initial anchor.}
Lemma~\ref{lem:preparation} applies to both solutions.
It gives convergence of their kinetic and internal energies
and of the competing energy slack. Since
$\nabla c$ is uniformly bounded in $L^2$,
\[
 \Delta(s)\le C\left(
          \int_0^sD(v)\,dt+s+s^\beta\right)\longrightarrow0.
\]
The absolute displacements give $Y_\beta(s)\to0$.
The weighted potential estimate implies
$\|c(s)\|_2\le C(\delta_2+\ell^{5/6})\to0$; interpolation
with its uniform $W^{1,p}$ seminorm, $p>3$, gives
$\|c(s)\|_\infty\to0$. Splitting at $\varrho=K$ yields
\[
 \int\varrho|c|^2
 \le K\|c\|_2^2+
       \|c\|_\infty^2\int_{\{\varrho>K\}}\varrho
 \longrightarrow0.
\]

For the velocity comparison put $u_0=m_0/\rho_0$ on
$\{\rho_0>0\}$ and $u_0=0$ on initial vacuum. This physical
velocity lift belongs to $L^2(\rho_0dx)$ by finite energy.
Take $\phi\in C_c^\infty$.
The initial mass and momentum traces and convergence of
kinetic energies imply
\[
 \int\varrho(s)|v(s)-\phi|^2
       \longrightarrow\int\rho_0|u_0-\phi|^2,
\]
and likewise for $(r,U)$. On marked paths decompose
\[
 v(X)-U(X)
 =[v(X)-\phi(X)]+[\phi(X)-\phi(Y)]
       +[\phi(Y)-U(Y)]+[U(Y)-U(X)].
\]
The middle smooth-field term is controlled by $\delta_2$.
The last term satisfies
\[
 \E[\theta|U(X)-U(Y)|^2]
       \le C\delta_3^2\|\nabla U\|_6^2
       \le C(s^{3/2}+s^{\beta-1/2})\longrightarrow0.
\]
For the complementary velocity use
$\int\varrho_{\rm c}|v|^2
 \le2\int\varrho|v-\phi|^2+2\ell\|\phi\|_\infty^2$;
for the reference field use
$\ell\|U\|_\infty^2\to0$.
Approximating the physical velocity lift $u_0$ in
$L^2(\rho_0dx)$ by such $\phi$ proves $K_z(s)\to0$.
This density of compact smooth fields requires no unweighted
$L^2$ assumption on the lift.

Finally, absolute continuity and initialization of $B_0$ give
\[
 H_c(s)+\frac1{\gamma-1}\int\pi_E(s)
 =\frac a{\gamma-1}\int\varrho(s)^\gamma-B_0(s)
 \longrightarrow0 .
\]
Thus $b_\tau\to0$ along the common admissible times.
The coefficient in \eqref{ff:vacuum-osgood} is independent of
these endpoints, and $\int_{0+}dy/\Psi(y)=\infty$.
For each $\tau$, compare $Z_\tau$ with the scalar integral
equation having initial value $Cb_\tau$ and the same coefficient
on $(0,T')$. The Bihari--Osgood bound tends uniformly to zero
as admissible $\tau\downarrow0$. At every fixed admissible
$t>\tau$, $Z_\tau(t)$ controls $\Delta(t)$, $E_c(t)$ and
$Y_\beta(t)$. These three nonnegative quantities must therefore
vanish on $(0,T')$.
The displacement and weight-loss identities give $X=Y$ and
$\theta=1$ for almost every mass path. Hence $\varrho=r$,
$q=P$ and $c=0$; zero viscous dissipation now gives
$\nabla(v-U)=0$.
Both velocities have their $L^6$ representatives, so their
difference vanishes also on vacuum. Since $T'<T$ was
arbitrary, the proof is complete.
\end{proof}

\begin{remark}[Scope of the far-field conclusions]
\label{ff:comparison-scope}
The comparison uses the material estimates of
Theorem~\ref{ff:vacuum-comparison}; their supply for the constructed
reference is established in Lemma~\ref{ff:material}. Unlike the
positive far-field argument of Proposition~\ref{prop:frac-identify},
this does not require or establish an automatic enhancement theorem
for arbitrary references satisfying only the basic homogeneous
Hoff bounds. See Remark~\ref{rem:R9-local} for the construction
and comparison hypotheses.

\end{remark}

\section*{Statements and Declarations}

\subsection*{Funding}

The research of G.Y. Hong was supported by the National Natural Science Foundation of China (Grant No. 12522111), the Guangdong Provincial Pearl River Talents Program (Grant No. 2023QN10X436), the Guangdong Basic and Applied Basic Research Foundation (Grant No. 2024A1515012306), and the Fundamental Research Funds for the
Central Universities (Grant No. 2025ZYGXZR040). The research of H.Y. Peng was supported by the National Natural Science Foundation of China (Grant No. 12271112)
and the Basic and Applied Basic Research Project of Guangzhou (Grant No. SL2023A04J01554). The research of C.J. Zhu was supported by the National Natural Science Foundation of China (Grant No. 12571233) and the Basic and Applied Basic Research Foundation of Guangdong Province (Grant No. 2026A1515012081).

\subsection*{Data availability}
No datasets were generated or analysed for this study.

\subsection*{Competing interests}
The authors declare that they have no conflicts of interest.

\subsection*{Declaration of generative AI and AI-assisted technologies in the manuscript preparation process}
The authors acknowledge the use of generative AI tools in developing and checking mathematical
arguments and in drafting and revising the manuscript. The authors take full responsibility for the mathematical content.

\end{document}